\documentclass[final,11pt]{article}
\usepackage[utf8]{inputenc}
\usepackage{a4wide}
\usepackage{showlabels} 

\usepackage[notref,notcite]{showkeys}

\usepackage[xcdraw]{xcolor}

\usepackage{amsmath,amsfonts,amssymb,amsthm,mathabx,mathrsfs} \usepackage[backref=page]{hyperref}
\usepackage{cleveref}

\usepackage[a4paper,left=15mm,right=15mm,top=20mm,bottom=20mm]{geometry}
\usepackage{xr-hyper} 
\usepackage{xr}
\usepackage[all]{xy}

\usepackage{fancyhdr}

\newcommand{\DOI}[1]{\href{https://doi.org/#1}{\texttt{doi:#1}}}

\usepackage{seqsplit}
\usepackage{xstring}

\definecolor{mycolor}{rgb}{0.122, 0.435, 0.698}

\hypersetup{
 colorlinks,
 citecolor=ocre,
 filecolor=ocre,
 linkcolor=ocre,
 urlcolor=ocre
}
\makeatletter
\DeclareOldFontCommand{\rm}{\normalfont\rmfamily}{\mathrm}
\DeclareOldFontCommand{\sf}{\normalfont\sffamily}{\mathsf}
\DeclareOldFontCommand{\tt}{\normalfont\ttfamily}{\mathtt}
\DeclareOldFontCommand{\bf}{\normalfont\bfseries}{\mathbf}
\DeclareOldFontCommand{\it}{\normalfont\itshape}{\mathit}
\DeclareOldFontCommand{\sl}{\normalfont\slshape}{\@nomath\sl}
\DeclareOldFontCommand{\sc}{\normalfont\scshape}{\@nomath\sc}
\makeatother

\usepackage[shortlabels]{enumitem}
\setlist{nolistsep} 

\newlist{asslist}{enumerate}{1} \setlist[asslist]{label=(\roman*), ref=\thethmT(\roman*)}
\crefalias{asslistenumi}{Assumption} 

\newlist{thmlist}{enumerate}{1} \setlist[thmlist]{label=(\alph*), ref=\thethmT(\alph*)}

\usepackage{tikz} 

\usepackage{xcolor} \definecolor{ocre_old}{RGB}{243,102,25} \definecolor{ocre}{rgb}{0.122, 0.435, 0.698}

\usepackage{imakeidx}

\makeatletter
\newtheoremstyle{ocrenumbox}{0pt}{0pt}{\sl}{}{\small\bf\sffamily\color{ocre}}{\;}{0.25em}{\small\sffamily\color{ocre}\thmname{#1}\nobreakspace\thmnumber{\@ifnotempty{#1}{}\@upn{#2}}\thmnote{\nobreakspace\the\thm@notefont\sffamily\bfseries\color{black}---\nobreakspace#3.}} 

\newtheoremstyle{ocrenumhypbox}{0pt}{0pt}{}{}{\small\bf\sffamily\color{ocre}}{\;}{0.25em}{\small\sffamily\color{ocre}\thmname{#1}\nobreakspace\thmnumber{\@ifnotempty{#1}{}\@upn{#2}}\thmnote{\nobreakspace\the\thm@notefont\sffamily\bfseries\color{black}---\nobreakspace#3.}} 

\newtheoremstyle{blacknumex}{5pt}{5pt}{\sl}{} {\small\bf\sffamily}{\;}{0.25em}{\small\sffamily\thmname{#1}\nobreakspace\thmnumber{\@ifnotempty{#1}{}\@upn{#2}}
\thmnote{\nobreakspace\the\thm@notefont\sffamily\bfseries---\nobreakspace#3.}}

\newtheoremstyle{blacknumbox} {0pt}{0pt}{\normalfont}{}{\small\bf\sffamily}{\;}{0.25em}{\small\sffamily\thmname{#1}\nobreakspace\thmnumber{\@ifnotempty{#1}{}\@upn{#2}}\thmnote{\nobreakspace\the\thm@notefont\sffamily\bfseries---\nobreakspace#3.}}

\newtheoremstyle{ocrenum}{5pt}{5pt}{\sl}{}{\small\bf\sffamily\color{ocre}}{\;}{0.25em}{\small\sffamily\color{ocre}\thmname{#1}\nobreakspace\thmnumber{\@ifnotempty{#1}{}\@upn{#2}}\thmnote{\nobreakspace\the\thm@notefont\sffamily\bfseries\color{black}---\nobreakspace#3.}} \makeatother

\theoremstyle{ocrenumbox}
\newtheorem{thmT}{Theorem}[section]
\newtheorem{theoT}{Theorem}
\newtheorem{theoremeT}[thmT]{Theorem} 
\newtheorem{lemT}[thmT]{Lemma}

\theoremstyle{ocrenumhypbox}
\newtheorem{hypT}[thmT]{Hypothesis}
\theoremstyle{blacknumex}
\newtheorem{definitionT}[thmT]{Definition}
\newtheorem{notationT}[thmT]{Notation}
\newtheorem{remarkT}[thmT]{Remark}

\theoremstyle{ocrenum}

\newtheorem{propT}[thmT]{Proposition}

\newtheorem{corollaryT}[thmT]{Corollary}

\RequirePackage[framemethod=default]{mdframed} 

\newmdenv[skipabove=7pt,
skipbelow=7pt,
backgroundcolor=black!2,
linecolor=ocre,
innerleftmargin=5pt,
innerrightmargin=5pt,
innertopmargin=5pt,
leftmargin=0cm,
rightmargin=0cm,
innerbottommargin=5pt]{tBox}

\newmdenv[skipabove=7pt,
skipbelow=7pt,
rightline=false,
leftline=true,
topline=false,
bottomline=false,
linecolor=ocre,
innerleftmargin=5pt,
innerrightmargin=5pt,
innertopmargin=0pt,
leftmargin=0cm,
rightmargin=0cm,
linewidth=4pt,
innerbottommargin=0pt]{dBox}	

\newmdenv[skipabove=7pt,
skipbelow=7pt,
rightline=false,
leftline=true,
topline=false,
bottomline=false,
linecolor=gray,
backgroundcolor=black!5,
innerleftmargin=5pt,
innerrightmargin=5pt,
innertopmargin=5pt,
leftmargin=0cm,
rightmargin=0cm,
linewidth=4pt,
innerbottommargin=5pt]{cBox}

\newenvironment{theorem}{\begin{tBox}\begin{theoremeT}}{\end{theoremeT}\end{tBox}}

\newenvironment{hyp}{\begin{tBox}\begin{hypT}}{\end{hypT}\end{tBox}}

\newenvironment{defi}{\begin{dBox}\begin{definitionT}}{\end{definitionT}\end{dBox}}	
\newenvironment{notation}{\begin{dBox}\begin{notationT}}{\end{notationT}\end{dBox}}	
\newenvironment{remark}{\begin{dBox}\begin{remarkT}}{\end{remarkT}\end{dBox}}	
\newenvironment{lem}{\begin{dBox}\begin{lemT}}{\end{lemT}\end{dBox}}	
\newenvironment{prop}{\begin{dBox}\begin{propT}}{\end{propT}\end{dBox}}

\newenvironment{cor}{\begin{dBox}\begin{corollaryT}}{\end{corollaryT}\end{dBox}}

\makeatletter
\renewcommand{\@seccntformat}[1]{\llap{\textcolor{ocre}{\csname the#1\endcsname}\hspace{1em}}} 
\renewcommand{\section}{\@startsection{section}{1}{\z@}
{-4ex \@plus -1ex \@minus -.4ex}
{1ex \@plus.2ex }
{\normalfont\large \bf \color{ocre}}}
\renewcommand{\subsection}{\@startsection {subsection}{2}{\z@}
{-3ex \@plus -0.1ex \@minus -.4ex}
{0.5ex \@plus.2ex }
{\normalfont\large\bf\color{ocre} }}

\newcommand{\ul}{{\underline {l}}}

\makeatletter
\def\author#1{\gdef\autrun{\def\and{\unskip, }#1}\gdef\@author{#1}}

\makeatother

\def\subjclass#1{{\renewcommand{\thefootnote}{}\footnote{\emph{Mathematics Subject Classification (2010):} #1}}}
\def\keywords#1{\par\medskip
\noindent\textbf{Keywords.} #1}

\newcommand{\tw}[1]{{}^{#1}\!}

\newcommand{\otw}{\text{otherwise}}

\newcommand{\EGF}{{E'(\GF)}}

\theoremstyle{definition}

\newtheorem{rem}[thmT]{Remark}

{\color{ocre}}
\theoremstyle{plain}

\theoremstyle{definition}

\numberwithin{equation}{section}
\numberwithin{table}{section}

\newcommand{\id}{\operatorname {id}}

\newcommand{\wt}{\widetilde}

\newcommand{\wh}{\widehat}

\newcommand{\bN}{{\mathbf N}}

\newcommand{\wbT}{{\wt {\mathbf T}}}

\newcommand{\wG}{{\wt G}}

\newcommand{\diag}{\operatorname{diag}}

\newcommand{\w}{\tilde}

\newcommand{\Eins}{\mathbf 1}
\newcommand{\IEins}{\mathbf I}

\newcommand{\la}{\ensuremath{\lambda}}
\newcommand{\wla}{\ensuremath{{\wt\lambda}}}

\newcommand{\bT}{{\mathbf T}}

\newcommand{\tDlsc}{\tD_{l,\mathrm{sc}}}

\newcommand{\bB}{{\mathbf B}}

\newcommand{\bG}{{{\mathbf G}}}

\newcommand{\bH}{{{\mathbf H}}}

\newcommand{\bM}{{{\mathbf M}}}

\newcommand{\bS}{{\mathbf S}}

\newcommand{\bX}{{\mathbf X}}
\newcommand{\bx}{{\mathbf x}}
\newcommand{\wbG}{{\wt{\mathbf G}}}

\newcommand{\Irr}{\mathrm{Irr}}
\newcommand{\loc}{\mathrm{loc}}
\newcommand{\glo}{\mathrm{glo}}

\newcommand{\Lin}{\mathrm{Lin}}
\newcommand{\Irrl}{\Irr_{\ell'}}

\newcommand{\Gal}{\mathrm{Gal}}

\newcommand{\SL}{\operatorname{SL}}
\newcommand{\SU}{\operatorname{SU}}

\newcommand{\GL}{\operatorname{GL}}

\newcommand{\ZZ}{\ensuremath{\mathbb{Z}}}
\newcommand{\CC}{\ensuremath{\mathbb{C}}}

\newcommand{\TT}{\ensuremath{\mathbb{T}}}
\newcommand{\YY}{\ensuremath{\mathbb{Y}}}
\newcommand{\XX}{\ensuremath{\mathbb{X}}}
\newcommand{\RR}{\ensuremath{\mathbb{R}}}

\newcommand{\ov}{\overline }

\newcommand{\n}{\mathbf n }

\newcommand{\h}{\mathbf h }

\newcommand{\Cent}{\ensuremath{{\rm{C}}}}
\newcommand{\NNN}{\ensuremath{{\mathrm{N}}}}

\newcommand{\Sym}{{\mathcal{S}}}

\def\Legendre#1/#2{\left(\frac #1{#2}\right)}

\usepackage{imakeidx}
\makeindex[columns=3,intoc]

\def\II#1@#2{\index{#1@$#2$}{{#2}}}

\newcommand{\QQ}{\ensuremath{\mathbb{Q}}}
\newcommand{\tD}{\ensuremath{\mathrm{D}}}
\newcommand{\Cy}{\mathrm C}
\newcommand{\tC}{\mathrm C}
\newcommand{\tB}{\mathrm B}

\newcommand{\cHl}{{\mathcal H_\ell}}

\newcommand{\calL}{\mathcal L}

\newcommand{\calC}{\mathcal C}

\newcommand{\calG}{\ensuremath{\mathcal G}}

\newcommand{\cH}{\ensuremath{\mathcal H}}

\newcommand{\al}{{\alpha}}
\newcommand{\La}{{\Lambda}}
\newcommand{\eps}{{\epsilon}}

\newcommand{\F}{{\operatorname{F}}}
\newcommand{\FF}{{\mathbb{F}}}

\newcommand{\si}{\ensuremath{\sigma}}

\newcommand{\GF}{{{\bG^F}}}

\newcommand{\wGF}{{{{\wbG}^F}}}

\newcommand{\GuF}{{{\bG}^{uF}}}

\newcommand{\cO}{{\mathcal O}}
\newcommand{\maex}{maximal extendibility\ }

\makeatletter
\def\Set#1{\Set@h#1@}
\def\Lset#1{\Lset@h#1@}
\def\Set@h#1|#2@{\left\{\left.#1\vphantom{#2}\hskip.1em\,\right|\,\relax #2\right\}}
\def\Lset@h#1@{\left\{#1\right\}}
\def\CALC#1{\CALC@h#1@}
\def\CALC@h#1|#2@{\calC^{#1}(#2)}
\def\CALCrad#1{\CALCrad@h#1@}
\def\CALCrad@h#1|#2@{\calC_\radic^{#1}(#2)}

\def\CALCNC#1{\CALCNC@h#1@}
\def\CALCNC@h#1|#2@{\calC_{\radic,nc}^{#1}(#2)}

\def\restr#1|#2{\left.#1\right\rceil_{#2}}
\def\spann<#1>{\left\langle#1\right\rangle}
\def\spa#1{\left\langle#1\right\rangle}

\def\Spann<#1>{\Spann@h#1@}
\def\Spann@h#1|#2@{\left\langle\left.#1\vphantom{#2}\hskip.1em\right.\mid\relax #2 \right\rangle}
\def\Set#1{\Set@h#1@}
\def\Set@h#1|#2@{\left\{\left.#1\vphantom{#2}\hskip.1em\,\right.
 \mid\relax #2\right\}}
\def\set#1{\set@h#1@}
\def\set@h#1@{\left\{#1\right\}}
\def\spann<#1>{\left\langle#1\right\rangle}
\makeatother

\newcommand{\Aut}{\mathrm{Aut}}

\newcommand{\Out}{\ensuremath{\mathrm{Out}}}

\newcommand{\Z}{\operatorname Z}
\newcommand{\Sp}{\operatorname{Sp}}
\newcommand{\CSp}{\operatorname{CSp}}

\newcommand{\frakP}{{\mathfrak P}}

\newcommand{\forevery}{\text{\quad\quad for every }}
\newcommand{\und}{{\text{ and }}}

\newcommand{\lra}{\longrightarrow}
\newcommand{\tE}{\mathrm E}
\newcommand{\tA}{\mathrm A}

\newcommand{\tG}{\mathrm G}

\newcommand{\Norm}{\operatorname{N}}

\newcommand{\wrt}{{with respect to\ }}

\newcommand{\tell}{\mathfrak t _\ell}

\newcommand{\ta}{\mathfrak t _a}
\title{Local aspects of the inductive McKay--Navarro condition for groups of Lie types \textrm{A} and \textrm{C}}
\author{Sonia Petschick and Britta Sp\"ath\thanks{The research of the authors was conducted in the framework of the research training group
GRK 2240: Algebro-Geometric Methods in Algebra, Arithmetic and Topology, funded by the DFG.
}}

\date{\today}
\newcommand{\Addresses}{{\bigskip
 \footnotesize

 S. Petschick, \textsc{School of Mathematics and Natural Sciences, University of Wuppertal, Gaußstr. 20,
		42119 Wuppertal, Germany} \par\nopagebreak
 \textit{E-mail}: \texttt{sonia.petschick@posteo.de}
 
 \medskip
 B.~Sp{\"a}th, \textsc{School of Mathematics and Natural Sciences, University of Wuppertal, Gaußstr. 20,
		42119 Wuppertal, Germany} \par\nopagebreak
 \textit{E-mail}: \texttt{bspaeth@uni-wuppertal.de}
}
}

\crefname{theoremeT}{theorem}{theorems}\Crefname{theoremeT}{Theorem}{Theorems}
\crefname{thmT}{theorem}{theorems}\Crefname{thmT}{Theorem}{Theorems}
\crefname{theoT}{theorem}{theorems}\Crefname{theoT}{Theorem}{Theorems}
\crefname{lemT}{lemma}{lemmas}\Crefname{lemT}{Lemma}{Lemmas}
\crefname{hypT}{hypothesis}{hypothesies}\Crefname{hypT}{Hypothesis}{Hypothesies}
\crefname{definitionT}{definition}{definitions}\Crefname{definitionT}{Definition}{Definitions}
\crefname{notationT}{notation}{notations}\Crefname{notationT}{Notation}{Notations}
\crefname{remarkT}{remark}{remarks}\Crefname{remarkT}{Remark}{Remarks}
\crefname{rem}{remark}{remarks}\Crefname{rem}{Remark}{Remarks}
\crefname{propT}{proposition}{propositions}\Crefname{propT}{Proposition}{Propositions}
\crefname{proposition}{proposition}{propositions}\Crefname{proposition}{Proposition}{Propositions}
\crefname{corollaryT}{corollary}{corollaries}\Crefname{corollaryT}{Corollary}{Corollaries}
\begin{document}
\maketitle
\begin{abstract}
We consider characters of normalizers of Sylow $d$-tori for special linear, special unitary and symplectic groups over finite fields. We investigate them in view of the inductive McKay--Navarro conditions devised by Navarro, Vallejo and the second author to check the refinement of the McKay conjecture introduced by Navarro taking into account the action of certain cyclotomic field automorphisms on character values. 
We obtain a character correspondence that is compatible with those Galois automorphisms. 
Key to our results is an analysis of the character theory for the relevant local subgroups and some more methods that can be used for the study of other quasi-simple groups of Lie type.
\end{abstract}
\tableofcontents

\section{Introduction}
The global-local conjectures have long been a driving force in the representation theory of finite groups. In recent years dramatic progress has been made towards a proof of these conjectures. Among them Brauer's height zero conjecture and McKay's conjecture have been fully verified, see \cite{BHZ,CS26}.

Refinements of the McKay conjecture taking into account blocks, fields of values or Schur indices have been proposed and are now actively studied. Here we aim to contribute to the verification of Navarro's refinement proposed in \cite{Na04}, which deals with rationality of character values. For a prime $\ell$, letting $\si_0\in \Gal(\QQ^\text{ab}/\QQ)$ be the automorphism satisfying $\si_0(\xi)=\xi^{\ell}$ for any $\ell '$-root of unity $\xi$, Navarro introduced the subgroup $\cHl\leq\Gal(\QQ^\text{ab}/\QQ)$ whose elements coincide with a power of $\si_0$ on $\ell '$-roots of unity. His conjecture in \cite{Na04}, strengthening an earlier version due to Isaacs--Navarro \cite{IN}, states that, given a prime $\ell$ and a Sylow $\ell$-subgroup $P$ of a finite group $G$, there exists an $\cHl$-equivariant bijection 
\[ \Irrl(G)\lra \Irrl(\NNN_G(P)),\]
where $\Irrl$ denotes the set of irreducible ordinary characters whose degree is not divisible by $\ell$.
This conjecture, sometimes also called 
Galois--McKay conjecture, provides in the words of J.L. Alperin \textit{``a major new insight in the representation theory of finite groups"}. It was reduced in \cite{NSV20} to a statement on quasi-simple groups, the so-called inductive McKay--Navarro condition. The conjecture with $\ell=2$ and the Isaacs--Navarro version were checked recently by Ruhstorfer--Schaeffer Fry using this approach, see \cite{RS25_2} and \cite{RS25I}.

Concerning the inductive McKay--Navarro conditions of \cite[Def.~3.1]{NSV20}, Ruhstorfer and Johansson have checked them for groups of Lie type in defining characteristic in \cite{R21,J24}, while Tapp did so for the groups $\operatorname{SL}_2(q)$ and the Suzuki groups $^2B_2(2^{2n+1})$ in \cite{Tap26}. Important progress has been made by Brunat and Nath in the difficult case of the double coverings of alternating groups, see \cite{BR21,BR}.

We aim here to provide tools and methods to verify those inductive McKay--Navarro conditions for simple groups $S$ of Lie type $\tA$ or $\tC$, with $\ell$ an odd prime not equal to the defining characteristic of $S$. This leads us to focus on the character theory, complete with $\cHl$-action and extension problems, for certain normalizers of Sylow $d$-tori in finite reductive groups of types $\tA$ or $\tC$.

Based on \cite[Thm.~3.4]{RSST}, we restate as \Cref{crit_iGM} below a criterion for the inductive McKay--Navarro condition in groups of Lie type of characteristic different from $\ell$. The criterion essentially splits into two parts: Galois analogues of the conditions A$(d)$, B$(d)$, and A$(\infty)$ first introduced and checked for the McKay  conjecture, and a compatibility requirement.

Our quasi-simple groups are of the form $G=\bG^F$ where $F\colon \bG\to\bG$ is a Frobenius endomorphism of a simple simply connected reductive group $\bG$ defining it over a finite field of order $q$. We also assume that $\bG\leq\wbG$ is a regular embedding also defined over $\FF_q$ with associated Frobenius endomorphism $F$ extending the one of $\bG$. A group $E(\bG)$ is generated by graph automorphisms and field endomorphisms of $\bG$ fixing a given $F$-stable pinning and also assumed to extend to $\wbG$, so that $F\in E(\bG)$. The restriction of the elements of $E(\bG)$ to $\wbG^F$ gives $E(G)\leq\Aut(\wbG^F)$.

The condition A$(d)$ from \cite[Def.~2.2]{CS19} ensures that for a Sylow $d$-torus $\bS$ of $(\bG,F)$ there exists some $\wh N$-stable $\wt N$-transversal $\TT$ in $\Irrl(N)$, where  $ N:=\NNN_{G}(\bS) $, $\wh N:=\NNN_{G E(G)}(\bS) $ and $\wt N:=\NNN_{\wG}(\bS)$. In mimicking that approach for the McKay--Navarro conjecture, one might now hope that $\TT$ can be chosen to be $\cHl$-stable but this is in general false. In order to still adapt this idea one replaces $\cHl$ by a group acting on $\Irrl(N)$ such that we can deduce the action of $\cHl$ on $\Irrl(N)$. More precisely one takes a group that acts on $\Irr(N)$ by a combination of elements of $\cHl$ and group automorphisms of $N$. 

In order to define this group let $\cH_{\ell,0}$ be the subgroup of $\cHl$ of elements fixing  $\ell'$-roots and recall $\si_0$ from above. Then $\cHl :=\cH_{\ell ,0}\times\spa{\si_0}$. 
For $t\in \Norm_\wbG(G)$, we introduce $\cH_{\ell,t}:=\cH_{\ell,0}\times \spa{t\si_0}$ a subgroup of $\cH_{\ell}\times \Norm_\wbG(G)$ and acting on $\Irr(G)$ as such. It is useful to combine the action of such a Galois automorphism with the action of a group automorphism on the characters, as in \Cref{not_act_char}.
For any subgroup $\cH'$ of $\cH_{\ell}\times \Norm_\wbG(G)$ we define in \Cref{cond_Ad_gal} the condition A$(d)_{\cH'}$ strengthening the original A$(d)$ with the existence of an $\cH'$-stable set $\TT$, along with a condition B$(d)_{\cHl}$ strengthening B$(d)$, see also \cite[3.4(iv),(vi)]{RSST}. The aim of this paper is to establish them in types A and C. 

Our main theorem is as follows and uses a specific outer diagonal automorphism of $G$ 
associated to the prime $\ell$, denoted by $\tell$, see \Cref{def_ta_SL} and \Cref{def_ta_Sp} for its full definition.

\begin{theorem} \label{thmA}\label{thm1_1}
Let $\ell$ be an odd prime, $q$ be a prime power with $\ell\nmid q$, $\eps\in \{-1,1\}$, $(\bG,F)$ such that $\GF$ is isomorphic to $\SL_l(\eps q)$ or $\Sp_{2l}(q)$. Let $d:=d_\ell(q)$ be the multiplicative order of $q$ mod $\ell$. Assume \Cref{hyp_Sp} if  $\GF\cong\Sp_{2l}(q)$.
\begin{thmlist}
 \item Then there exists an element $t\in \NNN_\bG(\GF)$ that induces on $\GF$ an automorphism of type $\tell$ in the sense of \Cref{def_ta_SL} and \Cref{def_ta_Sp} such that Condition A$(d)_{\cH_{\ell,t}}$ holds for $\GF$ and $\ell$. 
 \item Condition B$(d)_{\cHl}$ holds for $\GF$ and $\ell$. 
\end{thmlist}
\end{theorem}

As recalled in \Cref{crit_iGM}, the inductive McKay--Navarro condition follows from the above if additionally a certain compatibility given in \ref{crit_iGM}(iii) is satisfied. 
For the compatibility requirement we obtain some initial formulas (see \Cref{thm_Phi_loc} and \Cref{thm_Phi_loc_C_nonreg}), describing the local part. 
Thereby, assuming again \Cref{hyp_Sp} for type $\tC$, that is the existence of a certain subset of $\Irr(\Sp_{2l}(q))$ with prescribed behaviour under the action of $\cHl$ and outer group automorphisms.
Together with the results of \cite{RSST} we thus obtain 
a bijection satisfying most of the properties required in the inductive McKay--Navarro condition. 

Constructing the set of characters $\TT \subseteq\Irr(\NNN_\bG(\bS)^F)$ required by the condition A$(d)_{\cH_{\ell,t}}$ simplifies a lot in the so-called \textit{regular }case where $\Cent_\bG(\bS)$ is a torus. Thanks to Clifford theory, in that case the labelling of the characters of $\NNN_\bG(\bS)^F$ boils down to choosing extensions of linear characters of $\Cent_\bG(\bS)^F$ to their stabilizer in $ \NNN_\bG(\bS)^F$, via a so-called extension map. 
For groups of type $\tA_{l-1}$ we can even isolate a so-called doubly regular case, see Section 5. The non-doubly regular case is treated through a method introduced in \cite{CS26} where $\NNN_\bG(\bS)$ is replaced during most of the discussion by an overgroup $\bM$ such that $\Irr(\bM^F)$ is much easier to describe. 

Combining our results with \cite{RSST} leads to an $\cHl$-equivariant bijection between $\Irrl(G)$ and $\Irrl(\NNN_G(\bS))$ with extension maps $\Phi_\loc$ and $\Phi_\glo$. 
If, building on  \Cref{thm_Phi_loc} and \Cref{thm_Phi_loc_C_nonreg}, the missing compatibility required in \ref{crit_iGM}(iii) can be ensured, then the inductive McKay--Navarro condition follows for those groups. Moreover,  the authors were informed by Lucas Ruhstorfer that in forthcoming projects by him and together with Mandi Schaeffer Fry ouf results can be applied to ensure the inductive Galois-McKay condition for the simple groups associated to the special linear groups and the symplectic groups. 

As a concluding remark, we should mention that in the context of the inductive McKay--Navarro condition, one also needs to understand the fields of values of the extensions of characters in $\TT$. This question is beyond the scope of the present manuscript. For characters of $\GF$, only partial results are known (see e.g. \cite{DM24}), and for the group $\NNN_\bG(\bS)^F$ in the case where $\Cent_\bG(\bS)$ is non-abelian, the answer depends on the global situation, since the commutator subgroup of $\Cent_G(\bS)$ is actually a symplectic, special linear or unitary group, albeit of smaller rank.

The paper is organized as follows. In Section \ref{sec2} we recall the necessary notation concerning characters, Galois automorphisms, and the inductive  McKay--Navarro condition. We also state the key conditions A$(\infty)_{\cH'}$, A$(d)_{\cH'}$ and B$(d)_{\cHl}$.
Section \ref{sec3} presents generalities about extensions and reviews the construction of a certain transversal, showing how it can be adapted to be compatible with Galois automorphisms.
In Section \ref{sec4} we give a criterion for verifying Conditions A$(d)_{\cH'}$ and B$(d)_{\cHl}$ when $d$ is a regular number for a general reductive group $(\bG,F)$ defined over a finite field. This criterion relies on the existence of an extension map and on properties of characters of the relative Weyl group.
Section \ref{sec5} is when we start assuming that our group $\bG$ is of type $\tA_{l-1}$ or $\tC_l$. In type A, where $\GF =\SL_l(\eps q)$, we also restrict us to the so-called doubly regular case, which means that $d$ is the order of $q$ mod $\ell$ where $\ell$ is an odd prime divisor of $(\eps q)^l-1$. We then show that type $\tC_l$ can also be treated in a similar fashion when $d$ divides $2l$.
In Section \ref{sec6} we study characters of the relative Weyl groups and show that a large subset of them are $\cHl$-fixed, thus leading to Condition A$(d)_{\cH_{\ell, t}}$ in the doubly regular case.
Finally, in Section \ref{sec7} we verify Conditions A$(d)_{\cH_{\ell,t}}$ and B$(d)_{\cHl}$ for any $d$ and suitable elements $t$ for groups $\bG$ of type $\tA_{l-1}$ or $\tC_l$.

{\bf Acknowledgments:} 
We thank Marc Cabanes, Lucas Ruhstorfer and Mandi Schaeffer Fry for many useful discussions. We thank Gunter Malle for helpful remarks on our manuscript.

\section{Background on simple groups and the inductive McKay--Navarro condition}\label{sec2}
We follow the standard notation around characters of finite groups as, for example, introduced in \cite{Isa}. Whenever $X$ is a finite group $\Irr(X)$ denotes its set of (complex) irreducible characters. When $\psi$ is a (non necessarily irreducible) character of $X$ we write $\Irr(\psi)$ for the subset of $\Irr(X)$ gathering all irreducible constituents of $\psi$. In case of a group inclusion $X\leq Y$ and with subsets $\XX\subseteq\Irr(X)$, $\YY\subseteq\Irr(Y)$, one denotes $$\Irr(Y\mid\XX)=\bigcup_{\chi\in\XX}\Irr(\chi^Y) \text{\ \ \   and \ \ \  } \Irr(X\mid\YY)=\bigcup_{\phi\in\YY}\Irr(\restr\phi| X).$$

\subsection{More notation around the extension of characters}

The character theory of the groups present in \Cref{thm1_1} was already studied in a series of papers of the second author. Extension maps are key in those considerations. We recall a few results on them and some useful strengthening. 
For a group $Y$ we call $\Lin(Y)$ the multiplicative group of characters of degree $1$, also called linear characters. 

\begin{defi}[Extension maps, commutators]\label{MaxExt}
For finite groups $X\unlhd Y$ and a $Y$-stable set of characters $\XX\subseteq \Irr(X)$, an extension map $\Lambda$ \wrt $X\unlhd Y$ for $\XX$ is defined to be a $Y$-equivariant map such that for every $\la\in\XX$, $\La(\la)$ is an extension of $\la$ to $Y_\la$. We say that {\textit{maximal extendibility holds \wrt $X\unlhd Y$ for $\XX$}} if such an extension map exists. We may omit $\XX$ when $\XX=\Irr(X)$. 

Suppose $\chi\in \Irr(X)$,  $y\in (Y\times \Gal(\QQ^\text{ab}/\QQ))_\chi $ and $\wt \chi\in \Irr(Y_\chi)$ is an extension of $\chi$. Then 
$(\wt \chi)^{y}$ (defined by \Cref{not_act_char}) is also an extension of $\chi$ to $Y_\chi$ and we write $[\wt \chi, y]$ for the unique linear character $\mu\in \Lin(Y_\chi/X)$ with $(\wt \chi)^{y}=\wt \chi \mu$.

For a subgroup $L\subseteq\Lin(Y)$ we call $\La$ \textit{$L$-equivariant} if 
\[ \La(\restr \mu|X \la )=\restr \mu|{Y_\la} \La(\la)
\forevery \mu\in L.
\]
\end{defi}

\begin{rem}[Extension maps obtained via restriction]\label{extmap_restr}
Let $\wh \Lambda $ be an extension map \wrt $X\unlhd Y$ for some $Y$-stable character set $\XX\subseteq\Irr(X)$. 
Given $J$ with $X\leq J\unlhd Y$ the map $\la\mapsto \restr \wh \La(\la)|{J_\la}$ defines a $Y$-equivariant extension map $\La$ \wrt $X\unlhd J$ for $\XX$. We call $\La$ the extension map \wrt $X\unlhd J$ obtained from $\wh \La$ via restriction. 
\end{rem}

\subsection{The subgroup $\cHl$ of the Galois group $\Gal(\QQ^{\text{ab}}/\QQ)$}\label{ssec_nt}
We write 
$\QQ^\text{ab}$ for the field generated by all roots of unity in $\mathbb C$. For $d\geq 1$ we also denote by $\QQ_d$ the $d$-th cyclotomic extension of $\QQ$, generated by $d$-th roots of unity.
Let 
$\calG:=\Gal(\QQ^\text{ab}/\QQ)$ be the corresponding Galois group.
For a prime $\ell$, let 
$\cHl$ be the subgroup of 
$\calG$ consisting of all $\si\in \calG$
 such that there exists some integer $k$ with
 $\si(\xi)=\xi^{\ell^k}$ for every $\ell'$-root $\xi$ of unity. We can write $\cHl$ as $\cH_{\ell,0}\times \spa{\si_0}$, where $\cH_{\ell,0}\leq \cH_{\ell}$ is the stabilizer of all $\ell'$-roots of unity in $\cHl$, while $\si_0\in \cH_{\ell}$ acts trivially on $\ell$-roots and satisfies 
$\si_0(\xi)=\xi^{\ell}$ for every $\ell'$-root $\xi$ of unity.

If the prime $\ell$ is given and $X$ is a finite group, then we set
\[ \cH_{\ell,x}:=\cH_{\ell,0}\times \spa{x\si_0}\leq X\times \cHl\]
for every $x\in X$. 

\begin{rem}[Mixed Action on character sets] \label{not_act_char}
Let $Y$ be a finite group. Then $\Gal(\QQ^\text{ab}/\QQ)$ acts on $\Irr(Y)$  via its character values, namely $\chi^\si(y)=\si(\chi(y))$ for every $y\in Y$, $\chi\in \Irr(Y)$ and $\si\in \Gal(\QQ^\text{ab}/\QQ)$. We also write $\QQ(\chi)$ to mean the extension of $\QQ$ generated by the values of $\chi$, a subfield of $\QQ^\text{ab}$.

If a finite group $X$ acts on $Y$, then $X$ acts also on $\Irr(Y)$ via $\chi^x(y)=\chi( y ^{x^{-1}})$. By definition, these actions of $X$ and of $\Gal(\QQ^\text{ab}/\QQ)$ on $\Irr(Y)$ commute. Accordingly, $X\times \Gal(\QQ^\text{ab}/\QQ)$  and its subgroups act on $\Irr(Y)$, as well. Hence the above defined group  $\cH_{\ell, x}$ acts on $\Irr(Y)$.
\end{rem}

\subsection{Groups of Lie type and automorphisms}\label{2C}

In Theorem 3.4 and Corollary 3.5 of \cite{RSST} one has given a criterion aimed at proving the inductive McKay--Navarro condition for a quasi-simple group of Lie type and a prime $\ell$ different from the defining characteristic.

\begin{notation}\label{not2_3}
Let $\ell$, $p$ be different primes with $2\neq \ell$, $q = p^f$ for some $f \geq 1$, and 
$\mathbb{F}$ be an algebraic closure of $\mathbb{F}_q$, 
the field with $q$ elements. We consider $\bG$ a simple simply connected reductive group over $\mathbb{F}$ with a fixed maximal torus $\bT$ and a Borel subgroup $\bT \leq \bB$, thus defining a root system 
$\Phi(\bG,\bT)$ with a basis $\Delta$ and root subgroups $\bX_\al$ ($\al\in\Phi(\bG,\bT)$) associated to morphisms $\bx_\al:\FF\lra \bX_\al$. 

There is a presentation of $\bG$ by the generators $\bx_\alpha(t_1)$,
\[ \n_\alpha(t_2) := \bx_\alpha(t_2)\bx_{-\alpha}(-t^{-1}_2)\bx_\alpha(t_2) \in \NNN_\bG(\bT) \ \ \ \und \ \ \ 
\h_\alpha(t_2) := \n_\alpha(t_2)\n_\alpha(1)^{-1} \in \bT \]
for $\alpha \in \Phi(\bG,\bT)$, $t_1 \in \FF$, and $t_2 \in \mathbb{F}^\times$, 
subject to the Chevalley relations (see \cite[Thm.~1.12.1]{GLS3}).

We denote by $F_p$ the bijective endomorphism of $\bG$ given by 
$\bx_\alpha(t)\mapsto \bx_\alpha(t^p)$ and by $E(\bG)$ the group of abstract 
group automorphisms of $\bG$ generated by $F_p$ and the graph automorphisms of type 
\[ \bx_{\varepsilon \delta}(t) \mapsto \bx_{\varepsilon \delta'}(t), 
\quad t \in \mathbb{F}, \; \delta \in \Delta, \; \varepsilon \in \{\pm 1\},\]
where $\delta \mapsto \delta'$ is a symmetry of the Dynkin diagram of $\Delta$.

If $\bG$ is not of type $\tA_{l-1}$, then we set $E'(\bG):=E(\bG)$. 
If $\bG$ is of type $\tA_{l-1}$, we can identify $\bG$ with $\SL_l(\FF)$, $\bT$ with the group of diagonal matrices in $\bG$ and $\bB$ with the group of upper triangular matrices in $\bG$, then $\gamma_0$ given by transpose-inverse is an automorphism of $\bG$. It coincides with the action of $v_0 \gamma$,
where $\gamma$ is the graph automorphism of $\bG$ stabilizing $\bT$ and $\bB$, and $v_0\in \bG$ is the matrix with $(-1)^{k+1}$ at the position $(k,l+1-k)$ and $0$ elsewhere. Note that $v_0^2=(-\IEins_l)^{l+1}$. Then we set \[ E_0(\bG):=\spa{v_0\gamma,F_p}\leq \bG\rtimes E(\bG)\text{ and }E_0'(\bG):=\spa{F_p,\gamma_0}.\] 
In this situation, we see that $\bG E_0(\bG)=\bG\spa{\gamma,F_p}$ and $\bG \rtimes E_0'(\bG)=\bG\spa{\gamma_0,F_p}$ are well-defined but in general non-isomorphic. In the following let $E'(\bG)\in \{E_0(\bG), E_0'(\bG)\}$. We specify this choice in \Cref{not4_2} depending on $\bG$ and $\ell$. 

We denote by $F\colon \bG\to\bG$ a Frobenius endomorphism 
defining some $\FF_q$-structure on $\bG$, such that $F$ acts on $\bG$ like an element of $E'(\bG)$. 
Hence $F\in \{F_q,\gamma\circ F_q\}\subset E'(\bG)$ if $\bG$ is not of type $\tA_{l-1}$ or $F$ acts as $ \gamma_0\circ F_q$ or  $F_q$, in case $\bG$ is of type $\tA_{l-1}$. Let $G:=\bG^F$. 

We identify $F$ with an element in $E'(\bG)$ and let $E'(\bG^F):=C_{E'(\bG)}(F)/\spa{F}$, see also \cite[Lem.~2.5.7]{GLS3}. Note that stabilizers 
$(\GF \EGF)_\bS$ for $F$-stable subsets $\bS \subseteq \bG$ are well-defined. 
Whenever $H\leq \bG^{F^e}$, we can conjugate elements of $H$ with elements of $E'(\bG^{F^e})$. 

We assume chosen a so-called regular embedding \[\bG \hookrightarrow \wbG\] 
with $\wbG$ also defined over $\mathbb{F}_q$ with Frobenius endomorphism 
$F:\wbG\lra \wbG$ extending the one of $\bG$, and such that $Z(\wbG)$ is connected with 
$\wbG = \bG Z(\wbG)$. We can assume that the action of $E'(\bG)$ 
extends to $\wbG$, see \cite[Sect.~2]{MS16} or \cite[Prop.~1.7.5]{GeckMalle}. Moreover for any $u\in \bG$ with $[E'(\bG),u]\leq \Z(\bG)$ and $F\in \Z(E'(\bG))$ the group $E'(\bG)$ acts on $\bG^{uF}$ and $\wbG^{uF}$. Here we have $\Cent_{\bG^{uF}E'(\bG)}(\bG^{uF})=\Z(\bG)^F \spa{uF}$. 
Let $\wbT:=\Cent_\wbG(\bT)=\bT \Z(\wbG)$. 

The action of $\wG:=\widetilde{\bG}^F$ on $G$ by conjugation provides all \emph{diagonal automorphisms} of $G$, while $\wG  E'(G)$ is always well-defined as a subgroup of $\wGF \rtimes \Aut(\wGF)$.

For a Frobenius endomorphism $F\colon \wbG\to\wbG$, we define the associated Lang map $\calL_F$ by $\calL_F(g)=g^{-1}F(g)$ for $g\in \wbG$. Lang's theorem ensures that $\calL_F(\bH)\geq\bH^\circ$ for any closed subgroup $\bH\leq \wbG$ with $F(\bH)\subseteq\bH$. For $g\in \wbG$ we also abbreviate $gF$ to mean the map $t\mapsto gF(t)g^{-1}$ from $\wbG$ to itself.
\end{notation}

Also the group $E'(\bG)$ and hence $E'(G)$ is not uniquely defined by the automorphisms of $G$ induced by the group is uniquely determined by the above. Some considerations are required to see that if $\chi$ extends to its stabilizer in $G E'(G)$ also does not depend on the actual choice of $E'(\bG)$. Nevertheless the character field of the extension depends on the actual choice, and this is why we need in later considerations this freedom. 

\subsection{A criterion for the inductive McKay--Navarro condition}

In analogy to the terminology used in the verification of the inductive McKay condition we introduce here Galois versions of the Conditions A$(d)$ and B$(d)$ from \cite[Def.~2.2]{CS19}. (The original conditions can be retrieved from the version below by assimilating $\cHl$ to a trivial action.)
As usual we write $d_\ell(q)$ for the order in $(\ZZ/\ell \ZZ)^\times$ of an integer $q$ prime to $\ell $.
Recall $G:=\bG^F$, $\wG:=\wbG^F$.
\begin{defi}\label{cond_Ad_gal}
Let $G$, $\wG$, $\bG$, $\wbG$, $F$, $\ell$ and $E'(G)$ be as in \Cref{not2_3}.
Let $\cH'\leq \NNN_{\wbG}(\GF) \times \cHl$ . Then $\cH'$ acts on $\Irr(G)$ as described in \Cref{not_act_char}. 
We use the following notion:\\
 
\noindent \textbf{Condition A$(\infty)_{\cH'}$ for $G$ and $\ell$}: 
There exists some $E'(G)$-stable and $\cH'$-stable $\wt G$-transversal 
$\TT(G)$ in $\Irr(G)$ such that \maex holds \wrt $G\unlhd \wh G :=GE'(G)$ for $\TT(G)$. \\

\noindent Let $d=d_\ell(q)$, $\bS$ be a Sylow $d$-torus of $(\bG,F)$ and set $N := \NNN_{G}(\bS)$, $\wt N := \NNN_{\wG}(\bS)$, $\wh N:=\NNN_{GE'(G)}(\bS)$, and $\wt C:=\Cent_\wG(\bS)$. In case of $\cH'\leq \NNN_{\wbG}(G)_\bS \times \cHl$ we use additionally: \\

\noindent \textbf{Condition A$(d)_{\cH'}$ for $G$ and $\ell$}:
There exists some $\wh N$-stable and $\cH'$-stable $\wt N$-transversal $\TT(N)$ in $\Irr(N)$ such that \maex holds \wrt $N\unlhd \wh N$ for $\TT(N)$. \\

\noindent \textbf{Condition B$(d)_{\cHl}$ for $G$ and $\ell$}:
There is a $\Lin(\wt N/N)\rtimes (\wh N\times \cHl)$-equivariant extension map $\wt \Lambda$ with respect to $\wt C\unlhd \wt N$.
\end{defi}

\begin{rem}\label{Mal_exceptions}\begin{thmlist}
\item In order to use normalizers of some Sylow $d$-tori $(\bG,F)$ for verifying the inductive McKay-(Navarro) condition for $G$ and $\ell$ one uses the inclusion $\NNN_G(P)\leq \NNN_G(\bS)$ for some Sylow $\ell$-subgroup $P$ of $G$, which holds according to Theorem 5.14 of \cite{Ma08} except if 
$\ell=3$ and $G\in \{ \SL_3(\eps q_1), \tG_2(q_2)\}$ with $\eps q_1 \equiv 4, 7 \pmod 9$ and $q_2\equiv 2,4,5,7 \pmod 9$. 
\item If Condition A$(d)_{\cH'}$ holds,
then there exists a Sylow $d$-torus $\bS$ of $(\bG,F)$ and some $\cH'$-stable and $\wh N$-stable $\wt N$-transversal  $\TT(N)$ in $\Irrl(N)$, where $N:=\NNN_G(\bS)$, $\wt N:=\NNN_{\wG}(\bS)$ and $\wh N:=\NNN_{G  E'(G)} (\bS)$. Additionally there exists an ($\wh N$-equivariant) extension map $\Phi_\loc$  \wrt $N\unlhd \wh N$ for $\TT(N)$.

\item If Condition A$(\infty)_{\cH'}$ holds,
then there exists an ($\wh G$-equivariant) extension map $\Phi_\glo$ \wrt $G\unlhd \wh G$  for $\TT(G)$.

\item For any positive integer $e$ let 
$\wh G':=G E'(\bG^{F^e})$ and $\wh N':=\NNN_{\wh G'}(\bS)$. Then the extension maps $\Phi_\loc$ and $\Phi_\glo$ define extension maps $\Phi_{\loc,e}$ and $\Phi_{\glo,e}$ \wrt $G\lhd \wh G'$ and $N\lhd \wh N'$ via lifting. 

\item If Condition B$(d)_\cHl$ holds, then there exists a $(\wh G\times \cHl)\rtimes \Lin(\wG/G)$-equivariant bijection 
$\wt \Omega: \Irrl(\wG\mid \Irrl(G) )\lra \Irrl(\wt N\mid \Irrl(N))$
according to \cite[Thm.~B]{RSST}. 
\end{thmlist}
\end{rem}

We summarize several results from \cite{RSST} in the following statement:

\begin{theorem}\label{crit_iGM}
In the situation of \ref{not2_3} let $d=d_\ell(q)$ and assume that $(\ell,\GF)$ is none of the exceptions of \Cref{Mal_exceptions}(a). Assume 
\begin{asslist}
\item Condition B$(d)_{\cHl}$ holds;
\item Conditions A$(\infty)_{\cH'}$ and A$(d)_{\cH'}$ hold for the same  $\cH'\leq \NNN_{\wbG}(G)\times \cHl$ with $\cHl\subseteq \cH'\NNN_\wbG(G)$;
\item (Compatibility)
Let $T':=(\cH'\cHl)\cap \wbG$ and let $e$ be the minimal integer such that $T'\leq \wbG^{F^e}$. Assume that $T'$ normalizes $\wh N'$, where  $\wh G':=G E'(\bG^{F^e})$ and $\wh N':=\NNN_{\wh G'}(\bS)$. 
Let $\wt \Omega$, $\Phi_{\glo,e}$ and $\Phi_{\loc,e}$ be the maps from \Cref{Mal_exceptions}. 
Every $\chi\in \TT(G)$ and $\chi'\in \TT(N)$ with $\wt \Omega(\Irr(\wG\mid \chi))=\Irr(\wt N\mid \chi')$ satisfy
\begin{align*}
\Irr(\restr \Phi_{\glo,e}(\chi)|{\Cent_{\wh G'}(G)})= \Irr(\restr \Phi_{\loc,e}(\chi')|{\Cent_{\wh G'}(G)})\und 
 \restr [\Phi_{\glo,e}(\chi), h]|{\wh N'_\chi}= 
[\Phi_{\loc,e}(\chi'), h] \text{ for all }h\in (\cH'\wh N')_\chi.\end{align*}

\end{asslist}
Then the inductive McKay--Navarro condition from \cite[Def.~3.1]{NSV20} holds for $G$ and $\ell$. 
\end{theorem}
One can also compare this with \cite[Theorem 5.1]{RS25I}, but there certain aspects simplify.
\begin{proof}
Recall that $G\unlhd \wG E'(G)$ induces on $G$ all its group automorphisms. Then Theorem 3.4 and Corollary 3.5 of \cite{RSST} imply the result.
\end{proof}

For later applications we would like to point out that Conditions A$(d)_{\cH'}$ and A$(d)_{\cH''}$ are equivalent if the outer group automorphisms induced by $\cH'$ and $\cH''$ on $N$ are equal. Analogously in Condition A$(\infty)_{\cH'}$ only the outer automorphisms of $G$ induced by $\cH'$ are relevant. 

On the other hand, for the verification of the equalities in (iii) the action on $\wh N'$ is relevant and is also taken into account. Here also the choice of $E'(\bG)$ is relevant.

We are concerned with constructing a group $\cH'$ such that Condition $A(d)_{\cH'}$ holds and ensuring Condition $B(d)_{\cHl}$ in the case when the underlying group $\bG$ is of type $\tA_{l-1}$ or $\tC_l$. 
The proof is given by a mix of methods. For future applications, we seek to separate those considerations that might be useful for other types and type specific considerations. 
Even in the considered types our aim is only to verify Condition A$(d)_{\cH'}$ and B$(d)_\cHl$, thereby ensuring parts of Assumption \ref{crit_iGM}(i)--(ii). For future applications we  make in section \ref{subsec_Phi_loc_C} some first computations of $\Irr(\restr \Phi_\loc(\chi')|{\Cent_{\wh G'}(G)})$ and 
 $ [\Phi_\loc(\chi'), h]$ present in \ref{crit_iGM}(iii), but don't have a conclusive result.

\section{Some statements on extendibility and extension maps}\label{sec3}
In the proof of the McKay conjecture, Conditions $A(d)$ and $B(d)$ have been verified for various integers $d$ and pairs $(\bG,F)$. At the heart of those proofs were a few general character theoretic considerations developed in \cite[Prop.~4.3]{CS19} and \cite[Prop.~4.3]{CS26}. 
The goal of the following statements is to adapt them to our present problem. We collect below various statements on extension maps and existence of transversals.  
Though technical they provide a framework that we expect to apply to several types.
\begin{notation}\label{not1}
Let $\wt A$ be a finite group with normal subgroups $ \wt X,Y\unlhd \wt A$ and a subgroup $A_0\leq \wt A$ 
such that 
\begin{asslist}
\item[(i.1)]
$\wt A=\wt X A_0$ and $Y=(\wt X\cap Y) (A_0\cap Y)$; and 

\item[(i.2)]
$X_0\unlhd \wt X$ with abelian quotient $\wt X/X_0$ for $X_0:=\wt X\cap A_0$.
\end{asslist}

Let $\XX_0\subseteq \Irr(X_0)$ such that 
\begin{asslist}
\item[(ii.1)] $\XX_0$ is $A_0$-stable and contained in an $\wt X$-transversal of $\Irr(X_0)$; 
\item[(ii.2)] there is an extension map $\wh \La_0$ \wrt $X_0\unlhd A_0$ for $\XX_0$; and 
\item [(ii.3)] \maex holds \wrt $X_0\unlhd \wt X$ for $\XX_0$. 
\end{asslist}
\end{notation}
The diagram after \Cref{prop_ext_maps} illustrates the inclusion of the groups.
Later we have to ensure that a situation as in Notation~\ref{not1} is given. This simplifies when $\wt X$ is abelian or $A_0=Y_0 \Z(A_0)$, as we explain in the following.

\begin{rem}
\label{rem32}
\begin{thmlist} Denote $Y_0=A_0\cap Y$.
\item Note that $[Y/X, \wt X/X]=1$, $X\unlhd \wt A$, and $A\unlhd \wt A$, where  $X:=Y\cap \wt X$ and $A:=A_0 X$. 
\item 
In the situation of \ref{not1}, $\wh \La_0$ induces via restriction (see \Cref{extmap_restr}) an $A_0$-equivariant extension map $\La_0$ \wrt $X_0\unlhd Y_0$ for $\XX_0$. 

\item If the groups $\wt X,Y\unlhd \wt A$ and $A_0\leq \wt A$ satisfy (i.1) and $\wt X$ is abelian, then (i.2), (ii.1), and (ii.3) are automatically satisfied for $\XX_0=\Irr(X_0)$. 

\item 
Assume that in the situation of \ref{not1}, assumptions (i.1), (i.2), (ii.1), 
and (ii.3) are satisfied. If there exists an extension map $\La_0$ with respect to 
$X_0\unlhd Y_0$ for $\XX_0$, and $A_0=Y_0 E'$ for some $E'\leq \Z(A_0)$, then 
there exists an extension map $\wh \La_0$ as required in (ii.2). 

Explicitly, after fixing $\mu_\nu\in\Irr(E')$ for every $\nu\in\Irr(E'\cap Y_0)$, 
one can choose $\wh \La_0(\la_0)$ such that 
$\restr \wh \La_0(\la_0)|{E'}=\mu_\nu$ for every $\la_0\in \XX_0$ with 
$\nu \in \Irr(\restr \La_0(\la_0)|{E'\cap X_0})$.
\end{thmlist}
\end{rem}

Recall that whenever $\psi$ is a character we write $\Irr(\psi)$ for the set of all constituents of $\psi$. 
\begin{lem}[{\cite[Proposition 2.3]{CS26}}]\label{prop_ext_maps}
In the situation of \Cref{not1}
let $\XX:=\Irr(X\mid \XX_0)$.
\begin{enumerate}
\item 
 There exists a unique extension map $\wh \La$ \wrt $X\unlhd A$ for $\XX$ such that 
\[ \restr \wh \Lambda_0(\la_0)|{A_{0,\la}}\in \Irr(\restr \wh \La(\la)|{A_{0,\la}})\text{ for every }\la_0\in \XX_0\text{ and }\la\in\Irr(X\mid \la_0) .\] 

\item There exists an $A$-equivariant extension map $\La$ \wrt $X\unlhd Y$ for $\XX$.
\item 
There exists a unique extension map $\wt \La$ \wrt $\wt X\unlhd \wt Y$ for $\Irr(\wt X\mid \XX_0)$ such that
\[ \restr \La(\la)|{Y_{\wt \la}}\in 
\Irr( \restr \wt\La(\wt \la)|{Y_{\wt \la}} ) 
\text{ for every }\la\in \Irr(X\mid \XX_0) \und \wt \la\in\Irr(\wt X\mid \la).\] 
Then $\wt\Lambda$ satisfies also 
\[ \restr \wh \La_0(\la_0)|{Y_{0,\wt \la}}\in 
\Irr( \restr \wt\La(\wt \la)|{Y_{0,\wt \la}} )
\text{ for every }\la_0\in \XX_0 \und \wt \la\in\Irr(\wt X\mid \la_0).\]
The extension map $\wt \Lambda$ is also  $\Lin(\wt X/X)\rtimes A_0$-equivariant, i.e. 
\[\wt \Lambda(\restr \mu | {\wt X}\la)= \restr \mu | {\wt Y_\la} \wt \Lambda(\la)\und \wt \Lambda(\la)= \restr \mu | {\wt Y_\la} \wt \Lambda(\la)\text{ for every }\la\in\Irr(\wt X), \mu\in \Lin(\wt Y/Y) \und a\in A_0.\]
\end{enumerate}
\end{lem}

\[\xymatrix{
 & & & & \widetilde A \ar@{-}[d] \\
 & & A \ar@{-}[d] \ar@{-}[rru] \ar@/_5pc/@{--}[ddd]|-{\widehat \Lambda} & & \widetilde Y \ar@/_3pc/@{--}[dd]|-{\widetilde \Lambda} \\
A_0 \ar@{-}[d] \ar@{-}[rru] \ar@/_5pc/@{--}[ddd]|-{\widehat \Lambda_0} & & Y \ar@{-}[dd] \ar@{-}[rru] \ar@/_3pc/@{--}[dd]|-{\Lambda} & & \\
Y_0 \ar@/_3pc/@{--}[dd]|-{\Lambda_0} \ar@{-}[rru] \ar@{-}[dd] & & & & \widetilde X \ar@{-}[uu] \\
 & & X \ar@{-}[rru] & & \\
X_0 \ar@{-}[rru] & & & & 
}\]

\begin{proof} The existence of the extension map $\wh \Lambda$ follows from Proposition 2.3 of \cite{CS26}. By the construction given there \[\restr \Lambda_0(\la_0)|{A_{0,\la}}\in \Irr(\restr \Lambda(\la)|{A_{0,\la}}),\] whenever $\la\in\Irr(X\mid \la_0)$. 

It remains to verify that $\La(\la)$ is the unique extension of $\la$ with this property. 
Let $\wt \la_0 \in \Irr(X_{\la_0}|\la_0)$. By the properties of $\XX_0$, we obtain $A_\la= A_{0,\wt \la_0} X$. The common extension $\psi$ of $\restr\La_0(\la_0)|{A_{0,\la}}$ and $\wt \la_0$ satisfies $\La(\la)=\psi^{A_\la}$. If we denote by $\psi^0$ the map that coincides with $\psi$ on $A_{\wt \la_0}$ and is $0$ otherwise, then $\psi^{A_\la}= \sum_{x\in X/{X_{\la_0}}} (\psi^0)^x$. Then $\restr (\psi^0)^x|{X_0}= \la_0$ if and only if $x\in X_{\wt \la_0}$. This leads to 
\[\Irr(\restr \La(\la)|{A_{0,\la}})\cap \Irr(A_{0,\la}\mid \la_0)= \{\restr \La_0(\la_0)|{A_{0,\la}}\}.\]

Any other extension of $\la$ to $A_\la$ is of the form $\La(\la)\eta$ for some linear non-trivial character $\eta\in\Irr(A_\la/X)$ according to \cite[Cor.~6.17]{Isa} and then 
\[\Irr(\restr \La(\la)\eta |{A_{0,\la}})\cap \Irr(A_{0,\la}\mid \la_0)= \{\restr \La_0(\la_0) \eta|{A_{0,\la}}\}.\]
This proves that $\wh \La(\la)$ is unique. Thereby the extension map $\wh \La$ is also unique. 

Via \Cref{extmap_restr}, $\wh \Lambda$ induces the extension map $\La$ from (b).

Applying that to the characters in $\Irr(\wt X\mid \XX_0)$ with the extension map $\Lambda$ we obtain the extension map $\wt \Lambda$ required in part (c). By the uniqueness, we see that $\wt \Lambda$ is also $A_0$-equivariant. Also by the properties of $\wt \Lambda$ we see that it is $\Lin(\wt Y/Y)$-equivariant. 
\end{proof}

\subsection{Construction of a transversal}
 We keep the framework of \Cref{not1} and recall the construction of an $A$-stable $\wt Y$-transversal $\YY$ in $\Irr(Y \mid \XX_0)$ using the extension maps from\Cref{prop_ext_maps}. We use the parametrization given by Clifford theory in the case of maximal extendibility, see \cite[Cor.~6.17]{Isa}. 
 
\begin{rem}[A parametrisation of $\Irr(Y\mid \XX_0)$]\label{rem3_4}
Let $\XX:=\Irr(X\mid \XX_0)$, $\mathfrak P:=\{(\la,\eta)\mid \la \in \XX, \eta\in\Irr(Y_\la/X) \}$ and  $\Lambda$ the extension map \wrt $X\unlhd Y$ from \Cref{prop_ext_maps}(b). According to Clifford theory, the map 
\[ \Pi: \mathfrak P \longrightarrow \Irr(Y \mid \XX)
\text{ given by } (\la,\eta)\mapsto (\Lambda(\la)\eta)^Y, \]
is well-defined and, as $\La$ is $Y$-equivariant, induces a bijection between the $Y$-orbits in $\mathfrak P$ and $\Irr(Y\mid \XX)$.
Additionally $\Pi$ is $A$-equivariant, since $\La$ is. 
\end{rem}

The action of $\wt A$ on $\Irr(Y\mid \XX_0)$ can be deduced from the following: 
\begin{lem}
Let $(\la,\eta)\in \frak P$, $\chi=\Pi(\la,\eta)$, $x\in \wt X_\la$ and $a\in A$. Then 
\begin{enumerate}
\item $\chi^x=\Pi(\la,\eta)^x=\Pi(\la,\eta \nu_{\la,x})$, 
where $\Lambda(\la)^x=\Lambda(\la) \nu_{\la,x}$ and $\nu_{\la,x}$ is the lift of a linear faithful character of $Y_\la/{Y_{\la'}}$ where $\la'\in\Irr(\spa{X,x}\mid \la)$. 
\item $\chi^a= \Pi(\la^a,\eta^a)$. 
\end{enumerate}
Moreover, if $\wt\la$ is an extension of $\la$ to $\wt X_\la$ then $Y_{\wt \la}=\bigcap_{x\in \wt X_\la} \ker(\nu_{\la,x})$.
\end{lem}
\begin{proof}First note that 
part (b) follows from the fact that $\Lambda$ is $A$-equivariant. 
For part (a) recall that for $y\in Y$ and $x\in \wt X$ we have $[y,x]\in Y\cap \wt X= X$ because of $Y\unlhd \wt Y$ and $\wt X\unlhd \wt A$. This implies that $x $ acts trivially on $Y/X$. Hence $\eta^x=\eta$. By the construction $\Lambda(\la)^x$ is another extension of $\la$ to $Y_\la$. Hence the character $\nu_{\la,x}$ is a linear character. 
If $\la$ is linear we see that $\nu_{\la,x}(y)=\wt \La(y) \wt \La(y^{x^{-1}})^{-1}= \wt \La(y x y^{-1} x^{-1})=(\la')^y(x)\la'(x)^{-1}$. Hence $\ker(\nu_{\la,x})=Y_{\la'}$. 
We see that 
\[ ((\La(\la)\eta)^Y)^x= (\La(\la)^x \eta^x)^Y=
(\La(\la)_{\nu_{\la,x}}\eta)^Y.\] This proves part (a). 
The equality $\ker(\nu_{\la,x})=Y_{\la'}$ implies the formula for $Y_{\wt \la}$. 
\end{proof}
By the above, the $\wt Y$-orbit containing $\chi=\Pi(\la,\eta )$ is 
\[ \{ \Pi(\la,\eta \mu) \mid \mu\in\Irr(Y_\la/Y_{\w \la})\}. \]
If $\eta_0\in \Irr(Y_{\wla}\mid \eta)$ extends to its stabilizer in $Y_\la$, $\{ \eta \mu \mid \mu\in\Irr(Y_\la/Y_{\w \la})\}=\Irr(Y_\la\mid \eta_0)$. We single out an element in this set by fixing an extension of $\eta_0$ to $Y_{\la,\eta_0}$. 

We observe that the map $\wt X_\la \lra \Lin(Y_\la)$ given by 
$x\mapsto\nu_{\la,x}$ is a morphism. As $[Y/X, \wt X/X]=1$ we observe that $Y_{\wt \la}$ is independent of the choice of the extension $\wt \la$ of $\la$ to $\wt X_\la$. We write $Y^\circ_\la$ for this group. We obtain an isomorphism between $\wt X_\la/\wt X_{\La(\la)}$ and $\Lin(Y_\la/Y_\la^\circ)$. Note that this also implies that $Y_\la/Y_\la^\circ$ is abelian. If $\wt X/X$ is cyclic, then $Y_\la/Y_{\la^\circ}$ is cyclic as well. Recall $\XX=\Irr(X\mid \XX_0)$. This leads us to the following assumptions.
\begin{notation}\label{not2}
For $\la\in \XX$ set $\ov Y_\la:=Y_\la/X$, $\ov A_\la:= A_\la/X$, and $\overline Y^\circ _\la:=Y_\wla/X$, where $\wla\in\Irr(\wt X_\la\mid \la)$. (Note that $\ov Y^\circ_\la$ is independent of the choice of $\wla$ since $[Y/X,\wt X/X]=1$. Hence $\ov Y^\circ_\la$ is well-defined.)
Observe $\ov Y_\la^\circ \unlhd \ov A_\la$.

Assume that for every $\la\in\XX$ there exists some extension map $\wh \Psi_\la$ \wrt $\ov Y^\circ_{\la}\unlhd \ov A_\la$ such that the family of extension maps satisfies 
\begin{align} \label{eq_Psi} 
(\wh \Psi_\la (\eta_0)) ^y= \wh \Psi_{\la^y}(\eta_0^y) 
\text{ for every }y\in A, \la\in\Irr(X\mid \XX_0)
\text{ and }\eta_0\in\Irr(\ov Y^\circ _{\la}).\end{align}
We denote by $\Psi_\la$ ($\la\in\XX$) the extension map \wrt $\ov Y_\la^\circ \unlhd \ov Y_\la$ obtained from $\wh \Psi_\la$ via restriction, see \Cref{extmap_restr}. 
\end{notation}
For this situation, we prove the following statement. 
\begin{prop}\label{prop2_7}
Assume the situation of Notation \ref{not1} and \ref{not2}. 
\begin{enumerate}
\item There exists some $\Lin(\wt Y/Y)\rtimes \wt A$-equivariant extension map $\wt \La$ \wrt $\wt X\unlhd \wt Y$ for $\wt \XX:=\Irr(\wt X\mid \XX_0)$. 
\item In the situation of \ref{not2}, there exists some $A$-stable $\wt Y$-transversal $\YY$ in $\Irr(Y\mid \XX)$ such that there exists some extension map $\Upsilon$ \wrt $Y\unlhd A$ for $\YY$. 

Moreover, if some $x\in \Z(A)$ satisfies $xX \in \ker(\wh\Psi_\la(\eta_0))$ and $x\in\ker(\wh \Lambda_0(\la_0))$ for every $\la_0\in\XX_0$, $\la \in \Irr(X\mid \la_0)$ and $\eta_0\in \Irr(\ov Y^\circ_\la)$, then $\Upsilon$ can be chosen to satisfy 
\[ x\in \ker(\Upsilon(\chi)) \text{ for every }\chi\in \YY. \]
\end{enumerate}
\end{prop}
\begin{proof}
We see that $A$ and $\wt X$ act on $\frakP$. Let 
\[ \mathfrak P_0:=\{(\la,\Psi_\la(\eta_0)^{\ov Y_\la})\mid \la \in \XX, \eta_0\in\Irr(\ov Y^\circ_{\la}) \}\subseteq \mathfrak P.\] 
Since the family of extension maps $\{\Psi_\la\}_{\la\in\XX}$ satisfies various equivariance properties, $\mathfrak P_0$ is $A$-stable and a union of $Y$-orbits. As $\La$ is $A$-equivariant, the map $\Pi$ from \cref{rem3_4} is $A$-equivariant and hence $\YY:=\Pi(\mathfrak P_0) $
is $A$-stable, as well. 

Next we show that $\YY$ is a $\wt Y$-transversal in $\Irr(Y\mid \XX)$ and equivalently a $\wt X$-transversal.
In order to study the $\wt X$-orbit containing $\chi=\Pi(\la,\eta)$, it is sufficient to consider the $\wt X_\la$-orbit.
For $x\in \wt X_\la$ we have 
\[ \Pi(\la,\eta)^x = ((\Lambda(\la)\eta)^Y)^x= (\Lambda(\la)^x \eta^x)^Y= (\Lambda(\la)\nu_{\la,x}\eta)^Y . \]
Assume that this character is in $\mathbb Y=\Pi(\frak P_0)$ and hence $\nu_{\la,x}\eta \in \{ \Psi_\la(\eta_0')^{\ov Y_\la} \mid \eta'_0\in \Irr(\ov Y^\circ_\la)\}$. Let $\eta_0\in\Irr(\ov Y_\la^\circ)$ with $\eta\in\Irr(\ov Y_\la\mid \eta_0)$. Note 
$\nu_{\la,x}\eta\in \Irr(\ov Y_\la\mid \eta_0)$ and 
\[\{ \Psi_\la(\eta_0')^{\ov Y_\la} \mid \eta'_0\in \Irr(\ov Y^\circ_\la) \}\cap
\Irr(\ov Y_\la\mid \eta_0)= \{ \Psi_\la(\eta_0)^{\ov Y_\la} \},\] 
since according to \Cref{not2}, $y\in \ov Y_\la$ satisfies
\[ 
\Psi_\la(\eta_0)^y=\Psi_\la(\eta_0^y) \text{ and } 
\Psi_\la(\eta_0)^{\ov Y_\la}=\Psi_\la(\eta_0^y)^{\ov Y_\la}.
\]
This leads to $\nu_{\la,x}\eta=\eta$ and $\chi^x=\chi$. 

By the above, $\Pi(\la,\eta)^x=\Pi(\la, \nu_{\la,x} \eta)$ and hence the $\wt X$-orbit of 
$\Pi(\la,\eta)$ consists of the characters $\Pi(\la,\eta')$, where $ \eta'$ is in the $\Lin(Y_\la/Y_{\la^\circ})$-orbit of $\eta $. As the 
$\Lin(Y_\la/Y_\la^\circ)$-orbit of $\eta$ coincides with $\Irr(Y_\la/X \mid \eta_0)$ we see that the $\wt X$-orbit of $\Pi(\la,\eta)$ is 
\[ \{ \Pi(\la,\eta') \mid \eta'\in \Irr(Y_\la/X \mid \eta_0) \} .\]
The intersection of the $\wt X$-orbit containing $\Pi(\la,\eta)$ and $\YY$ contains only 
\[ \Pi(\la, \Psi_\la(\eta_0)^{Y_\la/X} ).\]
We observe that $\YY$ is an $A$-stable $\wt X$-transversal in $\Irr(Y\mid \XX)$. 

At last we are concerned with the Clifford theory of the characters of $\YY$ \wrt $Y\unlhd A$. 
Let $\chi=\Pi(\la,\eta) \in \YY$ and $\eta_0\in\Irr(\restr \eta|{\ov Y_\la})$. Then $\wh \La(\la)$ is an extension of $\Lambda(\la)$ by the definition of $\Lambda$ in the proof of \Cref{prop_ext_maps}. The character $\wh \eta:=\wh \Psi_\la(\eta_0)^{\ov A_{\la,\eta}}$ is an extension of $\eta$ to $\ov A_{\la,\eta}=\ov A_{\la,\eta_0} \ov Y_\la$. The character $\wt \chi:=(\restr\wh \La(\la)|{A_{\chi,\la}} \wh \eta)^{A_\chi}$ is irreducible and an extension of $\chi$ to $A_\chi$. 
We define the extension map $\Upsilon$ \wrt $Y\unlhd A$ for $\YY$
via $\chi\mapsto \wt \chi$, respectively via
\[ 
\Pi(\la,\Psi_\la(\eta_0)^{\ov Y_\la}) \longmapsto
\left(\restr\wh \La(\la)|{A_{\chi,\la}} \wh \Psi_\la(\eta_0)^{\ov A_{\la,\eta}} \right)^{A_\chi}
\]
The map is well-defined because of the equality \eqref{eq_Psi}: 
Given $\chi\in \YY$ the pair $(\la, \eta_0)$ is only determined up to $Y$-conjugation. 
On the other hand, $Y$-conjugate pairs of characters lead to the same value of $\Upsilon $. Hence \maex holds \wrt $Y\unlhd A$ for $\YY$. 
\end{proof}

\subsection{Action of Galois automorphisms}\label{sec3B}
To verify the inductive McKay--Navarro condition (\Cref{crit_iGM}), we must ensure 
that extension maps respect both group automorphisms \emph{and} Galois automorphisms. 
The challenge is that $\cHl$ acts on character values (not on group elements), yet 
must be compatible with automorphisms of normalizers. 

This subsection develops the technical machinery to achieve this compatibility. 
The key idea is to combine group automorphisms and Galois elements into a single 
mixed action, then verify that the transversals and extension maps constructed in 
\Cref{sec3} remain stable under this combined action.

We study the situation of \Cref{not1}, focusing on the action of Galois automorphisms 
on $\Irr(Y\mid \XX_0)$.
In the situation it turns out to be useful to combine the action of a such Galois automorphism with the action of the group automorphism, which the also acts on the characters. We introduce q subgroup $\cH'\leq \Aut(\wt A)_{\wt X, A_0,Y}\times \Gal(\QQ^\text{ab}/\QQ)$. As $\Aut(\wt A)_{\wt X,A_0,Y}$ acts on $Y$, the group $\cH'$ acts on $\Irr(Y)$ as explained in \Cref{not_act_char}.
We continue to assume the groups and extension maps be given and constructed as in the subsection before, in particular in \ref{not1}. 
Since the parametrization of $\Irr(Y\mid \XX_0)$ depends on the extension maps $\wh \La$ and $\wh \Psi_\la$, we make several assumptions on the interaction of $\cH'$ and those extension maps. 
\begin{notation}\label{not3}
Let $\cH'\leq \Aut(\wt A)_{\wt X, A_0,Y}\times \Gal(\QQ^\text{ab}/\QQ)$, denote by $\cH'_{Aut}$ the projection of $\cH'$ to $\Aut(\wt A)_{\wt X,A_0}$ and by $\cH'_{\calG}$ the projection of $\cH'$ to $\Gal(\QQ^\text{ab}/\QQ)$. 
Assume: 
\begin{asslist}
\item $\XX_0$ is $\cH'$-stable with regard to the action of $\cH'$ on $\Irr(X_0)$ given by \Cref{not_act_char};
\item $\La_0$ is $\cH'$-equivariant; and 
\item $\cH'_{Aut}$ acts trivially on $X$ and $A/X$.
\end{asslist}
\end{notation}

Before proving that this implies that $\mathbb Y$ from \Cref{prop2_7} is $\cH'$-stable, let us first make the following observations. 
\begin{lem} \label{lem2_11}
Let $\cH'$ be as in \Cref{not3}. Then the extension maps $\La$ and $\wt \La$ from \Cref{prop_ext_maps} 
are $\cH'$-equivariant.
If the automorphisms induced on $Y$ by $\cH'_{Aut}\leq \Aut(\wt A)$ are inner automorphisms, then $\wt \La$ is $\cH'_\calG$-equivariant. 
\end{lem}
\begin{proof} We study $\La(\la)$ for some $\la\in \XX$.
Let $\la_0\in \XX_0$ with $\la\in\Irr(X\mid \la_0)$
and $\si\in \cH'$. Then $
(\restr \La_0(\la_0)|{Y_{0,\la}})^\si= \restr \La_0(\la_0^\si)|{Y_{0,\la}}$ is a constituent of $\restr \La(\la)^\si|{Y_{0,\la}}$ as $Y$ is $\cH'_{Aut}$-stable. Analogously $\La(\la^\si)$ is an extension of $\la^\si$ and 
$\restr \La_0(\la_0^\si)|{Y_{0,\la}}$ is a constituent of $\restr \La(\la^\si)|{Y_{0,\la}}$. 
Hence the map $\la \mapsto \La(\la^{\si^{-1}})^\si$ 
defines an extension map $\La'$ \wrt $X\unlhd Y$ for $\XX$ with the property that 
$\restr \La_0(\la_0)|{Y_{0,\la_0}}$ 
is a constituent of $\restr \La'(\la)|{Y_{0,\la}}$. Hence $\La=\La'$ because of the uniqueness described in \Cref{prop_ext_maps}. This proves that $\La$ is $\cH'$-equivariant. 

The same argument shows that the extension map $\wt \La$ \wrt $\wt X\unlhd \wt Y$ from \Cref{prop_ext_maps}(c) is $\cH'$-equivariant as well. As $\wt \La$ 
is automatically $\wt Y$-equivariant, the $\cH'$-equivariance implies that $\wt \La$ is also $\cH'_\calG$-equivariant.
\end{proof}

We now consider the Galois action on the transversal. 
\begin{prop}\label{prop_tools}
Assume \Cref{not3}. If additionally 
\begin{asslist}
\item for every $\la\in \XX$ and $\eta_0\in \Irr(\ov Y_\la^\circ)$, the character $\wh \Psi_{\la}(\eta_0)$ is $\cH'_{\calG}$-fixed; and
\item$\Psi_\la=\Psi_{\la^\si}$ for every $\la\in\XX$ and $\si\in\cH'$,
\end{asslist}
then the set $\YY$ from \Cref{prop2_7} is $\cH'$-stable. 
\end{prop}

\begin{proof}
Let $\si\in \cH'$ and $\chi\in\YY$ with $\chi=\Pi(\la,\eta)$. Let $\eta_0$ such that $\eta=\Psi_\la(\eta_0)^{\ov Y_\la}$. By the construction of $\Pi$ we see that $\Pi$ is $\cH'$-equivariant since $\Lambda$ is $\cH'$-equivariant. The character $\eta$ is $\cH'$-fixed by the assumption. 
The assumptions from \Cref{not3} imply that 
$\ov Y_\la=\ov Y_{\la^\si}$ and $\Psi_\la(\eta_0)=\Psi_{\la^\si}(\eta_0)$. 

Hence 
\[ \chi^\si=\Pi(\la^\si,\eta^\si)= \Pi(\la^\si, \eta)=
\Pi(\la^\si, \Psi_{\la}(\eta_0)^{\ov Y_\la})= 
\Pi(\la^\si, \Psi_{\la^\si}(\eta_0)^{\ov Y_{\la^\si}})
\in \YY. 
\]
This shows that $\YY$ is also $\cH'$-stable.
\end{proof}

In view of the inductive McKay--Navarro condition we also introduce an extension map $\Upsilon$ \wrt $Y\unlhd A$ for $\YY$ and describe the action of $\cH'$ on the extensions. Recall the commutator notation from \Cref{MaxExt} in the case of extended characters.
\begin{prop}\label{prop2_15}
Let $\la\in\XX$, $\eta_0\in\Irr(\ov Y_{\la}^\circ)$, $\eta:=\Psi_\la(\eta_0)^{\ov Y_\la}$ and $\chi:=\Pi(\la,\eta)$. 
Let $\si\in \cH'$, $a\in A$ and $a_0\in A_0\cap a X$, such that $\la^{\si a}=\la$ and $\eta^{\si a}=\eta$. 
\begin{thmlist}
\item Then
$ \restr [\Upsilon(\chi),\si a]|{A_{\chi,\la}}=
\restr [\wh \La(\la),\si a]|{A_{\chi,\la}} $.
\item Assume that $X$ is abelian. Then 
$\restr [\wh \La(\la),\si a]|{A_{0,\la}}= 
\restr [\wh \La_0(\la_0),\si a_0]|{A_{0,\la}}$ for $\la_0:=\restr \la|{X_0}$.
\item Assume that $X$ is abelian, $A_0=Y_0 E'$ with for some $E'\leq \Z(A_0)$ and that $\wh \La_0$ is defined as in \Cref{rem32}(d) using a set of characters $\{\mu_\nu\}_{\nu\in \Irr(Y_0\cap E')}\subseteq \Irr(E')$. Then 
\[ \restr [\wh \La(\la),\si a]|{E'_{\la}}= 
\restr [\mu_\nu,\si]|{E'_{\la}}, \]
where $\nu:=\restr \La_0(\la_0)|{Y_0\cap E'}$.
\end{thmlist}
\end{prop}
\begin{proof}
By definition of $\Upsilon$ we have 
\begin{align}\label{Ups_def}
\Upsilon(\chi)= 
(\restr \wh \Lambda(\la)|{A_{\chi,\la}}
\wh \eta)^{A_\chi}
\end{align}
where $\wh \eta=\wh\Psi_\la(\eta_0)^{A_{\chi,\la}}$. 
By construction, $\wh\Psi_\la(\eta_0)^{\si a}=
\wh\Psi_{\la^{\si a}}(\eta_0^{\si a})= 
\wh\Psi_\la(\eta_0^{\si a})$. 
Note that by \Cref{not3} the character $\eta_0$ is $\si$-invariant and hence 
$\wh\Psi_\la(\eta_0)^{\si a} =\wh\Psi_{\la}(\eta_0^{ a}) $. Without loss of generality we can assume $\eta_0^a=\eta_0$ and hence $\wh\Psi_{\la}(\eta_0^{ a})= \wh\Psi_{\la}(\eta_0)$ and $\wh \eta^{\si a}=\wh \eta$. 

We see that 
\[ \Upsilon(\chi)^{\si a}=
((\restr \wh \Lambda(\la)|{A_{\chi,\la}}
\wh \eta )^{A_\chi})^{\si a}=
(\restr \wh \Lambda(\la)^{\si a}|{A_{\chi,\la}}
\wh \eta ^{\si a})^{A_\chi}=
(\restr \wh \Lambda(\la)^{\si a}|{A_{\chi,\la}}
\wh \eta )^{A_\chi}.
\]
Let $\mu \in \Irr(Y A_\la)$ with $Y\leq \ker(\mu)$ such that 
$\wh \Lambda(\la)^{\si a}= 
\restr \wh \Lambda(\la)|{A_{\chi,\la}} \mu$. 
Observe that this defines $\mu$ uniquely. Then 
\[ \Upsilon(\chi)^{\si a}=
(\restr \wh \Lambda(\la)^{\si a}|{A_{\chi,\la}}
\wh \eta )^{A_\chi}=
(\restr \wh \Lambda(\la) |{A_{\chi,\la}}
\restr\mu|{A_{\chi,\la}}
\wh \eta )^{A_\chi}=
(\restr \wh \Lambda(\la) |{A_{\chi,\la}}
\wh \eta )^{A_\chi} \restr \mu|{A_{\chi}}.\]
This proves the statement in part (a).

By the construction of $\wh\Lambda$ we have $
\restr \wh \Lambda(\la)|{A_{0,\la}}=
\restr \wh \Lambda_0(\la_0)|{A_{0,\la}}$ and this implies the stated equality 
$\restr [\wh \La(\la),\si a]|{A_{0,\la}}= 
\restr [\wh \La_0(\la_0),\si a]|{A_{0,\la}}$ from (b).

For part (c) observe that $\wh \La(\la)$ and $\wh \La_0(\la_0)$ satisfy $\restr \wh \La(\la)|{E'_\la}= \restr \wh \La_0(\la_0)|{E'_\la}=\restr \mu_\nu|{E'_\la}$. 
This implies the equality 
\[ \restr [\wh \La(\la),\si a]|{E'_{\la}}= 
\restr [\mu_\nu,\si a_0]|{E'_{\la}}, \]
Because of $[E',a_0]=1$ the actions of $a_0 \si$ and $\si$ coincide, leading to 
$\restr [\mu_\nu,\si a_0]|{E'_{\la}}= \restr [\mu_\nu,\si]|{E'_{\la}}$. 
\end{proof}

\section{Generalities for the regular case}
\label{sec4}

In the following we use the notation of Sect. \ref{2C} concerning $\ell$, $\bG$, $d$ and $\bS$.
To prove the statement in \Cref{thm1_1} we distinguish cases according to the value of $d$.
The present Section assumes that $\Cent_\bG(\bS)$ is a torus.
For this situation, we give a criterion ensuring Conditions A$(d)_{\cH_{\ell,t}}$ and B$(d)_\cHl$, see \Cref{dreg_crit}.
The proof applies the considerations from \Cref{sec3} and provides an analogue of \cite[Thm.~4.3]{CS19}.

\subsection{Some conditions when $d$ is regular}
The previous section collected the character-theoretic considerations required. We apply it now by choosing $Y$ the normalizer of a Sylow torus of $(\bG,F)$ and obtain the criterion. 
The aim of this section is to determine precisely which computations are required to obtain \Cref{thm1_1} when $d$ is regular for $(\bG,F)$.
We now make more precise the notation for $G$ and $E(G)$.

Recall $F \colon \bG \to\bG$ is a Frobenius endomorphism defining some 
$\mathbb{F}_q$-structure on $\bG$ stabilizing $\bT$, such that the bijective endomorphism of $\bG$ induced by $F$ is also induced by some element of $E'(\bG)$. We identify $F$ with an element of $E'(\bG)$. 

\begin{notation}
Let $V:=\spa{\n_\al(\pm 1)\mid \al\in\Phi}$ and $H:=V\cap \bT$. Then the group $E'(\bG)$ from \ref{not2_3} stabilizes $V$ and $\bT$ in all cases. It fixes $V$ pointwise if $\bG$ has no non-trivial graph automorphism or $\bG$ is of type $\tA_{l-1}$. 

Let $e\geq 1$. Whenever $K\leq \bG^{F^e}$, we can conjugate elements of $K$ with $E'(\bG^{F^e})$. Moreover for any $u\in \bG$ with $[E'(\bG),u]\leq \Z(\bG)^{uF}$ and $F\in  \Z(E'(\bG))$ the group $E'(\bG)$ acts on $\bG^{uF}$ and $\wbG^{uF}$ with $\Cent_{\bG^{uF}E'(\bG)}(\bG^{uF})=\Z(\bG)^{uF} \spa{uF}$. 

The action of $\widetilde{\bG}^F$ on $\GF$ by conjugation provides all 
\emph{diagonal automorphisms} of $\GF$, while $\wt\bG^F \EGF$ is a subgroup of $\wGF \rtimes \Aut(\wGF)$ and induces the whole $\Aut(\GF)$ on $\GF$ in the case where $\GF$ is quasi-simple and not of type $\tB_2$, $\tG_2$ or $\F_4$, see \cite[Thm.~2.5.12]{GLS3}.
\end{notation}

Recall $E(\bG)$ was the subgroup of bijective endomorphisms of $\bG$ generated by $F_p$ and graph automorphisms. 
If $\bG$ is not of type $\tA_{l-1}$, we defined  $E'(\bG)$ as $E(\bG)$.
For $\bG$ of type $\tA_{l-1}$, we denoted by $E'(\bG)$  the subgroup of bijective endomorphisms of $\bG$ generated either by $F_p$ and $v_0\gamma$, or $F_0$ and $\gamma_0$, where $\gamma_0$, $\gamma$ and $v_0$ are as in \Cref{not2_3}. Next we specify the choice of $E'(\bG)$. 
Let $\eps\in\{\pm 1\}$ such that $\GF=\SL_l(\eps q)$ and set  $d_0:=d_\ell(\eps q)$ , the order of $\eps q$ in $(\ZZ/\ell \ZZ)^\times$.

\begin{notation}\label{not4_2}
If $\bG$ is of type $\tA_{l-1}$, then we set $d_0:=d_\ell(\eps q)$ and choose
$E'(\bG)$ such that 
\[ 
E'(\bG)=\begin{cases} \spa{F_p, \gamma_0}& \text{, if } \eps=1 \text{ or } d_0 \not \equiv 2 \pmod 4;\\
\spa{F_p, v_0 \gamma}& \text{otherwise.}
\end{cases}\]
Recall $\gamma_0$ is the automorphism given by transpose-inverse (see also \cite[3.2]{CS17A});  $v_0\in \bG$ is a matrix with $v_0^2=(-\IEins_l)^{l+1}$. 
\end{notation}

Then we observe that $E'(\bG)$ stabilizes $\bT$ and moreover $[V,E'(\bG)]=1$. Recall $F$ acts as an element of $E'(\bG)$ on $\bG$, i.e. $F\in \{ F_q,F_q\circ \gamma_0,F_qv_0 \gamma\}$. We identify $F$ always with an element in $ E'(\bG)$. Recall $d:=d_\ell(q)$.

\begin{rem}
Let $u\in \bG$ and $t\in \wbT$. If $[t,uF]\in \Cent_{\Z(\bG)}(E'(\bG))$ has order $e$, then $[t,(uF)^e ]=1$.
\end{rem}

For the construction of Sylow $d$-tori of $(\bG,F)$ we use $\zeta$-regular elements of $W=V/H$ and $W\varphi_0$ from \cite[Def.~5.10]{Br}, where $\varphi_0$ is the symmetry of the root system induced by $F$ and $\zeta\in \CC$ is a root of $1$.
The conditions $A(d)$ and $B(d)$ (without taking into account any $\cH$) were proven by showing the following statement. 
\begin{prop}\label{dreg_crit_alt}
Let $\bG$, $\bT$, $F:\bG\lra \bG$ and $d:=d_\ell(q)$. Assume that $d$ is regular for $(\bG,F)$. Assume that there exists an element $u \in V$ with the following properties
\begin{asslist}
	\item
 The element $u$ satisfies: 
\begin{enumerate}
\item[(i.1)] $\rho (u)\varphi_0\in W\varphi_0$ is 
 a $\zeta$-regular element of $W\varphi_0$ for some $\zeta\in \CC^\times$ of order $d$, where 
$\varphi_0$ is the automorphism of $X(\bT)$ such that $F$ acts as $q\varphi_0$ on $X(\bT)$. 
\item[(i.2)] $\rho(V_d) =W_d$ for ${V_d} := V ^{uF}$ and ${W_d}:= \Cent_W (\rho(u)\varphi_0)$.
\end{enumerate}
	\item Let $H_d:= H^{uF}$, and $\wh V_d:=(V E'(\bG) )^{uF}/\spa{uF}$. One of the following holds:
 \begin{enumerate}
 \item[(ii.1)] there exists an extension map $\wh\Lambda_0$ with respect to $H_d \unlhd \wh V_d$;
 \item[(ii.2)] $\wh V_d=\Z(\wh V_d) V_d$ and there exists some extension map $\La_0$ \wrt $H_d\unlhd V_d$.
 \end{enumerate}
	\item Let $T:=\bT^{uF}$, $\wt T:=\wt\bT^{uF}$ and $N:=\NNN_{\bG^{uF}}(\bT)$.
 Moreover, let $\wh G:=(\bG^{uF} E'(\bG))/\spa{uF}$, $\wh N:=\NNN_{\wh G}(\bT)$ and $\wh W :=\wh N/T$. 
 For $\wt \xi\in \Irr(\wt T )$ and $\xi:=\restr \wt \xi|{T}$, 
every $\eta_0\in\Irr(W_{\wt \xi})$ has an extension $\wt \eta_0$ to $(\wh W_ \xi)_{\eta_0}$.
\end{asslist}
 Then the Sylow $d$-torus $\bS$ of $(\bT,uF)$ is a Sylow $d$-torus of $(\bG,uF)$, and the associated groups satisfy
\begin{align*}
N &= \NNN_{\bG^{uF}}(\bS), &
\wh N &= \NNN_{\wh G}(\bS), &\text{ and }
\wt N &= \wt T N = \NNN_{\wbG^{uF}}(\bS).
\end{align*}
\begin{thmlist}
\item There exists a $\wh N$-stable $\wt N$-transversal $\TT$ in $\Irr(N)$ such that \maex\ holds with respect to $N\unlhd \wh N$ for $\TT$;
\item there exists a $\wh N$-equivariant extension map $\La$ with respect to $T\unlhd N$; and
\item there exists a $\Lin(\wt N/ N)\rtimes \wh N$-equivariant extension map $\wt \La$ with respect to $\wt T\unlhd \wt N$.
\end{thmlist}
\end{prop}
Part (a) implies Condition A$(d)$, while part (c) ensures Condition B$(d)$ from \cite[Def. 2.2]{CS19}. 

\begin{proof} The ranks of the Sylow $d$-torus of $(\bG,F)$ and $(\bT,F)$ coincide because of the properties in (i), see also Section~5 of \cite{CS17A} for example. 

The existence of $\TT$, $\La$ and $\wt \La$ then follows from (a) via an application of \Cref{prop2_7}. We apply the considerations of Section 3: 
Thereby we take $\NNN_{\wh G}(\bS)$ as $\wt A$ with the subgroup $\wt T$ as $\wt X$, $A_0$ as $\wh V_d$ and $Y$ as $N$. 
We see that $\wh V_d \wt T= \NNN_{\wh G}(\bS)$ and $N=\wt T V_d$, as required in \ref{not1}(i.1). Then $\wt T$ is abelian and by \Cref{rem32}(d) the requirements in (i.2), (ii.1) 
and (ii.3) hold with 
$\XX_0:=\Irr(X_0)$. 
The extension map $\wh \La_0$ from (ii) is necessary for \ref{not1}(ii.2). 
Straightforward calculations (see also the details of the proof of \Cref{dreg_crit}) show that Part (iii) ensures that the extension
maps required in \ref{not2} can be chosen. Then \Cref{prop_ext_maps} and \Cref{prop2_7} imply the statement in (c). 
\end{proof}

\begin{rem} 
An element $u$ as required in the above \Cref{dreg_crit_alt} exists whenever $\GF\cong\SL_l(\pm q)$. This follows from the computations in Section 5 of \cite{CS17A}, where $\bG$ is of type $\tA$. Part (i) follows from Proposition 5.5 of \cite{CS17A} where $u$ is the element $v$, 
the extension map $\wh \Lambda_0$ of (ii) can be found in the proof \cite[5.9]{CS17A}, constructing first $\La_0$ and then using $\wh V_d=\Z(\wh V_d) V_d$, see also \Cref{rem32}(d).
The statement in (iii) is ensured by Proposition 5.12 of \cite{CS17A}.
\end{rem}

The assumptions of \Cref{dreg_crit_alt} hold, when $d$ is regular for $(\bG,F)$ of type $\neq \tD$,
or $d$ is doubly regular for $(\bG,F)$, if $\GF\in \{\tDlsc(q), \tw 2\tDlsc(q)\}$. This has been verified in \cite[Sec.~5]{CS17C}, \cite[Sec.~5 and 6.2]{CS19} and \cite[Sec.~4]{CS26}. 

\begin{prop}\label{dreg_crit}
In the situation of \Cref{dreg_crit_alt} let $\cH'\leq \NNN_{\wbT}(V)\times \cHl$. Set $\cH_0:= (\cH'\NNN_\wbT(V))\cap \cHl$ and $ T':= (\cH'\cHl)\cap \wbT$. Assume the following statements:
\begin{asslist}
 \item $[T',E'(\bG)] \leq \Cent_{\Z(\bG)^F}(E'(\bG))$ and $[T', uF] \leq \Cent_{\Z(\bG)^F}(E'(\bG))$. 
	\item $\La_0$ is $\cH'$-equivariant, where $\La_0$ is the extension map \wrt $H_d\unlhd V_d$ from \Cref{dreg_crit_alt}(ii.2) or obtained from $\wh \La_0$ given in \ref{dreg_crit_alt}(ii.1) via restriction. 
	\item For $\wt \xi\in \Irr(\wt T )$ and $\xi:=\restr \wt \xi|{T}$, 
every $\eta_0\in\Irr(W_{\wt \xi})$ has an $\cH_0$-fixed $(\wh W_{\xi^{\cH_0}})_{\eta_0}$-invariant extension $\wt \eta_0$ to $(\wh W_ \xi)_{\eta_0}$ 
where $\xi^{\cH_0}$ is the sum of all $\cH_0$-conjugates of $\xi$. 
\end{asslist}
Then one can choose in \Cref{dreg_crit_alt} the set $\TT$ to be additionally $\cH'$-stable, $\La$ to be $\cH'$-equivariant and $\wt \La$ to be $\cH_0$-equivariant.
\end{prop}
 Note that there is no well-defined action of $T'$ on $\wh V_d$, whenever $e:=|[T', E'(\bG)]|\geq 2$.
\begin{proof}
The proof follows from an application of the results in \Cref{sec3B}, in particular \Cref{lem2_11} will provide the required property of $\wt \La$ and \Cref{prop_tools} is concerned with the properties of $\TT$. 
In order to apply these statements recall that already as explained in the proof of \Cref{dreg_crit_alt} the requirements from \Cref{not1} and \Cref{not2} have been ensured. 
In this context it is more useful 
to take $\NNN_{\wbG^{uF} E'(\bG)/\spa{(uF)^e}}(\bS)$ as $\wt A$ with subgroup $\wt T$ as $\wt X$, $\wh V_d$ as $A_0$ and $N$ as $Y$. As the considerations apply without any other changes we concentrate to explain how the assumptions here imply the requirements given in \ref{not3}. 

The assumptions in (i) ensure $[T',uF]\subseteq \Cent_{\Z(\bG)^F}(E'(\bG))$ and hence $[T',(uF)^e]=1$ for $e:=|[T',uF]|$. Then the group $T'$ stabilizes $(uF)^e$ and hence $\wh V_d^{(e)}:= V^{uF} E'(\bG)/\spa{(uF)^e}$ is stabilized by $T'$. Accordingly $\cH'$ acts on $\Irr(\wt A)$ for $\wt A=\NNN_{\wbG^{uF} E'(\bG)/\spa{(uF)^e}}(\bS)$. The group automorphisms induced by $\cH'$ stabilize $\wt T$ as they are given by $T'$-conjugation. Additionally note that $V$ is stabilized by $T'$ by the definition of $\cH'$ and then also that $\cH'$ acts on  $\Irr(\wh V_d)$. 

Note that by the definition of $\cH'$, Assumption \ref{not3}(iii) is satisfied and because of $\XX_0=\Irr(X_0)$ the requirement of \Cref{not3}(i) is satisfied. 

The automorphisms of $\wbG$ induced by $T'$ coincide with automorphisms induced by $\wGF$ and hence \Cref{lem2_11} shows that the extension map $\wt \La$ \wrt $\wt T\unlhd \wt N$ is $\cH_0$-equivariant. It also ensures the existence of the $\cH'$-equivariant extension map $\La$ \wrt $T \unlhd N$. 

For applying \Cref{prop_tools} we have to construct the extension maps $\Psi_\la$ ($\la\in\Irr(T)$) required there:
 we verify the assumptions from \Cref{not2}.
Let $\la\in\Irr(T)$ and $\wt \la\in\Irr(\wt T\mid \la)$. Then the groups $\ov A_\la$ and $\ov Y^\circ_\la$ from \ref{not2} satisfy 
\[ W_{\wt \la}= \ov Y^\circ_\la \text{ and } 
\wh W( \la) = \ov A_\la. \]
Let $\XX'$ be an $\cH_0 \wh N$-transversal in $\Irr(T)$. Take $\la\in \XX'$.
Using assumption (iii) we construct an extension map $\wh \Psi_\la$ for every $\la\in \XX'$ in the following way: we first define $\wh \Psi_\la$ on a $\wh W_{\la}$-transversal in $\Irr(W_\wla)$ with $\eta_0\mapsto\wt \eta_0$ and then obtain via conjugation a $\wh W_{\la}$-equivariant extension map $\wh \Psi_\la$. 
We see that $\wh \Psi_\la$ is $\cH_0$-equivariant and $W_{\la^{\cH_0}}$-equivariant by the assumptions on $\wt \eta_0$ in (iii).
Note that $(\cH_0\times \wh W)_\la\leq \cH_0 \wh W_{\la^{\cH_0}}$. Hence by construction $\wh \Psi_\la$ is $(\cH_0\times \wh W)_{\la}$-equivariant, as well. 
We obtain for every $n\in \cH_0\wh W$ via
\[ \wh \Psi_{\la^n}:=(\wh \Psi_\la)^n\]
an extension map $\wh \Psi_{\la^n}$. The map $\wh \Psi_{\la^n}$ only depends on $\la^n$ and not on the particular choice of $n$, as $(\wh \Psi_\la)^n=\wh \Psi_\la$ for every $n\in (\cH_0\times \wh W)_\la$. Additionally note that $\rho(u)F\in \ker(\wh\Psi_\la(\eta_0))$ for every $\la\in \XX_0'$ and $\eta_0\in\Irr(W_{\wt \la})$ for $\wt \la\in \Irr(\wt T\mid \la)$. This leads to $\rho(u)F\in \ker(\wh \Psi_\la(\eta_0))$ for every $\la\in\Irr(T)$, $\wla\in\Irr(\wt T\mid \la)$ and $\eta_0\in\Irr(W_\wla)$. 

In this way, we obtain for every $\la\in\Irr(T)$ an extension map $\wh \Psi_\la$ \wrt $W_{\wt \la} \unlhd \wh W_\la$. By construction, these extension maps satisfy $(\wh \Psi_{\la})^n=\wh \Psi_{\la^n}$ for every $\la\in \Irr(T)$ and $n\in \cH_0\times \wh W$. 
By this construction the assumptions made in \Cref{not2} and \Cref{prop_tools}(i) are satisfied.

We see that the character $\wh \Psi_\la(\eta_0)$ is $\cH_0$-fixed for every $\la\in \Irr(T)$, $\wt \la\in \Irr(\wt T\mid \la)$ and $\eta_0\in \Irr(W_{\wt \la})$ by assumption (iii). Hence \ref{prop_tools} (i) is satisfied. \Cref{prop_tools} ensures that there exists some $\wt N$-transversal $\TT$ in $\Irr(N)$ such that \maex holds \wrt $N\unlhd \wh N$. 
We obtain an extension map $\Upsilon$ \wrt $N\unlhd \wh N$ for $\TT$. We have to see that $uF \in \ker(\Upsilon(\chi))$ for $\chi\in\TT$. 
The assumptions in \Cref{prop2_7}(b) are ensured as 
$uF\in \ker(\wh\La_0(\la))$ for every $\la\in \Irr(H_d)$ 
and $uF\in \ker(\wt \eta_0)$ because of \ref{dreg_crit} (iii). 
\end{proof}

\begin{cor}\label{cor_cond_Ad_Bs}
Assume the situation of \Cref{thm_dreg} with $\cH'=\cH_{\ell,t}$ and $\cHl\subset \cH'\wbT$.
Then the Conditions A$(d)_{\cH''}$ and B$(d)_\cHl$ hold, where $\cH''=\cH_{\ell,t''}$ for some $t''\in \wbG$ with $t\bG=t''\bG$ and $\calL_{uF}(t)=\calL_F(t'')$.
In particular, $t$ and $t''$ induce diagonal automorphisms on $\GuF$ and $\GF$ respectively corresponding to the same element in $\Z(\bG)/[\Z(\bG),F]$.

Let $\bS_0$ be a Sylow $d$-torus of $(\bG,F)$. Set $\wt L_0:=\Cent_\wGF(\bS_0)$, 
$N_0:=\NNN_{\GF}(\bS_0)$, 
$\wt N_0:=\NNN_{\wGF}(\bS_0)$ and 
$\wh N_0:=\NNN_{\GF \EGF}(\bS_0)$.
Then there exists a $\Lin (\wt N_0/N_0)\rtimes (\wh N_0\times \cHl)$-equivariant extension map \wrt $\wt L_0\unlhd \wt N_0$.
\end{cor}
\begin{proof}
Recall that $\bS$ is a Sylow $d$-torus of $(\bG,uF)$. 
The groups $N$, $\wt N$ and $\wh N^{(e)}$  are all defined as the normalizer of $\bS$ in $\bG^{uF}$, $\wbG^{uF}$ and $\bG^{uF} E'(\bG)/\spa{(uF)^{(e)}}$, respectively. 

Let $g\in \bG$ be an element with $g^{-1} F(g)=u$ and 
$\iota: \wbG E'(\bG)\lra \wbG E'(\bG) $ be the isomorphism given by $x\mapsto x^g$. 

Note that $\iota^{-1}(\bS)$ is a Sylow $d$-torus of $(\bG,F)$. Without loss of generality we can assume that $\iota(\bS_0)=\bS$. Because of $\iota(\GF)=\bG^{uF}$ and $\iota(\wGF)=\wbG^{uF}$ we see that $N_0=\iota^{-1}(N)=\NNN_\GF(\bS_0)$ and $\wt N_0=\iota^{-1}(\wt N)=\NNN_\wGF(\bS_0)$. 
According to \cite[Lem.~6.11]{CS26}, $\iota$ induces an isomorphism between $\GF E'(\bG^{F^e})$ and $\bG^{uF}E'(\bG)/\spa{(uF)^e}$, respectively $\GF E'(\bG^{F^e})$ and $\bG^{uF}E'(\bG)/\spa{(uF)^e}$. 
Hence $\wh N_0=\NNN_{\GF E'(\bG^{F^e})}(\bS_0)$ is isomorphic to $\wh N^{(e)}$.
Accordingly, the character set $\TT$ from \Cref{dreg_crit}(a) defines via $\iota $ a $\wh N_0$-stable $\wt N_0$-transversal $\TT'$ in $\Irr(N_0)$. Analogously, we see how the extension map $\wt \Lambda$ ensures Condition B$(d)_\cHl$. 
\end{proof}

\subsection{On the extension map \wrt $N\unlhd \wh N^{(e)}$ for $\TT$}\label{sec4B}
Maximal extendibility holds \wrt $N\unlhd \wh N$ for the set $\TT$ from \Cref{dreg_crit}. Let $e:=|[T',uF]|$. We see that $T'$ acts on $\wh G^{(e)}:=\bG^{uF} E'(\bG)/\spa{(uF)^e}$, $\wh N^{(e)}:=\NNN_{\wh G^{(e)}}(\bS)$ and $\wh V^{(e)}:= \Cent_{V E'(\bG)}(uF)/\spa{(uF)^e} $.
Hence there exists an extension map $\Phi_\loc$ \wrt $N\unlhd \wh N^{(e)}$ for $\TT$. 
In the following we analyze how \Cref{prop2_15} can be used to determine $[\Phi_\loc(\chi),h]$ for $\chi\in \TT$ and $h\in (\wh N^{(e)}\cH')_\chi$ using the notation of \Cref{MaxExt}.

Note that $\wh V_d$ is a quotient of $\wh V_d^{(e)}$. We see that, if in the situation of \Cref{dreg_crit}, $\wh V_d= V_d E'$ for some $E'\leq \Z(\wh V_d)$ and $\wh \La_0$ is constructed using a fixed set of characters $\{\mu_\nu\}_{\nu\in \Irr(V_d\cap E')}$ as in \Cref{rem32}(d), then the commutator $[\Phi_\loc(\chi),h]$ can be computed explicitly.

\begin{cor} \label{cor4_4}
In the situation of \Cref{dreg_crit} assume that $\wh V_d= V_d E'$ for some $E'\leq \Z(\wh V_d)$ and that $\wh \La_0$ is constructed using a fixed set of characters $\{\mu_\nu\}_{\nu\in \Irr(V_d\cap E')}$ as in \Cref{rem32}(d). 
Let $E'^{(e)}\leq \Z(\wh V_d^{(e)})$ be the preimage of $E'$ via the natural epimorphism $\wh V_d^{(e)}\lra \wh V_d$. 
Write $ \mu'_\nu$ for the lift of $\mu_\nu$ to $E'^{(e)}$. 
Then there exists an extension map $\Phi_\loc$ \wrt $N\unlhd \wh N^{(e)}$ for $\TT$, such that 
for every $\la\in\Irr(H_d)$, $\chi\in\TT\cap \Irr(N\mid \la)$ and $x\in (\cH' \wh V^{(e)})_{\chi,\la} $ the following equality holds: 
\[ [\Phi_\loc(\chi), x]\Big \rceil_{\Z(G)E'_{\chi,\la}}
=\restr[ \mu_\nu,x]|{\Z(G)E'_{\chi,\la}},\] 
where $\nu:=\restr \La_0(\la)|{E'\cap \wh V}$.
Additionally $uF\in \ker(\Phi_\loc(\chi))$. 
\end{cor}
\begin{proof}
The claimed statement follows from \Cref{prop2_7} and \Cref{prop2_15}. \end{proof}

\section{Extension maps $\La_0$ \wrt $H_d\unlhd V_d$}\label{sec5}
The aim of this Section is to verify the assumptions of \Cref{dreg_crit}
for the groups considered where $\bG$ is of type A or C. For each type we fix an element $u$ satisfying
\Cref{dreg_crit_alt} and construct an element $t$ such that there exists an
$\cH_{\ell,t}$-equivariant extension map $\Lambda_0$ with respect to
$H_d\unlhd V_d$. 

We start with assuming that $\bG$ is of type $\tA_{l-1}$.
We consider here the doubly regular case, namely where $\ell\mid (\eps q)^l-1$. First we introduce the element $u$, then the extension map $\La_0$ and an element $t$ such that $\La_0$ is $\cH_{\ell,t}$ equivariant.

\subsection{Setup and notation for type $\tA_{l-1}$ in the doubly regular case}
For this and the following section, assume that $\bG$ is of type $\tA_{l-1}$ and
$F:\bG \to \bG$ is a Frobenius endomorphism defining an $\FF_q$-structure. 
Let $\eps\in\{\pm 1\}$ be such that $\GF \cong \SL_l(\eps q)$.

\begin{defi}\label{def_dreg}
Let $d:=d_\ell(q)$ and $d_0:=d_\ell(\eps q)$.  
We say that we are in the \emph{doubly regular} case for $(\bG,F)$ if $d_0\mid l$, or equivalently $\ell\mid (\eps q)^l-1$.
\end{defi}
Observe that $d_0$ is
determined by $d$ and $\eps$ as follows:
\[d_0 = 
\begin{cases}
d, & \text{if } 4\mid d \text{ or } \eps=1,\\[1mm]
\dfrac{d}{2}, & \text{if } d\equiv 2 \pmod 4 \text{ and } \eps=-1,\\[1mm]
2d, & \text{if $d$ is odd and } \eps=-1.
\end{cases}
\]
This notion of doubly regular is analogous to the one of doubly regular integers $d$ for $\tD_l^\eps(q)$ in \cite[Def.~4.4]{CS26}, which corresponds there to divisors of $2l$ such that $\eps =(-1)^{\frac{2l}d}$. 

Later we will see in the case of type A that the structure of $V_d$ is uniform in the doubly regular case.
We now verify  assumptions (i)-(ii) of \Cref{dreg_crit} for $(\bG,F)$ and $\ell$.

\begin{notation}
In the following let $\bG:=\SL_l(\FF)$, $\wbG:=\GL_l(\FF)$, $\bT$ be the group of diagonal matrices in $\bG$ and $V$  the subgroup of monomial matrices with entries $\pm 1$ in $\bG$.
\end{notation} 

Recall that $E'(\bG)$ from \ref{not4_2} is chosen such that 
\[ 
E'(\bG)=\begin{cases} \spa{F_p, \gamma_0}& \text{, if } 2\nmid d_0 \text{ or } 2\mid d;\\
\spa{F_p, v_0 \gamma}& \otw .
\end{cases}\]
By the assumptions on $F$ before we  see that $F$ acts as $F_q$ or $\gamma_0\circ F_q$ on $\bG$ and can be identified with $F_q$, $\gamma_0\circ F_q$ or $v_0\gamma \circ F_q$ in $E'(\bG)$.
Note $[F,E'(\bG)]=1$ and $[V,E'(\bG)]=1$.

\begin{notation}\label{not4_3}
Let $u_0\in \GL_{d_0}(\FF)$ be given by $u_0= p_0\, \diag(1,1,\ldots, 1, (-1)^{d_0+1} ) $, where $p_0\in\GL_{d_0}(\FF)$ is the permutation matrix associated to $(1,\ldots, d_0)$ and let $u\in {\GL}_l(\FF)$ be the following monomial matrix
\[ 
u = \begin{pmatrix}
	u_0 &&&\\
	&u_0&&&&\\
	&&\ddots&&&\\
	&&&&u_0
\end{pmatrix}
.\]
\end{notation}
Note $u^{d_0}=(-\IEins_l)^{d_0+1}$. 
The endomorphisms $F_q$ and $\gamma_0 F_q$ act as $q \id$ or $-q \id $ on $X(\bT)$. Hence $\varphi_0$ defined in \Cref{dreg_crit_alt} is $\pm \id_{X(\bT)}$. By \cite[5.1]{CS17A}, the element $u$ satisfies Assumption \ref{dreg_crit}(i): $\rho (u)\varphi_0\in W\varphi_0$ is 
 a $\zeta$-regular element of $W\varphi_0$ for some $\zeta\in \CC^\times$ of order $d$, and $\rho(V_d) =W_d$, where ${V_d} := V ^{uF}$ and ${W_d}:= \Cent_W (\rho(u)\varphi_0)$.

\begin{notation}\label{not54}
Assume $2\mid l$ and $2\nmid q$. Then let $t' \in \wbT$ be of order $ 2$ with $[t',u]=(-\IEins_l)^{d_0+1}$, such that $t'$ has an $\frac l 2 $-dimensional eigenspace to the eigenvalue $-1$. Thus $\det(t')=(-1)^{\frac l 2}$. 
Such an element $t'$ always exists: 
If $2\mid d_0$, we may take $t':=\diag(1,-1,1,-1,\ldots, -1)$. If $2\nmid d_0$, choose $t'=\diag(-1, \ldots ,-1, 1,\ldots 1)$ with $\frac l2 $ entries $-1$ satisfying $[t',uF]=1$. 
If $2\nmid l$ or $2\mid q$, we set $t':=1$. Let $H_d:=H^{uF}$. With these properties $t'H_d$ is uniquely defined, as $H_d$ contains all involutions commuting with $uF$ while the determinant and commutator define the $H_d$-coset. 

Let $t\in \wt\bT$ be defined by $t := (t')^{\frac{\ell-1}{2}}$, if $ 2\nmid d_0$, and $t := (t')^{\frac{\ell-1}{(d_0)_2}}$ otherwise
\end{notation}
By the above definition $t$ induces a diagonal automorphism of $\bG^{uF}$.

Recall the subgroups $\cHl$, $\cH_{\ell,0}$ and $\si_0\in \cHl$ from \ref{ssec_nt}, in particular $ \cH_{\ell,t'}=\spa{ \cH_{\ell,0}, \si_0t'}\leq \wbG\times \Gal(\QQ^\text{ab}/\QQ)$,

\begin{lem} 
Let $ T'=(\cH_{\ell,t'}\Gal(\QQ^\text{ab}/\QQ))\cap \wbT$
and $e:=|[T',uF]|$. Then:
\begin{thmlist}
 \item $[T', uF] \leq \Cent_{\Z(\bG)^F}(E'(\bG))$ and $[T', E'(\bG)]\leq \Z(\GF)$;
 \item $|T'|\leq 2$ and $e\leq 2$.
	\end{thmlist}
\end{lem}
\begin{proof}
By the definition of $t$ and $\cH_{\ell,t}$ we have $T':= \spa{t}$, $F(t')=t'$ and $[T',uF]\subseteq \spa{(-\IEins_l)^{d_0+1}}$. This group is fixed by $E'(\bG)$ and contained in $\Z(G)$.
\end{proof}

\subsection{Construction of the extension map $\La_0$} 
We keep $\bG:=\SL_l(\FF)$. Recall $V_d$ and $H_d$ from \Cref{dreg_crit_alt}, $t\in \bG$ from \Cref{not54}. By definition $\cH_{\ell,x}$ acts on $\Irr(J)$, whenever $\spa{x}$ normalizes $J$.

\begin{prop}\label{prop5_5}
Let $\cH':=\cH_{\ell,t}$. Then:
 \begin{thmlist}
 \item $\wh V_d=V_d E'$  and $E'\leq \Z(\wh V_d)$ for $ E':=E'(\bG)\spa{uF}/\spa{(uF)^e}$ with $E'\cap V_d=\spa{u}$ if $2\mid d_0$;
\item there exists some $\cH'$-equivariant 
extension map $\Lambda_0$ \wrt $H_d\unlhd V_d$ such that $\La_0(\la_0)(u)^{(d_0)_2}=\la_0((-\IEins_l)^{d_0+1})$. 
\end{thmlist}
\end{prop}
This proves that Assumptions~(i) and~(ii) of \Cref{dreg_crit} are satisfied.
\begin{proof}
First note that $\wh V_d= V_d \spa{F_p, \gamma_0}$ or $\wh V_d= V_d \spa{F_p, v_0\gamma}$ and $F_p$, $\gamma_0$ and $v_0\gamma$ act trivially on $V$. This proves $\wh V_d=V_d \Z(\wh V_d)$.

In the next step we construct an extension map $\La_0$ \wrt $H_d\unlhd V_d$ and deduce from it the required extension map. The proof is based on the one of \cite[Prop.~5.5]{CS17A}.

First assume $2\mid d_0$. Then $V_d\cong\Cy_{2d_0}\wr \Sym_a$ and $H_d\cong \Cy_2^a$ for $a:=\frac l {d_0}$. Hence $V_{d,\la}=\Cy_{2d_0}^a\rtimes Y$ for some Young subgroup $Y\leq \Sym_a$. 
The character $\la$ extends to a character $\wh\la\in\Irr(\Cy_{2d_0}^a)$ such that the order of $\wh\la$ is a power of $2$ and $\QQ(\wh\la)\subseteq \QQ_{(2d_0)_2}$. Moreover, we may choose $\wh\la$ to be $Y$-invariant.

Because of the wreath product structure $V_{d,\la}=\Cy_{2d_0}^a\rtimes Y$, there exists a unique extension $\wh\la'$ of $\wh\la$ to $V_{d,\la}$ satisfying $\wh\la'(Y)=1$. In particular, we obtain $\QQ(\wh\la')\subseteq \QQ_{(2d_0)_2}$. We define $\La_0(\la):=\wh\la'$.

Because of $d_0\mid (\ell-1)$ the character $\wh \La_0(\la)$ is always $\cH_{\ell,0}$-fixed and $\cHl$-fixed if additionally $2d_0\mid \ell-1$. This proves the given statement in this case. 

Assume next $2\mid d_0$ and $2d_0\nmid (\ell-1)$. Note that then $t=t'$. Studying the extensions of some character of $\Cy_2$ to $\Cy_{2d_0}$ we see that an extension has a field of values not contained in $\QQ_{d_0}$ if and only if the character is non-trivial. Hence 
 $\QQ(\wh \la)\not\subseteq \QQ_{(\ell-1)_2}$ if and only if $-1\in \la(H_d)$. Assume $a=1$. Then we observe that $V_d=\spa{u}$ with $u=u_0$ and $[\wh\la,\si_0]$ is a character of order $o(\la)$, the multiplicative order of $\la$. Easy computations show that $[\wh \la, t\si_0]=1$ in this case. 
Assume that $a\neq 1$. 
From the structure of $t'$ we see that $[\wh \la, \si_0t' ]=1$. Moreover $[Y,t']=1$. Hence $ \La_0(\la)$ is $\si_0 t$-invariant. By the definition of $\cH'$ we see that $\La_0(\la)$ is $\cH'$-fixed. Altogether this proves that $\La_0$ is an $\cH'$-equivariant extension map \wrt $H_d\unlhd V_d$. 

Next we assume $2\nmid d_0$ and construct for this case $\La_0$, an extension map \wrt $H_d\unlhd V_d$. 
Let $\wt \la\in \Irr(\wt H_d\mid\la)$, where $\wt H_d$ is the subgroup of $\wbT^{uF}$ consisting of diagonal matrices of order $1$ or $2$ and let $\wt V_d:=\wt H_d V_d$. Note that $\wt V_d$ is isomorphic to $\Cy_{2d_0}\wr \Sym_{\frac l {d_0}}$. Then $\wt \la$ has an extension $\wt \alpha$ to $ \wt V_{d,\wt \la}$ such that $\wt \al$ has order $1$ or $2$, see the proof of \cite[Prop 5.5]{CS17A}. Accordingly $\wt \al$ has only values $\pm 1$. As $u\in V_{d,\wt \la}$ we see that then $\al(u)=1$. 

If $V_{d,\la}= V_{d,\wt \la}$ then $\la$ has a rational extension to its stabilizer in $V_d$, given by the restriction of $\wt \al$. 
If $V_{d,\la}\neq V_{d,\wt \la}$ then $2\mid l$ and calculations show that
there exists some $x\in V_{d,\wt \la}\setminus V_{d,\la}$ with $x^2=-\IEins_l$. The element $\rho(x)$ is the product of $\frac{l} 2$ disjoint transpositions. Straightforward computations show that $\al:=\restr \wt\al|{V_{d,\wt\la}}$ is $x$-invariant. The extension $\wh \la$ of $\al$ to $V_{d,\la}$ satisfies $\QQ(\wh \la)=\QQ(\al,\wh \la(x))$ where $\wh \la(x)^2=\la (-\IEins_l)$. 

Accordingly, $\wh \la$ is $\cHl$-fixed if $4\mid (\ell-1)$ or $\la (-\IEins_l)=1$. If $4\mid (\ell-1)$, then $t'=1$ and $\cH'=\cHl$. If $\la(-\IEins_l)=1$ then $4\mid \frac l 2$ and $t'\in H_d$. 

If $\wh \la$ is not $\cHl$-fixed, then $4\nmid (\ell-1)$ and $\la(-\IEins_l)=-1$. Hence $t=t'$ and $\wh \la(x)$ is a primitive fourth root of $1$ and $2\nmid \frac l 2$. We observe that 
\[ \wh \la^{\si_0}(x)= -\wh\la(x)=\wh \la(-\IEins_l) \wh \la(x).\] 
On the other hand $\wh \la^{t'}(x)=\wh \la([t',x] x)=-\wh \la(x)$ as $-\IEins_l\in [H_d t',x]$. 
This shows that $\wh \la$ is $\si_0t'$-fixed and hence the obtained extension map $ \La_0$ \wrt $H_d\unlhd V_d$ is $\cH'$-equivariant.

The statement on the values of $\La_0(\la_0)(u)$ follows from the fact that $u^{d_0}=(-\IEins_l)^{d_0+1}$, and we have chosen $\La_0$ such that the order of $\La_0(\la_0)$ is always a power of $2$. 
\end{proof}

\subsection{Extension map \wrt $H_d\unlhd \wh V_d$}
Next we construct an extension map $\wh \La_0$ \wrt $H_d\unlhd \wh V_d^{(e)}$ such that $uF\in \ker(\wh\La_0(\la))$ for every $\la\in \Irr(H_d)$. Recall $\wh V_d^{(e)}$ was defined as $V_d E'(\bG)/\spa{(uF)^e}$. Recall $\gamma_0$ and the original graph automorphism $\gamma$ correspond to the same outer automorphism of $\bG$, while $E'(\bG)$ is defined as $\spa{F_p, \gamma_0}$ or $\spa{F_p, v_0 \gamma}$. Moreover $p^f=q$.

\begin{rem} 
Let $E'$ be the subgroup of $\wh V_d^{(e)}$ given by $E'(\bG)\spa{u}/\spa{(uF)^e}$, where $E'(\bG)$ is as in \Cref{not4_2}.
Note $\wh V_d^{(e)}= V_d E'$ and $E'\leq \Z(\wh V_d^{(e)})$. Thereby $E'\cap V_d\leq \spa{u,-\IEins_l}$. Hence \Cref{rem32}(d) applies: by fixing for every $\nu:=\restr \La_0(\la)|{\spa{u,-\IEins_l}}$ an extension $\mu_\nu\in\Irr(E')$ we obtain the extension map $\wh \La_0$ \wrt $H_d\unlhd \wh V_d^{(e)}$.

By the construction of $\La_0$ in \Cref{prop5_5} the occurring characters $\nu \in \Irr(\spa{u,-\IEins_l})$ are of $2$-power order. Because of the structure of $E'$ we can choose $\mu_\nu\in \Irr(E')$ with multiplicative order a power of $2$ and $\mu_\nu(uF)=1$. Here $uF\in \ker(\mu_\nu)$ is equivalent to $\mu_\nu(F)=\nu(u)^{-1}$. 

We choose $\mu_\nu$ according to the following table 
\begin{table}[h]
\centering
\begin{tabular}{|c|c|c|c|}
\hline
Condition & $E'(\bG)$ & $\mu_\nu(F_p)$ & $\mu_\nu(\gamma_0)$ or $\mu_\nu(v_0\gamma)$ \\
\hline
$2\nmid d_0$ & $\spa{F_p,\gamma_0}$ & $1$ & 1 \\
\hline
$2\mid d_0$ and $2\mid d$ & $\spa{F_p,\gamma_0}$  & $f_2$-th root of $\nu(u)^{-1}$  & $1$ \\
\hline
$2\mid d_0$ and $2\nmid d$ & $\spa{v_0\gamma, F_p}$ & $1$ & $\nu(u)^{-1}$ \\
\hline
\end{tabular}
\caption{Definition of $\mu_\nu$}
\end{table}

Via \Cref{rem32}(d) the extensions $\{\mu_\nu\}$ together with $\La_0$ define an extension map $\wh \La_0$ \wrt $H_d\unlhd \wh V_d^{(e)}$ with $\restr \wh \La_0(\la_0)|{E'}= \mu_\nu$ whenever $\restr \La_0(\la_0)|{\spa{u,-\IEins_l}}=\nu$ .
\end{rem}

We have already discussed that $t$ stabilizes $\wh V_d^{(e)}$ and we can therefore ask in which cases $\wh \La$ is $\cH_{\ell,t}$-equivariant.

\begin{lem}\label{lem4_6} Let $t$ be as in  \Cref{not54}.
\begin{thmlist}
\item Assume $2\nmid d_0$. Then $\wh \La_0$ is $\cH_{\ell,t}$-equivariant.
\item Assume $2\mid d_0$ and $2\mid d$. Then the extension map $\wh \La_0$ \wrt $H_d\unlhd \wh V_d^{(e)}$ satisfies
\[ [\wh \La_0(\la), \si_0 t] (\gamma_0)=1 \text{ and }
[\wh \La_0(\la), \si_0 t] (F_p)=(\la(-\IEins_l))^{\frac{\ell-1}{ f_2 d_2 }}. \]
\item Assume $2\mid d_0 $ and $2\nmid d$.
There exists an extension map $\wh \La_0$ \wrt $H_d\unlhd \wh V_d^{(e)}$, such that 
\begin{itemize}
\item $uF\in\ker(\wh \La_0(\la))$ for every $\la\in\Irr(H_d)$; and 
\item $[\wh \La_0(\la), \si_0 t](v_0\gamma)= \la(-\IEins_l)^{\frac {\ell-1} 2}$ and 
$[\wh \La_0(\la), \si_0 t](F_p)=1$.
\end{itemize}
\end{thmlist}
\end{lem}
\begin{proof}
We write $E'$ for the image of $E'(\bG)$ in $\wh V_d$. Note that by construction $[E',t]=1$ and $E'\cap V_d=\spa{u}$.

For (a) assume $2\nmid d_0$. Then $\La_0(\la_0)(u)=1$ for every $\la_0\in\Irr(H_d)$ and $\mu_\nu(F_p)=\mu_\nu(\gamma_0)=1$. Together with $[E',t]=1$ the statement in (a) follows. 

In general $\wh \La_0$ is $\cH_{\ell,0}$-equivariant: 
For every $\la\in\Irr(H_d)$, $\mu=\restr \wh \La_0(\la)|{E'}$ has $2$-power order by construction. Since $\ell$ is odd, $\mu$ is $\cH_{\ell,0}$-fixed.

The assumptions in (b) lead to $d=d_0$. 
Here $\mu$ is trivial on $\gamma_0$ and $\mu(F_p)$ is an $f_2$th root of $\wh \La_0(\la)(u)$. 
Note that $d_\ell(p)_2=f_2 d_\ell(q)_2$ by computations on the order of elements in cyclic groups. Hence $f_2 d_2 \mid (\ell-1)$. As $\mu(F_p)$ is an $f_2$th root of $\La_0(\la)(u)$, which is a $d_2$th root of $\la(u^d)=\la(-\IEins_l)$, we see that either $\mu(F_p)$ is a primitive $2d_2f_2$th root of $1$ and $\la(-\IEins_l)=-1$, or $\mu(F_p)$ is $\si_0$-fixed. 
On the other hand 
\[[\mu,{\si_0}](F_p)= \mu(F_p)^{\ell-1}= \mu(F_p^{f_2})^{\frac {\ell-1}{f_2}}= 
\mu(u^{-1})^{\frac {\ell-1}{f_2}}=\mu(u^{-d_2})^{\frac {\ell-1}{f_2d_2}}= 
\mu(-\IEins_l)^{\frac {\ell-1}{f_2d_2}} \]
 and we see that it coincides with the given formula if one takes additionally into account
\[\restr[\wh \La_0(\la),\si_0 t]|{E'}= [\mu, \si_0 t]=[\mu, \si_0].\] 

For part (c) assume $2\mid d_0$ and $2\nmid d$, hence $\eps=-1$ and $d_0\equiv 2 \pmod 4$. Hence  $v_0\gamma\in E'$. We have chosen $\mu$ such that $\mu_\nu(F_p)=1$ and $\mu( v_0\gamma)= \mu(u)^{-1}$. Here $\mu(u)$ is a fourth root of unity. (Note $v_0 \gamma$ has order $4$ in $E'$).
Using $[v_0\gamma,t]=1$ we obtain the given formula as $u^2=v_0^2=-\IEins_l$.
\end{proof}

Altogether the above statements ensure Assumptions (i)-(ii) of \Cref{dreg_crit}. Before ensuring the missing assumption (iii) we identify the outer automorphism of $\GF$ induced by $t$. 

\subsection{The diagonal automorphism of $\bG^{uF}$ induced by $t$}
We introduce in the following an outer automorphism of $\SL_l(\eps q)$ associated to $\ell$ and prove that $t$ induces this outer automorphism on $\bG^{uF}$. 
The outer diagonal automorphisms of $\SL_l(\eps q)$ form a cyclic group 
of order $\gcd(l, q-\eps)$, parametrized by $\Z(\bG)/[\Z(\bG),F]$. 
If $\calL_F:\bG\lra \bG$ is the Lang map on $\bG$ associated to $F$, then those automorphisms are induced by $\NNN_\bG(\bG^F)=\calL_F^{-1}(\Z(\bG))$. 
Among them, we single out the automorphism $\tell$ associated to the prime $\ell$ via the Legendre symbol.

\begin{notation}\label{def_ta_SL}
Whenever $a$ and $a'$ are integers with $p\nmid a$, $\ell\nmid a'$ and $2\nmid q$, we denote by $\Legendre a/ q $ or $ \Legendre a'/ \ell$ the generalized Legendre symbol, with values in  $\{-1,1\}$ seen here as a subgroup of $
\FF^\times$.
By convention we set $\left(\frac{a}{2^{f'}}\right)=1$ for odd $a$.

Whenever $\bH=\SL_l(\FF)$ and $F':\bH \lra \bH$ is a Frobenius endomorphism defining an $\FF_q$-structure on $\bH$ with $H:=\bH^{F'} \cong \SL_l(\eps q)$, the outer diagonal automorphisms of $H$ are parametrized by $\Z(\bH)/[Z(\bH),F']$. This is given by the Lang map $\NNN_\bH(H)\to \Z(\bH)/[Z(\bH),F']$ defined by $h\mapsto h^{-1}F'(h)[Z(\bH),F']$, see for example \cite[Sect. 2.2]{S25}. 

For a positive integer $a$, coprime to $q$ we write $\ta(H)$, or $\ta$ for short, for the outer automorphism of $H$ such that it is a (outer) diagonal automorphism and it corresponds to $ \left (\frac a q \right)^{l-1} \IEins_l [\Z(\bH),F']$ via the identification just recalled from \cite[Equ. (2.1)]{S25}. We say that an automorphism of $\bH^{F'}$ is \textit{of type $\ta$} if the corresponding outer automorphism of $\bH^{F'}$ is $\ta$.
\end{notation}

\begin{lem} \label{rem_diag}
\begin{thmlist}
\item The outer automorphism $\ta$ is trivial if and only if $2\nmid l$, $2\mid q$, $2\mid \frac {l}{\gcd(l,q-\eps)}$ or $\Legendre a/q=1$.
\item Assume that $l_2\leq (q-\eps)_2$, i.e. the $2$-part of $l$ is smaller than or equal to the $2$-part of $q-\eps$. 
Let $x\in \wbG$ with $\calL_{uF}(x)\in\spa{- \IEins_l}$ and $\det(x)\in \{-1,1\}$. 
Then $x$ induces on $\bG^{uF}$ an inner automorphism if and only if $\det(x)^{\frac{q-\eps}{l_2}} \calL_{uF}(x)=\IEins_l$.
\end{thmlist}
\end{lem}
\begin{proof}
Part (a) follows from the definition of $\ta$ and the identification of the group of outer automorphisms of $\GF$ with $\Z(\bG)/[\Z(\bG),F]$. One just has to see that $\Legendre a/q ^{l-1}  \IEins_l [\Z(\bG),F]=[\Z(\bG),F]$ if and only if one of the cited conditions holds. 

Part (b) also comes from straightforward calculations. 
\end{proof}

\begin{lem}\label{diag_t}
The element $t$ from \Cref{not54} 
satisfies $\calL_{uF}(t)= \Legendre q/ \ell^{(d_0+1)} \Eins_l$ and  $\det(t)= \Legendre q/\ell^{\frac l 2} $, if  $2\mid l$ and $2\nmid q$, and $t=1$ in all other cases. 
The element $t$
induces on $\bG^{uF}$ a diagonal automorphism of type $\tell(\bG^{uF})$.
\end{lem}

\begin{proof}
The first part follows from easy computations with the Legendre symbol. 

We view $\tell$ as an element of $\Out(\bG^{uF})$ such that $\tell=1$ if and only if it is inner.
We write $-1$ for the unique outer diagonal automorphism of order $2$,  if  $2\nmid q$ and $2\mid l$.
Analogously, we write $\tell'$ for the element of $\Out(\bG^{uF})$ induced by $t$, and hence we have to prove $\tell=\tell'$. 

One can see that $\tell$ is inner if and only if $2\nmid l$, $2\mid q$, $2\mid \frac{l}{\gcd (l,q-\eps)}$, or $\Legendre \ell/ q =1$.

If $2\nmid l$ or $2\mid q$, then $t'=1$ and $\tell=\tell'$. 
Hence we assume in the following $2\mid l$ and $2\nmid q$. 
Also in the case where $2\mid \frac{l}{\gcd(l,q-\eps)}$, hence $4\mid l$, we observe that $t'\in \bG$ as $\det(t')=(-1)^{\frac l 2}$ and $-\IEins_l\in\calL_{uF}(\Z(\bG))$. Hence $\tell'=1$ in this case as well. 

It remains to verify $\tell=\tell'$ in the case where $2\mid l$, $2\nmid q$ and $2\nmid \frac{l}{\gcd(l,q-\eps)}$. Note here $l_2= \gcd(l,q-\eps)_2$ and we can apply \Cref{rem_diag} to compute $\tell'$.
Recall that $\Legendre{ {\eps q}}/ \ell
=(-1)^{\frac{\ell-1}{(d_0)_2}}$ as $d_0$ is defined as the order of $\eps q$ in $(\ZZ/\ell \ZZ)^\times$. 
By reciprocity on Jacobi symbols and the identity $\Legendre{{-1}}/\ell= (-1)^{\frac {\ell-1}{2}}$ we obtain
\[ 
\Legendre \ell/ q= (-1)^{\frac {\ell-1} 2 \frac {q-1} 2}\Legendre q /\ell= 
(-1)^{\frac {\ell-1} 2 \frac {q-1} 2} \eps^{\frac {\ell-1} 2 } \Legendre \eps /\ell \Legendre q /\ell= 
(-1)^{\frac {\ell-1} 2 \frac {q-\eps} 2} \Legendre {\eps q} /\ell= 
(-1)^{\frac {\ell-1} 2 \frac {q-\eps} 2} (-1)^{\frac {\ell-1}{(d_0)_2}}.\]
The last equality follows from 
$\Legendre {\eps q} /\ell= 
 (-1)^{\frac {\ell-1}{(d_0)_2}}$ thanks to the definition of $d_0$ as order of $\eps q$.

From now on we distinguish the cases $2\nmid d_0$ and $2\mid d_0$.
Assume $2\nmid d_0$. Then $2\mid \frac{\ell-1}{(d_0)_2}$ and 
$ \tell=\Legendre \ell/ q = (-1)^{\frac {\ell-1}{2} \frac {q-\eps} 2} $.
On the other hand, by construction $t'\in \wbG^{uF}$ and $ \tell'= \det(t) ^{ \frac {q-\eps}{ l_2}}$.
 Recall that $t=(t')^{\frac {\ell-1} 2}$ and $\det(t')=(-1)^{\frac l 2}$. This leads to 
\[ \tell'= ((-1)^{\frac l 2}) ^{ \frac{\ell-1}{2} \frac {q-\eps}{l_2}}= ((-1)^{\frac {l_2} 2})^{ \frac{\ell-1}{2} \frac {q-\eps}{l_2}}=
(-1)^{\frac { (\ell-1) (q-\eps)} {4 }}= \tell
.\]

Assume next $2\mid d_0$. In this case $\det(t')=(-1)^{\frac l 2}$ and $\calL_{uF}(t')=-\IEins_l$. The outer automorphism induced by $t'$ is 
\[ 
((-1)^{\frac l 2} )^{\frac {q-\eps}{l_2} }\cdot (-1)= (-1)^{\frac {q-\eps} 2} \cdot (-1)
\]
Using $t=(t')^{\frac {\ell-1}{(d_0)_2}}$ we have 
\[ \tell'= (-1)^{\frac {(q-\eps)(\ell-1)} {2(d_0)_2 } }
(-1)^{\frac {\ell-1}{(d_0)_2}}
\]
If $(d_0)_2=2$ this leads to $\tell=\tell'$. Otherwise $4\mid d_0$. By our assumption, we have $d_0\mid l$, hence $l_2\leq (q-\eps)_2$ and $4\mid (q-\eps)$. This leads to $\tell'=(-1)^{\frac {\ell-1}{(d_0)_2}}$. Again we see $\tell=\tell'$ as $\tell=(-1)^{\frac {\ell-1}{(d_0)_2}}$ by the above formula.
\end{proof}

\subsection{Groups of type $\tC_l$}
We now assume that $\bG$ is of type $\tC_l$ and establish assumptions (i) and (ii) of \Cref{dreg_crit} in the case of a regular integer $d$, i.e. $d\mid 2l$. 
We are here using considerations and computations already made for the inductive McKay condition in \cite[Ch. 5]{CS17C}.

Having taken $u\in V$ as a variant of the element $v$ from \cite[5.A]{CS17C}, we consider the proof of Proposition 5.3 of \cite{CS17C} showing maximal extendibility \wrt $H_d\unlhd V_d$, where $H_d$ and $V_d$ are defined by $u$. A key point is to define an element $t\in\bT$ such that some extension map $\La_0$ \wrt $H_d\unlhd V_d$ is $\cH_{\ell,t}$-equivariant.

We follow and reuse the notation of \cite{CS17C}. 

\begin{notation} Starting with $(e_i)_{1\leq i\leq l}$ an orthonormal basis of euclidean $\RR^l$, the root system of $\bG=\Sp_{2l}(\FF)$ can be described as $\{ \pm 2e_i, e_i-e_j\mid 1\leq i,j\leq l,  i\neq j\}$ with base $\Delta := \{\al_1=2e_1,\al_2=e_2-e_1,\dots ,\al_l=e_l-e_{l-1}\}$. In particular $\al_1$ denotes the long simple root. We identify the Weyl group $W$ of $\bG$, a Coxeter group of type $\tC_l$ with the subgroup of bijections $\pi$ on
$\{\pm 1,\ldots,\pm l\}$ 
with $\pi (-i) =-\pi(i)$ for all $1 \leq i \leq l$;
see also \cite[§5]{S10a}. This group is denoted by $\Sym_{\pm l}$. Via the natural identification of the symmetric group $\Sym_l$ with
a quotient of $\Sym_{\pm l}$, the map $\rho : \bN \lra W$ induces an epimorphism $\overline \rho : V \lra \Sym_l$. Note
that $\bG$ has no non-trivial graph automorphism and $E'(\bG)$ is generated by $F_p$. 

In the following we assume $\ell$ to be an odd prime such that $d:=d_\ell(q)$ is regular for $(\bG,F)$, or better said for $W$, in the sense of \cite[3.5.7]{GeckMalle}. By \cite[Table~1]{S10a} this requires $d \mid 2l$.

We first choose an element $u\in V$. Denote by $h_0:=-\IEins_{2l}$ the generator of $\Z(\bG)$.
As in \cite[5.A]{CS17C} 
let $u_0:=v_1 \cdots v_l$, where $v_k := \n_{\al_k}(1) \in \bG$. Then $u:=u_0^{\frac {2l} d} h_0^{d}$ satisfies Assumption (i) of \Cref{dreg_crit_alt}, see \cite[5.A]{CS17C}. 
Note that $\rho(u_0) = (1,2,\ldots ,l,-1,-2, \ldots,-l) \in \Sym_{\pm l}$. There are exactly $a$ $\ov\rho(u)$-orbits in $\ul:=\{1, \ldots, l\}$, each of length $d_0$, where $d_0$ is the minimal integer in $\{d, \frac d 2\}$ and $a =\frac l {d_0}$. If $\cO_i$ is the $\ov\rho(u)$-orbit containing $i$, then $\cO_1, \ldots ,\cO_a$ define a partition of $\ul$.
Via the Steinberg relations we see that $u_0^{2l} = \prod_{i} \h_{2e_i}(-1)=h_0\in \Z(\bG)$. \end{notation}

For the main statement in \Cref{thm5_12} we introduce an element $t\in \bT$. In the following, we write $-1\in\FF$ for a 
primitive $\gcd(2,p-1)$th root of unity and 
$\mathrm i\in \FF$ a primitive $\gcd(4,p^2-1)$th root of unity. 
For $I\subseteq \ul $ and $\xi\in \FF^\times$ we set $\h_I(\xi):=\prod_{j\in I } \h_{2e_j}(\xi)$. 
\begin{lem}\label{lem_t'}
Let $t'_0:= \prod_{j=0}^{\lfloor{\frac {d_0-1} 2}\rfloor} \h_{\{1,\ldots ,a\}}(-1)^{u^{2j}}$, 
$t_0:= \prod_{j=0}^{d_0-1} \h_{\{1,\ldots ,a\}}(-\mathrm i)^{u^j}$ and 
$ t':= (t_0')^{d+1} t_0^{d_0}$.
Then $t'\in \NNN_\bT(V)$, $[t',uF]\leq \spa{h_0}$ and $[t',F_p]\leq \spa{h_0}$, in particular $t'$ stabilizes $V_d:=\Cent_V(u)$.
\end{lem}
\begin{proof}
We observe that $t_0'=\h_{I_+}(-1)$ for some set $I_+\subseteq \underline l =\{1,\ldots, l\}$. This set satisfies 
\[I_+=\bigcup_{j=0}^{\lfloor{\frac{d_0-1}{2}}\rfloor} \ov\rho(u)^{2j}(\{1,\ldots, a\}).\] 
This leads to 
$I_+\cup \ov\rho(u)(I_+) =\ul$.
If $2\nmid d_0$, then 
$I_+\cap \ov\rho(u)(I_+)=\{1,\ldots, a\}$
and $[t_0',u]= h_0$. 
If $2\mid d_0$, then $I_+\cap \ov\rho(u)(I_+)=
\emptyset$ and $[t_0',u]=\h_{\{1,\ldots, a \}}(-1)$.

Similarly, we can write $t_0$ as $\h_{I}(-\mathrm i)\h_{\ul \setminus I}(\mathrm i )$ for a set $I$. We see that $I = \ul\cap \bigcup_{j=0}^{d_0-1} \rho(u)^j (\{1,\ldots ,a\}) $. 
By our particular choice of $u$ we observe that 
\[I=\bigcup_{j=0}^{\lceil{\frac{d}{2}}\rceil-1} \ov\rho(u)^{j}(\{1,\ldots, a\}),\] 
see the formulas for $\ov c_1'$ from the proof of \cite[5.3]{CS17C}. 
If $2\nmid d$, then the definition of $t$ ensures $[t_0,u]=1$.
If $2\mid d$, we have $t_0=\h_{\ul}(\mathrm i)$ and $[t_0,u]=
\h_{\{1,\ldots, a \}}(-1)$ as $\rho(u)(\ul)\cap \{-1, \ldots, -l\}=\{-1,\ldots, -a\}$. Overall, we have $[t_0,u]=1$ if $2\nmid d$ and $[t_0,u]= \h_{\{1,\ldots, a \}}(-1)$, otherwise.

The definition of $t'$ leads to $[t',u]\in \spa{h_0}$ as
\[t'\in \begin{cases} 
t_0 \spa{h_0}& \text{, if }2\nmid d,\\
t_0' t_0 \spa{h_0} & \text{, if } d \equiv 2 \pmod 4,\\
t_0' \spa{h_0}& \text{, if }2\mid d_0. 
\end{cases}\]
We observe that $t_0\in \h_{\ul}(\mathrm i)H$ and hence $[t_0,V]\leq H$. On the other hand $t_0'=\h_{I_+}(-1)\in H$. This leads to $[t',V]\leq H$ and hence $t'\in \NNN_\bT(V)$. 
We see also 
\[  [t',F_p]= [t_0^{d_0},F_p]=h_0^{d_0\frac {p-1}{2}} \in \spa{h_0}\] and that $t'$ normalizes $V_d=\Cent_V(u)$.
\end{proof}

The automorphism of $\bG^{uF}$ induced by $t'$ is a diagonal automorphism. 

Analogously to \Cref{def_ta_SL} for type~$\tA$, we single out 
among the outer automorphisms of $\Sp_{2l}(q)$ a specific diagonal automorphism 
associated to $\ell$ via the Legendre symbol.
\begin{defi} \label{def_ta_Sp}
Let $a$ be an integer coprime to $q$ and $F'\colon \bG\to\bG$ be a Frobenius endomorphism such that $\bG^{F'}\cong\Sp_{2l}(q)$. Then we call an automorphism of $\bG^{F'}$ of \textit{type $\ta$} if it is also induced by an element $x\in \NNN_\bG(\bG^{F'})$ with $x^{-1}F'(x)=\Legendre a/q \IEins_{2l}$. 
\end{defi}

Let us determine the outer automorphism of $\bG^{uF}$ induced by $t'$.
\begin{prop} \label{prop_5_15}
Let $t=(t')^{\frac {\ell-1}{2(d_0)_2}}$.
Then $t$ induces on $\bG^{uF}$ an automorphism of type $\tell$. 
\end{prop}
\begin{proof}
Because of $t\in \bG$, we see that $t$ induces an inner automorphism of $\bG^{uF}$ if and only if $[t',uF]=1$. According to the definition of $t$ and the formulas in the proof of \Cref{lem_t'}, the equality $[t,uF]=1$ holds if and only if one of the following is satisfied: 
\begin{itemize}
\item $2\mid \frac{\ell-1}{2(d_0)_2}$; or 
\item $2\nmid d$ and $4\mid (q-1)$; or 
\item $d \equiv 2 \pmod 4$ and $4\nmid (q-1)$.
\end{itemize}
With some computations using the quadratic reciprocity we see that the automorphism of $\bG^{uF}$ induced by $t'$ is of type $\tell$, as exactly in the cases mentioned above $\Legendre \ell/q=1$ holds. 
\end{proof}
Note that if $\tell=1$, then $T'=\spa{t}$ acts on $V_d E'(\bG)/\spa{uF_q}$. Otherwise $T'$ acts on $V_d E'(\bG)/\spa{(uF_q)^2}$ as before.

\begin{theorem}\label{thm5_12}
Let $t\in \bT$ be the element from \Cref{prop_5_15}.
Then there exists some $\cH_{\ell,t}$-equivariant extension map $\La_0$ \wrt $H_d\unlhd V_d$. 
\end{theorem}

\begin{proof}

The following considerations rely on the proof of Theorem 5.3 of \cite{CS17C}. Note first that it ensures maximal extendibility \wrt $H_d\unlhd V_d$. Recall $a=\frac l {d_0}$. Let $h_1,\ldots, h_a\in H_d$ be given by $h_i:=\h_{\cO_i}(-1)$. Set $h_0=h_1\cdots h_a$ and hence $\Z(\bG)=\spa{h_0}$. Computations show that $u_0^{2l}=h_0$. 

Assume $l=d_0$. For even $d$ we see that $u=u_0^2$, $u^{d}=u_0^{2l}=h_0$ and $[u_0^l,u]=1$. This shows that $V_d$ contains an element of order $4$ and we have $V_d=\spa{c_1,u,h_0}\cong \Cy_{4d}$ if $2\nmid d$. In case $2\mid d_0$ we compute $\rho(V_d)$ and $H_d$. In this case, $V_d=\spa{u}\cong \Cy_{2d}=\Cy_{4d_0}$. Hence we have in all cases $V_d\cong \Cy_{4d_0}$.

Any character $\la\in \Irr(H_d)$ has an extension $\wt \la$ to $V_d$ with $\wt \la (V_d)\subseteq \QQ_{4(d_0)_2}$. Accordingly $\wt\la(V_d)\not\subseteq \QQ_d$ if and only if $\la(h_0)=-1$. Then $\wt\la(V_d)$ contains a primitive $4(d_0)_2$th root of unity.

Next assume that $a>1$. Let $c_1,\ldots, c_a\in V_d$ be as in the proof there. Computations show that $c_i$ has order $o(c_i)=4d_0$. 
Let $k_0$ be an integer and $\la\in\Irr(H_d)$ such that 
\[\ker(\la)=\spa{h_i, h_j h_{j'} \mid i\leq k_0, j,j'>k_0} .\]
Note that each $V_d$-orbit in $\Irr(H_d)$ contains such a character, see also p.~75 of \cite{CS17C}. Then $(V_d)_\la=CS$, where $C:=\spa{c_i\mid 1\leq i \leq a}$ and $S=\spa{p_i\mid 1\leq i \leq a, i\neq k_0}$ for the elements $p_i$ defined in \cite[proof of Thm.~5.3]{CS17C}.

The extension $\wt \la$ of $\la$ to $(V_d)_\la$ constructed in the proof can be chosen such that $\wt \la $ has multiplicative order a power of $2$ and $\wt \la(S)=1$. From the construction we obtain $\wt \la(V_d)\subseteq \QQ_{4(d_0)_2}$ (with equality if $\la$ has order $2$) and 
\[ V_{rat}:=\wt \la^{-1}(\QQ_d)=\spa{S, c_i, c_j c_{j'}\mid i\leq k_0, j,j'>k_0}.\]
Accordingly $\wt \la((V_d)_\la)\subseteq \QQ_{d}$ if $k_0=a$. 

From now on we assume that $k_0<l$ and hence $\la(h_a)=-1$. In this case $\wt \la(c_a)$ is a primitive $4(d_0)_2$th root of unity.

For the statement it suffices to prove that $\wt \la$ is $\cH_{\ell,t}$-invariant. Recall that $\cH_{\ell,t}=\cH_{\ell,0}\spa{\si_0 t}$, where 
$\si_0\in \Gal(\QQ^\text{ab}/\QQ)$ acts by $\xi\mapsto \xi^{\ell}$ for $\ell'$-roots $\xi$ of unity and trivially on $\ell$-roots of unity, while
$\cH_{\ell,0}$ is the subgroup of automorphisms fixing primitive $\ell'$th roots of unity. Then $\cH_{\ell,0}$ fixes all $4(d_0)_2$th roots of unity. Hence $\wt \la$ is $\cH_{\ell,0}$-invariant. In order to show that $\wt \la$ is $\cH_{\ell,t}$-invariant we have to ensure \[ [V_{rat},t]\leq \ker(\la) \und \la([c_a,t])=[\wt \la,\si_0](c_a).\]

Recall $\wt \la(c_a)$ is a primitive $4(d_0)_2$th root of unity and $2(d_0)_2 \mid (\ell-1)_2$ since $d\mid (\ell-1)$ by the definition of $d$ and $2\mid (\ell-1)$. 
This leads to $[\wt \la,\si_0](c_a)=(-1)^{\frac {\ell-1}{2(d_0)_2}}= \la(h_a)^{\frac {\ell-1}{2(d_0)_2}}$. So we have to show that 
\[ [c_a,t']=h_a.\] 
 Then $\la([c_a,t'])= -1$ and
$\la([c_a,t])=\la(h_a)^{\frac {\ell-1}{2(d_0)_2}}=(-1)^{\frac {\ell-1}{2(d_0)_2}}$ because of $t=(t')^{\frac{\ell-1}{2(d_0)_2}}$. 

Assume first that $2\nmid d$.
By the definition of $t'$ we have $t'= \h_{I}(\mathrm i) \h_{\ul\setminus I}(-\mathrm i)$ for the set $I$ from the proof of \Cref{lem_t'}.
By the particular definitions in \cite[p.~75]{CS17C} we see $[t',S]=1$ and $[t',c_i]=h_i$. This leads to
\[[V_{rat},t']=\spa{h_i, h_jh_{j'}\mid i\leq k_0, j,j'>k_0}\leq \ker(\la). \]
In particular $[c_a,t']=h_a$. 

Assume next that $2\mid d_0$ and hence $t'=\h_{I_+}(-1)$ for the set $I_+$ from the proof of \Cref{lem_t'}. Note $[t',S]=1$. 
On the other hand $[t',c_i]= \h_{I_+\cap \cO_i}(-1) \h_{\rho(u)(I_+)\cap \cO_i}(-1) = h_i$. This implies $[V_{rat},t]=\spa{h_i, h_jh_{j'}\mid i\leq k_0, j,j'>k_0}\leq \ker(\la)$. 
On the other hand $[c_a,t']=h_a$ as required. 

Last assume that $2\mid d$ and $2\nmid d_0$. Then $t'=\h_{I_+}(-1) \h_{\ul}
(-\mathrm i)$. Computations like in the proof of \Cref{lem_t'} ensure $[t',c_i]=h_i$ and $[t',S]=1$. 
This leads to $[c_a,t']=h_a$ and 
\[[V_{rat},t']=\spa{h_i, h_jh_{j'}\mid i\leq k_0, j,j'>k_0}\leq \ker(\la). \]

Altogether we see that $\wt \la$ is $\cH_{\ell,t}$-invariant and hence any $V_d$-equivariant extension map with $\la\mapsto \wt \la$ defines an $\cH_{\ell,t}$-equivariant extension map. 
\end{proof}

As a consequence of the above theorem we see that Assumptions (i) and (ii) of \Cref{dreg_crit} hold. 
We conclude the considerations for groups of type $\tC_l$ with some computations of the action of $\cH_{\ell,t}$ on extensions to $V_d \spa{F_p}/\spa{(uF_q)^e}$ where $e:=|[T',uF_q]|$ with $T'=\spa{t}$. Recall $q=p^f$.
\begin{prop}\label{prop5_16}
Let $\la\in \Irr(H_d)$ and $\nu=\restr \La_0(\la)|{\spa{u,h_0}}$. Then there exists some extension $\mu_\nu\in\Irr(\spa{u,h_0,F_p}/\spa{(uF_q)^e})$ such that 
\begin{itemize}
\item $\mu_\nu(uF)=1$ and $[\mu_\nu,\cH_{\ell,0}]=1$;
\item $[\mu_\nu,\si_0 t](F_p)=\la(h_0)^{\frac{(\ell-1)(d+1)}{d_\ell(p)_2}+\frac{(p-1)(\ell-1)}{4}}$.
\end{itemize}
\end{prop}
\begin{proof}
By the construction of $\La$ in the proof of \Cref{thm5_12} we see that $\nu$ is of order dividing $4(d_0)_2$. Thereby $\nu(u)$ is a $2d_2$th root of unity when $2\mid d$, while $\nu(u)=1$ when $2\nmid d$. 

Then we see that $\mu_\nu$ exists with the required property when one chooses the value of $F_p$ as an $f_2$th root of $\nu(u)^{-1}$. In particular we choose $\mu_\nu(F_p)=1$ in case $\nu(u)=1$, for example whenever $2\nmid d$. As the order of $\nu(u)$ is a power of $2$ we can choose $\mu_\nu(F_p)$ to have $2$-power order. Because of $2\nmid\ell$ we see that $\mu_\nu$ is $\cH_{\ell,0}$-fixed. 

In case $2\mid d=d_\ell(q)=d_\ell(p^f)$ we see that  $(f d)_2=(d_\ell(p))_2$ and hence this number divides $ (\ell-1)$. Note that $\nu(u)$ is only a primitive $2(d)_2$th root of unity if $\nu(u^d)= \nu(h_0)= -1$. In case of $2\nmid d$ we see that $\mu_\nu(F_p)=1$ is possible. This leads to the above term for $[\mu_\nu,\si_0](F_p)=\nu(h_0)^{\frac{(\ell-1)(d+1)}{d_\ell(p)_2}  }$. Recall $[t',F_p]=h_0^{d_0 \frac {p-1}{2}}$ and $t=(t')^{\frac{\ell-1}{2 (d_0)_2}}$. This implies 
$[\mu_\nu,t](F_p)= \nu(h_0)^{{d_0 \frac {p-1}{2}} \frac{\ell-1}{2(d_0)_2}}= \nu(h_0)^{\frac{(\ell-1)(p-1)}{4}}$.

Now we observe that $[\mu_\nu,t](F_p)$ and 
$[\mu_\nu,\si_0](F_p)$ have value $\pm 1$. Hence \begin{align*} [\mu_\nu,\si_0t](F_p)=[\mu_\nu,\si_0](F_p)[\mu_\nu,t](F_p)=
\nu(h_0)^{\frac{(\ell-1)(d+1)}{d_\ell(p)_2}  }
\nu(h_0)^{\frac{(\ell-1)(p-1)}{4}}
= \nu(h_0)^{\frac{(\ell-1)(d+1)}{d_\ell(p)_2}+  \frac{(\ell-1)(p-1)}{4} }.
\qedhere
\end{align*}
\end{proof}

\section{Characters of the relative Weyl group}\label{sec6}
The aim of this Section is to ensure Assumption (iii) of \Cref{dreg_crit}.
We therefore consider characters of the relative Weyl groups, more precisely subgroups that are associated with characters of $d$-split Levi subgroups, that are tori. 
We first present a general result on characters of wreath products and their extensions. The method allows us to have a result for a $\bG$ of type $\tB_l$ or $\tC_l$ as well. 

\begin{lem}[Fields of values for characters of wreath products]\label{lem_wreath}
\begin{thmlist}
\item Let $X$ be a finite group, $a$ a positive integer and $\psi\in\Irr(X^a)$. There exists a unique extension $\wt \psi$ of $\psi$ to $X^a\rtimes (\Sym_a)_\psi$ such that $\wt \psi$ maps $(\Sym_a)_\psi$ to non-negative integers and $\QQ(\wt \psi)\subseteq \QQ(\psi)$. Moreover, $\QQ(\chi)\subseteq \QQ({\psi})$ for every $\chi\in\Irr(X\wr \Sym_a\mid \psi)$. 

\item Let $A$ be an abelian group, $Y\leq \Sym_a$ a Young subgroup and $A'\leq A^a$ such that $A'$ is $Y$-stable and the product of its projections to the factors of $A^a$. Then every $\eta_0\in\Irr(A'\rtimes Y)$ has an extension $\wt \eta_0$ to $K_{\eta_0}$ for $K:=\NNN_{A\wr \Sym_a}(A'\rtimes Y)$ with $\QQ(\wt\eta_0)\subseteq \QQ_{\exp(A)}$, where $\exp (A)$ denotes the exponent of $A$.
\end{thmlist}
\end{lem}
\begin{proof}
The proof of Cor.~10.2 of \cite{Na04} constructs an extension $\wt \psi$ of $\psi$ to $X^a\rtimes (\Sym_a)_\psi$. The given extension satisfies $\wt \psi({(\Sym_a)_\psi})\subseteq \mathbb N_0$. With this property $\wt \psi$ is unique and satisfies $\QQ(\wt \psi)=\QQ(\psi)$. 
The group $(\Sym_a)_\psi$ is a Young subgroup and hence is the direct product of symmetric groups. The character $\chi$ is of the form $(\wt \psi \beta )^{X\wr \Sym_a}$ for some $\beta\in\Irr((\Sym_a)_\psi)$ and the character $\beta$ is rational. Altogether, we see $\QQ(\chi)\subseteq \QQ(\psi)$. 

Proposition 5.14 of \cite{CS19} considers the situation in (b) and gives more details. Let $\psi_0\in \Irr(A'\mid \eta_0)$. 
Then there exists some $\psi\in\Irr(A^a)$ such that $\restr \psi|{A'}=\psi_0$ and $(\NNN_{\Sym_{a}}(A'))_{\psi_0}\leq (\Sym_a)_\psi$. According to (a), $\psi$ has an extension $\wt \psi$ to $A^a\rtimes (\NNN_{\Sym_{a}}(A'))_{\psi_0}$. Let $\wt \psi_0:=\restr \wt \psi|{A'\rtimes Y_{\psi_0}}$.
The character $\eta_0$ coincides with $(\wt \psi_0 \beta)^{A'\rtimes Y}$ for some $\beta\in\Irr(Y_{\psi_0})$. Note $Y_{\psi_0}$ is a Young subgroup. 

Now $K:=\NNN_{A\wr\Sym_a}( A'\rtimes Y)$ satisfies 
\[
A^a\NNN_{A\wr\Sym_a}( A'\rtimes Y)= A^a\rtimes \NNN_{\Sym_a}(Y).
\]
According to (a), $\beta$ extends to $\NNN_{\Sym_a}(Y,Y_{\psi_0}) 
_\beta$ and it gives some $\wt \beta\in\Irr(K_{\psi_0,\eta_0})$
with $\QQ(\wt \beta)\subseteq \QQ$. Then 
$\wt \eta_0:= (\restr \wt \beta|{K_{\psi_0,\eta_0}} \, \restr\wt \psi|{K_{\psi_0,\eta_0}})^{K_{\eta_0}}$
is an extension of $ \eta_0$ with $\QQ(\wt \eta_0)\subseteq \QQ(\psi)\subseteq \QQ_{\exp (A)}$.
\end{proof}
In the following, we use this lemma to construct extensions of characters of $W_{\wt\zeta}$ that are $\cHl$-fixed, thereby satisfying Assumption (iii) of \Cref{dreg_crit}.
This is used then in the proof of  \Cref{thm_dreg} about characters of certain local subgroups of $\bG^{uF}$. This  translates into a statement on  characters of local subgroups of $\bG^F$. 

\begin{prop}\label{prop6_2}
Assume that $\bG$ has a root system of type $\tA_{l-1}$, $\tB_{l}$ or $\tC_l$ and $d$ is regular for $(\bG,F)$. Let $\wt T$ be as in \Cref{dreg_crit_alt}, $\wt\zeta\in \Irr(\wt T)$,
 $K:=\NNN_{W_d}(W_{\wt \zeta})$ and $\eta_0\in \Irr(W_{\wt\zeta})$. Then $\eta_0$ extends to some $\wt \eta_0\in \Irr(K_{\eta_0})$ with $\QQ(\wt \eta_0)\subseteq \QQ_{d}$.\end{prop}
\begin{proof}
Let $\zeta:=\restr \wt \zeta|T$. 
Assume first that the root system of $\bG$ is of type $\tA_{l-1}$. Then $W_d\cong \Cy_{d_0}\wr \Sym_a$, where $d_0:=d_\ell(\eps q)$.
By the proof of Proposition 5.12 of \cite{CS17A}, after some $N$-conjugation of $\wt \zeta$ the group $W_{\wt \zeta}$ has the structure given in \Cref{lem_wreath}(b). Hence $\eta_0$ extends to some $\wt \eta_0\in \Irr(\NNN_{W_d}(W_{\wt \zeta}))$ with $\QQ(\wt \eta_0)\leq \QQ_{d_0}$. Observe that by the choice of $d_0$, $\QQ_d=\QQ_{d_0}$.

Assume that $\bG$ is of type $\tC_{l}$. Let $d_0$ be the minimal integer in $\{\frac d 2, d\}$ so that $\QQ_{2d_0}=\QQ_d$. Then the relevant groups have been studied in \cite[5.5 and 5.6]{CS17C}. We have $W_d\cong \Cy_{2d_0}\wr \Sym_a$ for $a:=\frac {l}{d_0}$. Additionally, $T$ is seen as the central product $C_1\times\ldots \times C_a$ of $a$ cyclic groups of order $q^{d_0}-\eps$, where each $C_i$  is related to a $u$-orbit in $\{1,\ldots, l\}$. (This is done with far more details in \cite[Sec. 5 and 6]{S10a}.)
Then $\wt T$ is   
$\{(x_1,\ldots, x_a)\in 
\wt C_1\times \ldots \times \wt C_a
\mid 
(\prod_i x_i)^{q^{d_0}-\eps} =1\} $, 
where $\wt C_i$ is cyclic of order $2(q^{d_0}-\eps)$, see the proof of Proposition 5.5 of \cite{CS17C}.

Assume first $\restr\zeta|{C_i}$  has order two for each $i$, then 
$W_{\wt \zeta} \cong G(2d_0,2,a)$ 
(using the standard notation for complex reflection groups), 
$W_\zeta=W_d$ and $K=W_d$. Recall $\eta_0\in \Irr(W_{\wt \zeta})$. 
As every character of $G(2 d_0,2,a) $ and $W_d$ has values in $\QQ_{2d_0}$ by \cite[Def.-Thm~1.16]{Br}. 
Hence $\QQ(\eta_0)\subseteq\QQ_{2d_0}$. 
Then  $\wt \eta_0$ is either a character of $G(2d_0,2,a) $ or of $W_d\cong G(2 d_0,1,a)$. Hence also satisfying $\QQ(\wt \eta_0)=\QQ_{2d_0}$.  
Assume next that $\zeta$ restricted to each factor has order different from $2$. Then $W_\zeta=W_{\wt \zeta}$. Additionally $W_\zeta$ has a wreath product structure according to Proposition~5.5 of \cite{CS17C}. Then \Cref{lem_wreath}(b) shows $\QQ(\wt \eta_0)\subseteq\QQ_{2d_0}$.

Let $\zeta\in \Irr(T)$. Then write $T$ as $T_1\times T_2$ with $T_1=\spa{C_i\mid o(\restr \zeta|{C_i})\neq 2 }$
and $T_2=\spa{C_i\mid o(\restr \zeta|{C_i})= 2 }$.
We observe from Proposition 5.5 of \cite{CS17C} that $W_\zeta$, $W_{\wt \zeta}$ and $K:=\NNN_{W_d}(W_{\wt \zeta}, W_\zeta)$ are all direct products of two groups corresponding to $T_1$ and $T_2$, namely $W_{\wt\zeta}= W_1\times W_2$ and $K=K_1\times K_2$. The Clifford theory for $W_1\unlhd K_1$ and $W_2\unlhd K_2$ has just been determined above. Combining the results from before we obtain $\QQ(\wt\eta_0)\subseteq\QQ_{2d_0}$ as required.

Assume next that $\bG$ has a root system of type $\tB_l$ and let $d_0$ be the minimal integer in $\{\frac d 2, d\}$. According to \cite[Rem.~5.10]{CS19}, $W_d\cong \Cy_{2d_0}\wr \Sym_a$.
After replacing $\wt \zeta$ by some $N$-conjugate, 
$W_{\wt \zeta}:= \prod_{d'\mid 2d_0} \Cy_{d'}\wr Y_{d'}$ for Young subgroups $Y_{d'}$, see Remark 5.10 of \cite{CS19}. Hence
$W_{\wt\zeta}$ has the structure required in \Cref{lem_wreath}(b). From this the statement follows and this finishes the proof. 
\end{proof}

\begin{cor}\label{cor_weyl_extensions}
Let $\wt T$, $W_d$, and $u$ be as in \Cref{dreg_crit_alt}.
Assume that the underlying algebraic group is of type $\tA$, $\tB$ or $\tC$. 
For $\wt\zeta\in \Irr(\wt T)$, set $\zeta:=\restr \wt\zeta|T$,
let $W_{\wt\zeta}$ be the stabilizer of $\wt\zeta$ in $W_d$,
and define $K := \NNN_{W_d}(W_{\wt\zeta})$ and $ \wh K := \wh W_{\zeta^{\cHl}}$,
where $\wh W = W_d \rtimes E_0(\bG)/\spa{\rho(u)F}$.
Then for every $\eta_0 \in \Irr(W_{\wt\zeta})$ there exists an extension
$\wh\eta_0 \in \Irr(\wh K_{\eta_0})$ such that
$\QQ(\wh\eta_0) \subseteq \QQ_{\ell-1}$ (hence $\wh\eta_0$ is $\cHl$-fixed).
In particular, Assumption (iii) of \Cref{dreg_crit} is satisfied.
\end{cor}

\begin{proof}
Recall that $q = p^f$ and that $E_0(\bG)$ has been chosen to act trivially on the Weyl group. Let $\rho: \bN \lra W$ be the canonical epimorphism 
Consequently, $\wh K$ is a quotient of $K \times E_0(\bG)/\spa{\rho(u)F}$.
Note that $\rho(u) \in \Z(W_d)$, so $\rho(u)$ acts by a scalar on the representation space of $\eta_0$.

Let $d' = d$ if $\GF \cong \SL_l(q)$ or $\Sp_{2l}(q)$, and let $d' = d_0$ if $\GF \cong \SU_l(q)$ (where $d_0 = d_\ell(\eps q)$). Altogether we have $d'\in\{ \frac d 2, d, 2d\}$.
Then $\upsilon := \eta_0(u)/\eta_0(1)$ is a root of unity whose order divides $d'$, as the order of $\rho(u)$ divides $d'$.
 
We distinguish the case where $d'\in \{\frac d 2, d\}$ and then where $d'=2d$. 

Assume first $d'\in \{\frac{d}2,d\}$. Choose an $f$-th root $\upsilon'$ of $\upsilon$, such that the order of $\upsilon'$ divides $d_\ell(p)$. This is possible because of $d_\ell(p) = \gcd(d_\ell(p),f) d_\ell(q)$. Because $d_\ell(p) \mid (\ell-1)$, $\upsilon'$ is $\cHl$-fixed.
Now define $\mu \in \Irr(\spa{F_p})$ by $\mu(F_p) = \upsilon'$, and extend $\mu$ trivially to the other generators used to define $E_0(\bG)$. Recall that for $\eta_0\in\Irr(W_{\wt \zeta})$ there exists some character $\wt \eta_0\in \Irr(K_{\eta_0})$ with $\QQ(\wt \eta_0)\subseteq \QQ_{d}$ according to \Cref{prop6_2}. Note that $\wt \eta_0$ is then $\cHl$-fixed. 
Then $\wt \eta_0 \times \mu$ defines an extension of $\eta_0$ to $K_{\eta_0} \times \spa{F_p}$ that is $\cHl$-fixed and satisfies $\rho(u)F \in \ker(\wt \eta_0 \times \mu)$.

Next we  assume $d' = 2d$. 
Then the $2$-part of $d_0$ is $2$, see also \ref{def_dreg} for the values of $d_0$ depending on $d$. 
If the order of $\upsilon$ is even, we choose $\mu$ such that its value on $\gamma_0$ or $v_0\gamma$ is $ -1$ and select an $\cHl$-fixed $f$-th root of $-\upsilon$ as $\mu(F_p)$.
(Note that $-\upsilon$ is a $d$-th root of unity, so an $f$-th root of it can be chosen to have order dividing $\ell-1$.)
If the order of $\upsilon$ is odd, we may take $\mu$ trivial on $\gamma_0$ or $v_0 \gamma$ and choose $\mu(F_p)$ as an $\cHl$-fixed $f$-th root of $\upsilon$.

In both cases, $\wt \eta_0 \times \mu$ extends to $\wh K_{\wh\eta_0}$ by setting it to be trivial on any remaining factors (which act trivially on $W_{\wt\zeta}$ by construction).
The resulting character $\wh\eta_0$ satisfies $uF \in \ker(\wh\eta_0)$. Since $\QQ(\wt \eta_0)\subseteq \QQ_d$ according to \Cref{prop6_2}, $\wh\eta_0$ has values in $\QQ_{\ell-1}$ (hence is $\cHl$-fixed), and extends $\eta_0$ as required.
This verifies Assumption (iii) of \Cref{dreg_crit}.
\end{proof}

\subsection{Proof of \Cref{thmA} in the (doubly) regular case}
We defined in \Cref{def_ta_SL,def_ta_Sp} automorphisms of $G\in\{\SL_l(\eps q), \Sp_{2l}(q)\}$ of type $\tell$ for the odd prime $\ell$ with $\ell\nmid q$. Recall $d=d_\ell(q)$.
 \begin{theorem}\label{thm_dreg}
Assume that one of the following holds:
\begin{asslist}
\item $\bG$ is of type $\tA_{l-1}$ and the doubly regular case holds in the sense of \Cref{def_dreg}; or 
\item $\bG$ is of type $\tC_{l}$ and $d$ is regular for $(\bG,F)$.
\end{asslist} 
Then:
\begin{thmlist}
\item Conditions A$(d)_{\cH_{\ell,t}}$ and B$(d)_{\cH_{\ell}}$ hold for $\bG^F$ and $\ell$ where $t\in \NNN_\wbG(G)$ induces on $G$ an automorphism of type $\tell$. 

\item There exists an $\cH_{\ell,t}$- and $\NNN_{G E'(G)}(\bS)$-equivariant extension map $\La$ \wrt $\Cent_G(\bS)\unlhd \NNN_G(\bS)$ for some $t$-stable Sylow $d$-torus $\bS$ of $(\bG,F)$. 
\end{thmlist}
\end{theorem}

\begin{proof}
We treat the two cases separately, though the overall structure is similar. 

Assume first that $\bG$ is of type $\tA_{l-1}$ and we are in the doubly regular case in the sense of Definition \ref{def_dreg}.
Then we write $d_0$ for $ d_\ell(\eps q)$ and we assume here $d_0 \mid l$.
Choose $u \in V$ as in Notation \ref{not4_3}; then $u$ satisfies Assumption (i) of Proposition \ref{dreg_crit_alt} by \cite[Proposition 5.5]{CS17A}.

Let $t$ be the element constructed in \ref{not54}.
By Lemma \ref{diag_t}, $t$ induces on $\bG^{uF}$ an automorphism of type $\tell$. Proposition \ref{prop5_5} provides an $\cH_{\ell,t}$-equivariant extension map $\La_0$ with respect to $H_d \unlhd V_d$, thereby satisfying Assumption (ii) of Proposition \ref{dreg_crit}.

For Assumption (iii) of Proposition \ref{dreg_crit}, let $\wt \zeta \in \Irr(\wt T)$ and $\eta_0 \in \Irr(W_{\wt \zeta})$.
By \Cref{cor_weyl_extensions}, $\eta_0$ extends to some $\wt \eta_0 \in \Irr(\wh K_{\eta_0})$, where $K = \NNN_{W_d}(W_{\wt \xi})$, with $\QQ(\wt \eta_0) \subseteq \QQ_{\ell-1}$.
Thus Assumption (iii) of Proposition \ref{dreg_crit} holds.

Now all assumptions of Proposition \ref{dreg_crit} are satisfied.
Applying this statement yields a $\wh N$-stable $\wt N$-transversal $\TT$ in $\Irr(N)$ such that maximal extendibility holds \wrt $N \unlhd \wh N$ for $\TT$, a $\wh N$-equivariant extension map $\La$ with respect to $T \unlhd N$, and a $\Lin(\wt N/N) \rtimes \wh N$-equivariant extension map $\wt \La$ with respect to $\wt T \unlhd \wt N$.
Furthermore, by Proposition \ref{prop_tools} and the construction of $\La_0$, the set $\TT$ is $\cH_{\ell,t}$-stable, $\La$ is $\cH_{\ell,t}$-equivariant, and $\wt \La$ is $\cH_{\ell}$-equivariant.
This establishes Condition A$(d)_{\cH_{\ell,t}}$ and Condition B$(d)_{\cHl}$ for $\bG^F$ and $\ell$, completing the proof in our first case of type $\tA$.

Now assume that $\bG$ is of type $\tC_l$ and that $d$ is regular for $(\bG,F)$. 
Let $d_0$ be the minimal integer in $\{d, d/2\}$; then $d_0 \mid l$ by \cite[Table 1]{S10a}.
Choose $u \in V$ as in \cite[§5.A]{CS17C}; then $u$ satisfies Assumption (i) of Proposition \ref{dreg_crit_alt} by the discussion in \cite[§5]{CS17C}.

Let $t$ be the element constructed in Theorem \ref{thm5_12}.
By Proposition \ref{prop_5_15}, $t$ induces on $\bG^{uF}$ an automorphism of type $\tell$.
Theorem \ref{thm5_12} provides an $\cH_{\ell,t}$-equivariant extension map $\La_0$ with respect to $H_d \unlhd V_d$, satisfying Assumption (ii) of Proposition \ref{dreg_crit}.

According to \Cref{cor_weyl_extensions}, Assumption (iii) of Proposition \ref{dreg_crit} holds.

Applying Proposition \ref{dreg_crit} as in the previous case yields the desired $\TT$, $\La$, and $\wt \La$ with the required equivariance properties. Proposition \ref{prop_tools} again ensures $\cH_{\ell,t}$-stability of $\TT$ and $\cH_{\ell,t}$-equivariance of $\La$, while $\wt \La$ is $\cHl$-equivariant.
This establishes Conditions A$(d)_{\cH_{\ell,t}}$ and B$(d)_{\cHl}$ for $\bG^F \cong \Sp_{2l}(q)$, $\ell$, and a regular $d$, see \Cref{cor_cond_Ad_Bs}.
This completes the proof of Theorem \ref{thm_dreg}.
\end{proof}

\subsection{Commutators between $\Phi_{\mathrm{loc}}$ and $\cH_{\ell,t}$} Recall $N^{(e)}$ from section \ref{sec4B}. We have seen in the proof of \Cref{thm_dreg} that \Cref{dreg_crit} applies to that setting. So there exists a set $\TT\subseteq\Irr(N)$ such that  \maex holds \wrt $N \unlhd \wh N^{(e)}$ for $\TT$. Let $\Phi_{\operatorname{loc}}$  be the thereby defined extension map.  In the following we investigate the interaction between $\cH_{\ell,t}$ and $\Phi_{\operatorname{loc}}$. The map $\Phi_{\loc}$ uses $\wh \La_0$ and some statements on the relative Weyl group and its characters. Recall $e=|[T',E'(\bG)]|$. 

The following result describes the local values appearing in \Cref{crit_iGM}(ii) and provides the necessary information for the  verification of this assumption in future work.

\begin{remark}\label{rem_t_recall}
Let \(t\in \bT\) be an element as introduced in  \Cref{not54} (for type \(\tA_{l-1}\)) or in \Cref{prop_5_15} (for type \(\tC_l\)).  
For type \(\tA\), if \(2\mid l\), \(2\nmid q\) and \(2\mid \frac{l}{\gcd(l,q-\eps)}\), then the element \(t_0\in\wbG\) always satisfies 
\[
\calL_F(t_0)=(-\IEins_l)^{d_0+1}\quad\text{and}\quad \det(t_0)=(-1)^{\frac l2}.
\]  
Those two equations determine the coset \(t\bG^{uF}\). In all other cases \(t=1\) or the conditions simplify.  

For type \(\tC\), we have \(t\in\bG\) and the coset \(t\bG^{uF}\) is already characterized by the fact that \(t\) induces on \(\bG^{uF}\) an automorphism of type \(\tell\) (see \Cref{def_ta_Sp}).  

These facts uniquely determine the action of \(t\) on characters of \(\GF\) and on any group \(J\) with \(\GF\leq J\leq \GF E'(\bG)/\spa{F^e}\).  
\end{remark}

\begin{theorem}\label{thm_Phi_loc}
In the situation of \Cref{thm_dreg}, let $\TT(N)$ be the $\wh N$-stable $\wt N$-transversal in $\Irr(N)$ constructed there.
Then there exists an extension map $\Phi_{\mathrm{loc}}$ with respect to $N \unlhd \wh N^{(e)}$ for $\TT(N)$ satisfying the following properties
for every $\chi\in \TT(N)$, $\la\in \Irr(\Z(G)\mid \chi)$ and $n\in \wh N^{(e)}$ such that $\chi^{n \si_0 t}=\chi$:
\begin{thmlist}
\item $uF\in \ker(\Phi_{\mathrm{loc}}(\chi))$;
\item $\Phi_{\mathrm{loc}}$ is $\spa{\cH_{\ell,0},\si_0^2}$-equivariant;
\item  $[\Phi_{\mathrm{loc}}(\chi), n\si_0 t]$ extends to a character $\delta$ of $\wh N^{(e)}/N$ satisfying 
\begin{asslist}
\item $\delta(\gamma_0)=1 \und \delta(F_p)=1$, 
if $\bG$ is of type $\tA_{l-1}$ and $2\nmid d_0$, 
\item $\delta(\gamma_0)=1 \und 
\delta(F_p)=  \la (-\IEins_{l})^{\frac{\ell-1}{d_\ell(p)_2} }$, 
if $\bG$ is of type $\tA_{l-1}$, $2\mid d_0$ and $2\mid d$,
\item $ \delta(v_0\gamma)=\la(-\IEins_l)^{\frac {\ell-1}{2}} \und 
\delta(F_p)=  1$,
if $\bG$ is of type $\tA_{l-1}$, $2\mid d_0$ and $2\nmid d$; 
\item $\delta(F_p)= \la(-\IEins_{2l})^{\frac{\ell-1}{d_\ell(p)_2} (d+1)+ \, \frac{(p-1)(\ell-1)}{4}}$
if $\bG$ is of type $\tC_l$.
\end{asslist}
\end{thmlist}
\end{theorem}

 \begin{proof}
For type $\tA_{l-1}$, \Cref{lem4_6} and 
for type $\tC_l$ \Cref{prop5_16} describe the interaction of $\wh \La_0$ and $\cH_{\ell,t}$, 
as the extension map $\wh \La_0$ is constructed as in \Cref{rem32}(d). Then the statement follows from \Cref{cor4_4} and \Cref{cor_weyl_extensions}.

Parts (a) and (b) follow directly from the 
construction of $\Phi_\loc$ in \Cref{dreg_crit} 
and \Cref{cor4_4}: the extension map $\Upsilon$ 
satisfies $uF\in\ker(\Upsilon(\chi))$ by 
\Cref{prop2_7}(b), and $\cH_{\ell,0}$-equivariance 
follows since the values of $\La(\la)$ ($\la\in\Irr(H_d)$) are 
 roots of unity of $2$--power order, hence fixed by $\cH_{\ell,0}$ as $\ell$ is odd. This proves the first part of (b). 

For part (c) we apply \Cref{cor4_4} with 
$x=n\si_0 t$. Recall that by \Cref{cor4_4}:
\[ [\Phi_\loc(\chi), x]
\Big\rceil_{\Z(G)E'_{\chi,\la}}
=\restr[\mu_\nu,x]|{\Z(G)E'_{\chi,\la}},\]
where $\nu:=\restr\La_0(\la)|{E'\cap \wh V}$.
It remains to evaluate $[\mu_\nu, \si_0 t]$ 
on the generators of $E'(\bG)/\spa{(uF)^e}$.

\medskip
\noindent\textit{Type $\tA_{l-1}$.}
The extension map $\wh\La_0$ is constructed 
as in \Cref{rem32}(d) using the characters 
$\{\mu_\nu\}$ from the table in Section~5. 
The commutator $[\mu_\nu,\si_0 t]$ is computed 
in \Cref{lem4_6}.

For case (i), $2\nmid d_0$: by \Cref{lem4_6}(a), 
$\wh\La_0$ is $\cH_{\ell,t}$-equivariant, so 
$[\mu_\nu,\si_0 t]=1$ on all generators, giving 
$\delta(\gamma_0)=1$ and $\delta(F_p)=1$.

For case (ii), $2\mid d_0$ and  $2\mid d$: by \Cref{lem4_6}(b):
\[ [\mu_\nu,\si_0 t](\gamma_0)=1  \quad\text{and}\quad
[\mu_\nu,\si_0 t](F_p)= (\la(-\IEins_l))^{\frac{\ell-1}{d_\ell(p)_2}}.\]
Note that $d_\ell(p)_2 = f_2 d_2$ in this case, 
confirming the formula.

For case (iii), $2\mid d_0$ and $2\nmid d$: 
by \Cref{lem4_6}(c):
\[ [\mu_\nu,\si_0 t](v_0\gamma)=
\la(-\IEins_l)^{\frac{\ell-1}{2}} 
\quad\text{and}\quad
[\mu_\nu,\si_0 t](F_p)=1.\]

\medskip
\noindent\textit{Type $\tC_l$.}
The extension map $\wh\La_0$ is again constructed as in \Cref{rem32}(d)
using the characters $\{\mu_\nu\}$ from \Cref{prop5_16}. Since
$E'(\bG)=\spa{F_p}$ in type $\tC_l$, it remains to evaluate
$[\mu_\nu,\si_0 t]$ on $F_p$, where $\nu=\restr\La_0(\la)|{\spa{u,h_0}}$.

By \Cref{prop5_16} we have $\mu_\nu(uF)=1$ and $[\mu_\nu,\cH_{\ell,0}]=1$,
and 
\[ [\mu_\nu,\si_0 t](F_p)=\la(h_0)^{\frac{\ell-1}{d_\ell(p)_2}(d+1)+\frac{(\ell-1)(p-1)}{4}}. \]
In all cases $[\Phi_\loc(\chi),n\si_0 t]$ restricts to $\delta$ on
$\wh N^{(e)}/N$ by \Cref{cor4_4}, completing the proof of part (c).

We observe that $\delta$ is either trivial or of order $2$. Hence $\Phi_\loc$ is then $\si_0^2$-equivariant, ensuring the missing second part of (b).
\end{proof}
Note that here the extension map considers characters of subgroup $N$ of $\bG^{uF}$ and the properties of this extension depend on the choice of $E'(\bG)$. Nevertheless the characters can be seen as characters of $\wh N^{(e)}/N$ and via the isomorphism $\iota$ from \Cref{cor_cond_Ad_Bs} we obtain the corresponding characters of $\NNN_{\GF\rtimes E'(\bG^{F^e})}(\bS)/\NNN_{\GF}(\bS)$, that is exactly the ones considered in \Cref{crit_iGM}(ii). We observe that the order of $\delta$ is at most $2$.
\section{The non-doubly regular case}\label{sec7}
In the following, we generalise \Cref{thm_dreg} from the previous Section. For type A, i.e. the next two sections, we assume to be outside the doubly regular case of \Cref{def_dreg} or equivalently that for the odd prime $\ell$, the prime power $q$ and $\eps\in\{\pm 1\}$, the integer $d_\ell(\eps q)$ is not a divisor of $l$. Key in the proof is that Condition $A(\infty)_{\cH_{\ell,t}}$ holds for certain $t\in \wGF$. In the last two sections we consider the case where $\bG$ is of type $\tC_l$.

\subsection{Condition $A(d)_{\cH_{\ell,t}}$ for $\SL_l(\eps q)$}
To construct the element $t$ inducing an automorphism of type $\tell$, we first recall a useful description of such automorphisms.
\begin{rem}\label{rem5_2}
Assume $\eps\in\{\pm 1\}$ such that $\GF\cong \SL_l(\eps q)$.
Let $\kappa,\delta\in \FF^\times$ with $\kappa^{q+1}=\ell$, and $\delta= (\kappa )^{q+\eps}$.
\begin{enumerate}
\item Let $\wt t\in \wbG^F$ such that $\det (\wt t)= \delta^{\frac {l(l-1)} 2}$. Then $\wt t$ induces on $\GF$ an automorphism of $\GF$ of type $\tell$. 
\item Let $\wt t\in \wbG^F$ such that $\wt t$ induces on $G$ an automorphism of type $\tell$. Then there exists some $z\in \Z(\wGF)$ such that $\det (z\wt t)= \delta^{\frac {l(l-1)} 2} $.
\end{enumerate}
\end{rem}
\begin{proof}
Note that $\wt t$ induces a diagonal automorphism and $\wt t^2$ induces an inner automorphism on $\GF$. By the proof of Corollary 6.7 of \cite{TZ} the automorphism induced by $\wt t$ is inner if and only if $\ell$ is a square in $\FF_q^\times$, $2\mid \frac l {(l,q-\eps)}$, $2\nmid l$ or $2\mid q$.
Those are exactly the cases when $\tell$ is trivial. 

Elements of $\wG /(G \Z(\wG))$ corresponds to a subgroup of $\Out(G)$. Let $\zeta$ be a primitive $(q-\eps)$-th root of $1$. Then $t' \mapsto \det (t') \spa{\zeta^l}$ defines a morphism with kernel $G \Z(\wG)$. This implies part (b). 
\end{proof}
 
\begin{notation}
Let $l=l_1+l_2$ for positive integers $l_1$ and $l_2$. Let $\wt \bM$ be the subgroup of $\wt \bG:=\GL_l(\FF)$ given by the block matrices consisting of an $l_1\times l_1$ matrix and an $l_2\times l_2$ matrix. 
Let $\wt \bG_1$ and $\wt \bG_2$ be the direct factors of $\wt \bM$ such that $\wt \bG_i\cong \GL_{l_i}(\FF)$ and $\wt \bM=\wt \bG_1\times \wt \bG_2 $. 

Recall that we denote by $\gamma_0$ the automorphism of $\wt \bG$ given by transpose-inverse.
Let $F:= \gamma_0^{\frac {1-\eps }2}\circ F_q$. Note that $F_p$, $F$ and $\gamma_0$ stabilize $\wt \bG_1$ and $\wt \bG_2$. Let $\bM:=\wt \bM\cap \bG$, $\bG_1:=\wt \bG_1\cap \bG$ and $\bG_2:=\wt \bG_2\cap \bG$. Then $\wt M:=\wt\bM^F$, $M:=\bM^F$, $G_1:=\bG_1^F$ and $G_2:=\bG_2^F$ satisfy $G_1\times G_2\unlhd M$. 
Note that $\wt M=\wt G_1\times \wt G_2$, $\wt M\geq M\geq G_1\times G_2$ and $M/(G_1\times G_2)$ is cyclic. Maximal extendibility  holds \wrt $G_1\times G_2\lneq \wt G_1\times \wt G_2$. 
\end{notation}

\begin{lem} \label{lem6_4}
Let $ t_i\in \wG_i$ such that $ t_i$ induces on $G_i$ an automorphism of type $\tell(G_i)$. 
 
There exists some element $\wt t \in \wt \bG^F$ normalizing $G_1$, $G_2$ and $G$ such that $\wt t$ and $t_i$ induce on $G_i$ the same automorphism and $\wt t$ induces on $G$ an automorphism of type $\tell(G)$. 
\end{lem}
\begin{proof}
We apply ideas from the proof of Lemma 6.6 of \cite{TZ}.
Let $\delta$ be defined as in \Cref{rem5_2} and hence, we can assume that $\det (t_i)= 1\cdot\delta\cdot \delta^2\cdots \delta^{l_i-1}= \delta^{\frac{l_i(l_i-1)}{2}} $.
Set $\wt t:=\underline{\diag}(t_1, \delta^{l_1} t_2)$, that means it is a block diagonal matrix with $t_1$ in left upper block and $\delta^{l_1} t_2$ on the lower right block. We see that $\wt t\in \wt G$, and $\wt t$ stabilizes $G_1$, $G_2$ and $G$. By construction the automorphisms of $G_i$ induced by $t_i$ and $\wt t$ coincide. 
Additionally 
\begin{align*} \det (\wt t)&= 
\det(t_1)\delta^{l_1l_2} \det(t_2)= 
1\cdot\delta\cdot \delta^2 \cdots \delta^{l_1-1}\,\,
\delta^{l_1} \delta^{l_1+1} \cdots \delta^{l-1}=
\delta^{\frac{l(l-1)}{2}}  \end{align*}
Hence the automorphism of $G$ induced by $\wt t$ is of type $\tell(G)$, see \Cref{rem5_2}. 
This proves the claim.
\end{proof}

\begin{notation}\label{not6_5}
Let $d_0:=d_\ell(\eps q)$ and  $E'(\bG)=\spa{\gamma_0,F_p} $. Assume that $d_0\mid l_1$. Let $\bS$ be a Sylow $d$-torus of $(\bG_1,F)$ and $N_1:=\NNN_{G_1}(\bS)$ and $N:=\NNN_{M}(\bS)$. 
For $i=1,2$ let $E'(G_i)$ be the subgroup of $\Aut(\wt G_i)$ generated by $F_p^{(i)}$ and $\gamma_i$, the automorphisms induced by the endomorphisms $F_p$ and $\gamma_0$, respectively. Then $E'(G_1)\times E'(G_2)$ acts on $\wt M=\wt G_1\times \wt G_2$ and $G_1\times G_2$. Note that the automorphisms of $\wt M$ induced by $E'(G)$ are also induced by $E'(G_1)\times E'(G_2)$ for example  $\gamma_1\times \gamma_2$ acts as $\gamma_0$ on $\wt M$ and $F_p^{(1)}\times F_p^{(2)}$ acts as $F_p$. This leads to 
\begin{align}
\label{Eq_6}
\wt M E'(G)\leq \wt M (E'(G_1)\times E'(G_2)) &\text{ and }&
(G_1\times G_2) \rtimes E'(G)\leq G_1E'(G_1)\times G_2E'(G_2).
\end{align} 
Note $E'(G_1)\times E'(G_2)$ does not stabilize $M$ in general. 
\end{notation}

In this context we define $E'(G_1)$ and $E'(G_2)$ as subgroups of $\Aut(G_1)$ and $\Aut(G_2)$ such that $\gamma_i$ is an involution. This differs from the definition of $E'(G_1)$ given in \Cref{not4_2}. The action of $E'(G_1)$ on $G_1$ is the same in all cases, and the extendibility statements can be transferred.

\begin{theorem}\label{thm6_6}
Let $\wt N:=\NNN_{\wt \bM}(\bS)$ and $\wh N:=\NNN_{M E'(G)}(\bS)$. Then there exists some $\wh N$-stable $\wt N$-transversal $\TT$ in $\Irr(N)$, such that $\TT$ is $\cH_{\ell ,\wt t}$-stable for some $\wt t\in \Cent_{\wt G}(\bS)$ inducing an automorphism of type $\tell(G)$ and maximal extendibility holds \wrt $N\unlhd \wh N$ for $\TT$. 
\end{theorem}

For the construction of $\TT$ we use the character sets $\TT'_1\subseteq \Irr(N_1)$ and $\TT_2\subseteq \Irr(G_2)$ that can be derived from the following statement.

\begin{lem}\label{lem6_7}
\begin{thmlist}
\item Let $\wt N_1:=\NNN_{\wt G_1}(\bS)$, $\wh N_1:=\NNN_{G_1 E'(G_1)}(\bS)$ and $\wt t_1\in \Cent_{\wt G_1}(\bS)$ such that $\wt t_1$ induces on $G_1$ an automorphism of type $\tell(G_1)$.
There exists some $\wh N_1$-stable $\wt N_1$-transversal $\TT_1'$ in $\Irr(N_1)$, such that $\TT_1'$ is $\cH_{\ell ,\wt t_1}$-stable and such that maximal extendibility holds \wrt $N_1\unlhd \wh N_1$ for $ \TT_1'$.
\item Let $\wh G_2:=G_2 E'(G_2)$ and $\wt t_2\in \wt G_2$ such that $\wt t_2$ induces on $G_2$ an automorphism of type $\tell(G_2)$. 
There exists some $\wh G_2$-stable $\wt G_2$-transversal $\TT_2$ in $\Irr(G_2)$, such that $\TT_2$ is $\cH_{\ell ,\wt t_2}$-stable and such that maximal extendibility holds \wrt $G_2\unlhd G_2E'(G_2)$ for $\TT_2$.
\end{thmlist}
\end{lem}
\begin{proof}
We observe that $G_1\cong \SL_{l_1}(\eps q)$ and that we are in the doubly regular case for $(\bG_1,F)$ because of the assumption that $d_0\mid l_1$ in \Cref{not6_5}.

Note that $\bS$ is a Sylow $d$-torus of $(\bG_1,F)$ and let $\TT_1'\subseteq \Irr(N_1)$ be the set from \Cref{thm_dreg}. 
There exists some $t_1\in \Cent_{\wG_1}(\bS)$ such that 
$t_1$ induces on $G_1$ an automorphism of type $\tell(G_1)$. Then $\TT_1'$ is an $\cH_{\ell ,\wt t_1}$-stable, $\wh N_1$-stable $\wt N_1$-transversal in $\Irr(N_1)$ such that maximal extendibility holds \wrt $N_1\unlhd \wh N_1$ for $\TT'_1$. The explicit choice of $E'(G_1)$ does not matter in this context as the actions of $\gamma_1$, $v_0 \gamma$ and $\gamma_0$ on $G_1\spa{F_p}$ coincide. Even when $E'(G_1)$ differs from the one chosen in \Cref{not4_2} the extendibility remains. Extensions to those different overgroups may have different fields of values. 
This proves part (a). 

Part (b) follows from \cite[Theorem 5.8]{RSST} whenever the rank of $\bG_2$ is at least $1$. Otherwise $\bG_2=1$ and the statement is trivial.
\end{proof}

\begin{proof}[Proof of \Cref{thm6_6}]
Let $\wt t\in \wG$ be such that $\wt t$ acts as $\wt t_1$ on $G_1$ and $\wt t_2$ on $G_2$ from \Cref{lem6_4}. 
Note that since $\TT_1'$ is a $\wt N_1$-transversal in $\Irr(N_1)$ and $\TT_2$ is a $\wt G_2$-transversal in $\Irr(G_2)$, then $\TT_1'\times \TT_2$ is a $\wt N_1\times \wt G_2$-transversal, as $[\wt \bG_1,\wt \bG_2]=1$. Note $\wt N=\wt N_1\times \wt G_2$, hence $\TT'_1\times \TT_2$ is a $\wt N$-transversal in $\Irr(N_1\times G_2)$. 
Every $\wt N$-orbit in $\Irr(N)$ contains a character in $\Irr(N\mid \TT'_1\times \TT_2)$.

Note maximal extendibility holds \wrt $N_1\times G_2\unlhd \wt N_1\times \wt G_2$ and $\wt N/ (N_1\times G_2)= \wt N_1/N_1\times \wt G_2/G_2$ is abelian. If $\phi\in \TT_1'\times \TT_2$, then  every extension $\wt \phi$ of $\phi$ to $N_\phi$  is $\wt N_{\phi}$-invariant and that characters in $\Irr(N\mid \phi)$ represent different $\wt N_\phi$-orbits. This shows that $\TT:=\Irr(N\mid \TT_1'\times \TT_2)$ is a $\wt N$-transversal in $\Irr(N)$. 

We observe that $\TT'_1\times \TT_2$ is $\wh N_1\times (G_2 E'(G_2))$-stable. Let $\wh N^\circ:=\NNN_{(G_1\times G_2)E'(G)}(\bS)$ and note that $\wh N^\circ \leq \wh N_1\times G_2E'(G_2)$ because of \eqref{Eq_6}.
The automorphisms of $G_1$ induced by $ E'(G)$ are also induced by $E'(G_1)$. 
Hence $\TT'_1$ is also $\wh N^\circ$-stable. 
The action of $\wh N^\circ$ on $G_2$ coincides with the one of $E'(G_2)$. This shows that $\TT'_1\times \TT_2$ is $\wh N^\circ$-stable. Then $\TT$ defined as $\Irr(N\mid \TT'_1\times \TT_2)$ is also $\wh N^\circ$-stable, even $\wh N$-stable because of $\wh N=N \wh N^\circ$. By the choice of $\wt t$ we see that $\TT'_1\times \TT_2$ is $\cH_{\ell ,\wt t}$-stable, as $\TT'_1$ is $\cH_{\ell ,\wt t_1}$-stable and $\TT_2$ is $\cH_{\ell ,\wt t_2}$-stable. Hence $\TT$ is $\cH_{\ell ,\wt t}$-stable. 

It remains to verify that maximal extendibility holds \wrt $N\unlhd \wh N$ for $\TT$. Let $\phi_1\in\TT'_1$, $\phi_2\in \TT_2$, $\phi=\phi_1\times \phi_2$, $\chi\in\Irr(N\mid \phi)$ and $\wt \phi\in\Irr(N_\phi\mid \phi)$ with $\wt \phi^N=\chi$. 
Note $\phi$ extends to its stabilizer in $\wt N$, where $\wt N=\wt N_1\times \wt G_2$ with cyclic groups $\wt N_1/N_1$ and $\wt G_2/G_2$. Moreover 
$\wh N_{\phi}= N_{\phi} \wh N^\circ _{\phi}$ as $\phi$ is part of some $\wh N^\circ$-stable $\wt N$-transversal and hence $(\wh N^\circ \wt N)_{\phi}= \wh N^\circ_{\phi} \wt N_{\phi}$, see \cite[2.5]{S23}. 
Hence $\wh N_\chi=\wh N^\circ_{\wt \phi} N$. 

Then $\phi_1\in \TT_1'$ extends to its inertia group in $\wh N_1:=\NNN_{G_1\rtimes E'(G_1)}(\bS)$. Analogously $\phi_2\in \TT_2$ extends to $\wh G_{2,\phi_2}$ with $\wh G_2:=G_2\rtimes E'(G_2)$. 
This defines an extension of $\phi_1\times \phi_2$ to $\wh N_{1,\phi_1}\times \wh G_{2,\phi_2}$. As $\wh N^\circ \leq \wh N_1\times \wh G_2$ this implies that $\phi=\phi_1\times \phi_2$ extends to its stabilizer in $\wh N^\circ$. As $N\unlhd \wh N$ and $N_1\times G_2\unlhd \wh N$ we can conclude that $\wt \phi$ extends to some $\wh \phi\in\Irr(\wh N^\circ_{\wt \phi} N_\phi)$, see \cite[2.2(e)]{CS26}. The character $\wh \phi^{N\wh N^\circ_{\wt \phi}}$ is an extension of $\chi $ to $\wh N_{\chi}$ as $\wh N_\chi=N \wh N_{\wt \phi}= N \wh N^\circ_{\wt \phi}$. 
\end{proof}

Together with \Cref{thm_dreg}, the above implies Condition A$(d)_{\cH_{\ell ,\wt t}}$. 
\subsection{Condition B$(d)_{\cHl}$ for $\SL_l(\eps q)$}
Keeping type $\tA$ we now turn to Condition B$(d)_{\cHl}$. 

\begin{theorem}\label{thm_Bd_SL}
Let $L:=\Cent_G(\bS)$, $\wt L:=\Cent_\wG(\bS)$, $\wt N:=\NNN_\wG(\bS)$ and $\wh N:=\NNN_{G E'(G)}(\bS)$. Then there exists some $\Lin(\wt N/N)\rtimes(\wh N\times \cHl)$-equivariant extension map \wrt $\wt L\unlhd \wt N$. 
\end{theorem}
\begin{proof}
Let $T_1:=\Cent_{G_1}(\bS)$. 
We wish to apply the considerations from Section 2, in particular \Cref{prop_ext_maps}. 
 
Let $\wt A:=\NNN_{GE'(G)}(\bS)$, $\wt X:=\wt L$, $Y:=N=\NNN_G(\bS)$ and $A_0:=\NNN_{(G_1\times G_2)E'(G)}(\bS)$. We observe that $X_0=\wt X\cap A_0=T_1\times G_2$ in the notation of \ref{not1}. The quotient $\wt X/X_0$ is abelian. Hence the group theoretic assumptions of \Cref{not1} are satisfied. 

Let $\XX_0:=\Irr(T_1)\times \TT_2$. As $\TT_2$ is an $E'(G_2)$-stable $\wG_2$-transversal in $\Irr(G_2)$ and $T_1\unlhd A_0$, the set $\XX_0$ is $A_0$-stable and it is a $\wt L$-transversal in $\Irr(T_1\times G_2)$ since $T_1\leq \Z(\wt L)$. Note $\wt L=\wt T_1\times \wG_2$ for $\wt T_1:=\Cent_{\wG_1}(\bS)$ with abelian $\wt T_1$. As \maex holds \wrt $G_2\unlhd \wt G_2$, \maex holds \wrt $T_1\times G_2 \unlhd \wt L$. 

Let $\la\times \phi_2\in \XX_0$. Recall that there exists a $\wh N_1$-equivariant extension map $\wh \La_1$ \wrt $T_1\unlhd \wh N_1$, where $\wh N_1:=\NNN_{G_1E'(G_1)}(\bS)$ and $\phi_2$ has an extension $\wh \phi_2$ to $G_2E'(G_2)_{\phi_2}$ according to \Cref{lem6_7}(b). Recall that $(G_1\times G_2) E'(G)\leq G_1 E'(G_1) \times G_2 E'(G_2)$. We obtain via $\la\times \phi_2\mapsto \restr ( \wh \La_1(\la)\times \wh \phi_2)|{A_{0,\la\times \phi_2}}$ an extension map $\wh \La_0$ \wrt $T_1\times G_2\unlhd A_0$ for $\XX_0$. We see that the assumptions from \Cref{not1} are satisfied.

According to \Cref{prop_ext_maps}(b), $\wh \Lambda_0$ determines an $\Lin(\wt N/N)\rtimes \wh N$-equivariant extension map $\wt \La$ \wrt $\wt L\unlhd \wt N$.

We observe that $\Irr(T_1)\times \TT_2$ forms an $\wh A$-stable $\wt L$-transversal in $\Irr(T_1\times G_2)$ as $T_1\leq \Z(\wt L)$ and $\TT_2$ is a $\wt G_2$-transversal in $\Irr(G_2)$ by definition.
As it is also $\cH_{\ell ,\wt t}$-stable, we can conclude that it is $\wh A_0$-stable as required.

From the doubly regular case we know that there exists some extension map $\La_1$ \wrt $T_1\unlhd N_1$ that is $\cH_{\ell ,\wt t_1}\times \wh N_1$-equivariant. Let $\wh N^\circ $ be defined as in the proof of \Cref{thm6_6}. 
The action of $\wh N_1$ coincides with the one of $\wh N^\circ$ and hence we see that $\La_1$ is also $\wh N^\circ$-equivariant. Analogously we see that $\La_1$ is also $\cH_{\ell ,\wt t}$-equivariant. 

We define now $\Lambda_0$ to be the extension map \wrt $T_1\times G_2\unlhd N_1\times G_2$ for $\Irr(T_1)\times \TT_2$ given by $\la\times \phi_2\mapsto \La_1(\la)\times \phi_2$. We see that it is also $\wh A_0$-equivariant. 

Note that maximal extendibility \wrt $T_1\unlhd \Cent_{\wG_1}(\bS)$ and $G_2\unlhd \wt G_2$ implies \maex \wrt $T_1\times G_2\unlhd \wt L=\Cent_{\wG_1}(\bS)\times \wG_2$. 

Then \cite[Proposition~2.3]{CS26} can be applied. The groups $\wh A_0$ and $\wh A$ are seen only via their actions on the finite groups $A$ and $A_0$ and hence they can be replaced in our application by the infinite groups that act only via finite groups. 
\end{proof}

Note that the action of $\cH_{\ell,t}$ on characters of $\wh N^{(e)}$ depends on the action of $\cHl$ on the extensions of  characters of $G_2$, as extensions of characters of $\TT$ are constructed using the extensions of $\TT_1\times \TT_2$ to $\wh N$.

\subsection{Local Conditions for groups of type $\tC_l$}
In this section we ensure Conditions $A(d)_{\cH'}$ and $B(d)_{\cHl}$ for non-regular integers $d$ and $G\cong \Sp_{2l}(q)$. In those considerations we assume \Cref{hyp_Sp}, thereby assuming that Condition $A(\infty)_{\cH'}$ holds for this group for a certain group $\cH'$. With this assumption we transfer the above approach to type $\tC_l$. 

\begin{notation} Assume that $\bG=\Sp_{2l}(\FF)$ and $\wbG=\CSp_{2l}(\FF)$. Note $E'(\bG)=\spa{F_p}$ and $E'(\GF)=\spa{F_p}$.
Let $l=l_1+l_2$ for integers $l_1,l_2 \geq 1$. Let $\bM\leq \bG=\Sp_{2l}(\FF)$ with $\bM\cong \Sp_{2l_1}(\FF)\times\Sp_{2l_2}(\FF)$, where we write $\bG_i$ for the factors, such that $\bM=\bG_1\times \bG_2$. 
Set $\wt \bM:=\Z(\wbG)\bM$. 
Let $\wt \bG_1$ and $\wt \bG_2$ be the projections of $\wt \bM$ such that $\wt \bG_i\cong \CSp_{2l_i}(\FF)$ and $\wt \bM \leq \wt \bG_1\times \wt \bG_2 $. 
We see that $\bM$ can be chosen such that $F_p$ stabilizes $\bG_1$, $\bG_2$,  $\wbG_1$, $\wbG_2$ and $\bM$.

Let $G_i:=\bG_i^F$ and $\wG_i:=\wbG_i^F$. Then $M:=\bM^F=G_1\times G_2$.
Note that $\wt M:=\wt \bM^F\unlhd \wt G_1\times \wt G_2$. We know that maximal extendibility holds \wrt $G_1\times G_2\unlhd \wt G_1\times \wt G_2$. 
\end{notation}
Recall that for $G=\Sp_{2l}(q)$ an automorphism of $G$ is an automorphism of type $\tell(G)$ if it is also induced by some $x\in \NNN_\bG(G)$ with $\calL_F(x)=\Legendre \ell /q \IEins_{2l}$, see \Cref{def_ta_Sp}.

\begin{hyp} \label{hyp_Sp} Let $\ell$ be an odd prime with $\ell\nmid q$. 
Assume that there exists an $F_p$-stable $\wG_2$-transversal $\TT_2$ in $\Irr(G_2)$ that is also $\cH_{\ell,t_2}$-stable for some $t_2\in \wG_2$ that induces an automorphism on $G_2$ of type $\tell$. 
\end{hyp}
For the groups of type $\tA$, the setting of Theorem 5.8 of \cite{RSST} is analogous to the above hypothesis; for $l_2=1$ the above follows from that statement.
The following lemma shows how to combine local automorphisms from smaller ranks to obtain a global one of the desired type.

\begin{lem}\label{lem7_13}
Let $t_1\in \bG_1\wG_1$ and $t_2\in \bG_2\wG_2$, such that $t_i$ stabilizes $G_i$ and induces an automorphism of type $\tell$ on $G_i$. Then there exists some $t'\in \bM$ that acts as $t_i$ on $G_i$ and induces on $G$ an automorphism of type $\tell$. 
\end{lem}
\begin{proof}
We can replace $t_1$ and $t_2$ by elements $t'_i\in \Z(\wbG_i)t_i\cap \bG_i$. We see that $\calL_F(t'_i)\in \Z(\bG_i)$ and it is non-trivial if and only if $ \Legendre \ell/ q=-1$. Then $t':=t'_1 t'_2\in \Z(\bM)$ satisfies $\calL_F(t')=\Legendre \ell /q \IEins_{2l}$. 
\end{proof}
Building on the regular case and Hypothesis \ref{hyp_Sp}, we can now construct the required transversal for \(\Sp_{2l}(q)\).
\begin{prop}\label{prop_Ad_Sp}
Assume that $d_0\mid l_1$, where $d_0$ is the minimal integer in $\{ d, \frac d 2\}$. Let $\bS$ be a Sylow $d$-torus of $(\bG_1,F)$.
Let $N:=\NNN_G(\bS)$, 
$\wt N:=\NNN_\wG(\bS)$ and 
$\wh N:=\NNN_{G\rtimes E'(G)}(\bS)$. 
Then there exists some $t\in \bG$ stabilizing $\bS$ such that 
\begin{asslist}
\item $t$ induces an automorphism of type $\tell$ on $G$;
\item there exists some $\wh N$-stable $\wt N$-transversal $\TT$ in $\Irr(N) $, that is also $\cH_{\ell,t}$-stable.
\end{asslist}
Equivalently, we see that A$(d)_{\cH_{\ell,t}}$ is satisfied for $\GF$ and $\ell$. 
\end{prop}
\begin{proof}
Note that following the considerations in \cite{S10b} we have 
$N=\NNN_{G_1}(\bS)\times G_2$.
Note that $d$ is regular for $(\bG_1,F)$. Hence we can apply \Cref{thm_dreg}:
for $N_1:=\NNN_{G_1}(\bS)$, $\wh N_1:=\NNN_{G_1\rtimes\spa{F_p} }(\bS)$ and $\wt N_1:=\NNN_{\wG_1}(\bS)$ there exists some $\wh N_1$-stable $\wt N_1$-transversal $\TT_1$ in $\Irr(N_1)$, that is $\cH_{\ell,t_1}$-stable for some $t_1\in \NNN_{\bG_1}(\bS)$ inducing an automorphism of type $\tell$ on $G_1$. Note that $\Irr(N_1)\setminus \TT_1$ is $\wh N$-stable and $\cH_{\ell,t_1}$-stable as well. 

Let now $\TT_2\subseteq \Irr(G_2)$ and $t_2$ be as in \Cref{hyp_Sp}. 
Let $t\in \bM$ be an element associated with $t_1$ and $t_2$ as in \Cref{lem7_13}. 
We observe that $\TT_1\times \TT_2$ is $\wh N$- and $\cH_{\ell,t}$-stable, where $\wh N:=\NNN_{G\rtimes E'(G)}(\bS)$. Note that $\wh N$ acts as a combination of $F_p$ and inner automorphism of $G_2$ on $G_2$. 
Let $\TT_2'$ be the subset of $\chi\in\TT_2$ with $(\wG_2)_\chi\neq \wG_2$. We see that 
$\TT_2'$ is $\spa{F_p}\times \cH_{\ell,t}$-stable as well.

The set $ \TT:= (\TT_1\times \TT_2) \sqcup\big( (\Irr(N_1)\setminus \TT_1)\times \TT_2'\big)$ is $\cH_{\ell,t}$-stable. 
Let $\wt t\in \NNN_\bG(\bS)$ be an element such that $\spa{\calL_F(\wt t)}=\Z(\bG)$. Note $\NNN_\bG(\bS)\subset \bM$. Then $\wt t=\wt t_1 \wt t_2$ for elements $\wt t_i\in \bG_i$ such that $\spa{\calL_F(\wt t_i)}=\Z(\bG_i)$. We observe that each character in $\Irr(N_1)\times \Irr(G_2)$ is $\spa{\wt t}$-conjugate to some $\phi_1\times \phi_2\in \Irr(N_1)\times \TT_2$. If $\phi_2\in \TT_2\setminus \TT_2'$ then $\phi_1\in \TT_1$ or 
$(\phi_1\times \phi_2)^{\wt t}= \phi_1^{\wt t_1}\times \phi_2^{\wt t_2}= \phi_1^{\wt t_1}\times \phi_2\in \TT_1\times \TT_2$. Otherwise $\phi_2\in \TT_2'$ and then $\phi_1\times \phi_2\in \Irr(N_1)\times \TT_2'\subseteq \TT$. Overall, we see that $\TT$ is a $\wt N$-transversal in $\Irr(N)$ as required. 
Note that $\wh N/N$ is cyclic and hence maximal extendibility holds \wrt $N\unlhd \wh N$.

In order to conclude that Condition A$(d)_{\cH_{\ell,t}}$ is satisfied, we note that when $l_1=\lfloor \frac {l } {d_0}\rfloor d_0$ and $l_2=l-l_1$ then $\bS$ is a Sylow $d$-torus of $(\bG,F)$ and the associated groups are then as required in Conditions A$(d)_{\cH_{\ell,t'}}$.
\end{proof}

It remains to ensure Condition B$(d)_\cHl$ from \Cref{cond_Ad_gal} for $(\bG,F)$ and $\ell$. 
\begin{theorem}\label{thm_Bd_Sp}
Let $L:=\Cent_G(\bS)$, $\wt L:=\Cent_\wG(\bS)$, $\wt N:=\NNN_\wG(\bS)$ and $\wh N:=\NNN_{G E'(G)}(\bS)$. Then there exists some $\Lin(\wt N/N)\rtimes(\wh N\times \cHl)$-equivariant extension map \wrt $\wt L\unlhd \wt N$. In particular, Condition B$(d)_\cHl$ holds. 
\end{theorem}
\begin{proof}We follow the main ideas of the proof of \Cref{thm_Bd_SL}. 
Note that $L=T_1\times G_2$ for $T_1=\Cent_{G_1}(\bS)$ and $\Irr(T_1)\times \TT_2$ is a $\wh N$-stable $\wt L$-transversal in $\Irr(L)$.
For $N_1:=\NNN_{G_1}(\bS)$ let $\La_1$ be the $\wh N_1$-equivariant extension map \wrt $T_1\unlhd N_1$ from \Cref{thm_dreg}, that is also $\cH_{\ell,t_1}$-equivariant.

Then $\la\times \phi \mapsto \La_1(\la)\times \phi$ defines an extension map $\La$ \wrt $L\unlhd N$. By this construction, $\La$ is also $\NNN_{G\rtimes \spa{F_p}}(\bS)$-equivariant, as $\NNN_{G\rtimes \spa{F_p}}(\bS)$ acts as $\wh N_1$ on $N_1$. Then $\La$ is $\cH_{\ell,t}$-equivariant, where $t$ is defined as in the proof of \Cref{prop_Ad_Sp}. 

The groups $\wt L$ and $\wt N$ satisfy $\wt N= \wt L N$ and maximal extendibility holds \wrt $L \unlhd \wt L$ as the quotient is cyclic. 
According to \Cref{prop_ext_maps}, we see that there exists a 
$\Lin(\wt N/N)\rtimes \wh N$-equivariant extension map $\wt \La$ \wrt $\wt L\unlhd \wt N$, that is also $\cH_{\ell,t}$-equivariant. 
As the automorphism of $G$ induced by $t$ coincides with one induced by an element of $\wt N$, $\wt \La$ is also $\cHl$-equivariant as required.
\end{proof}

\begin{proof}[Proof of \Cref{thmA}] All parts of Theorem \ref{thm1_1} are now established: for type $\tA_{l-1}$, part (a) follows from \Cref{thm6_6} and part (b) from \Cref{thm_Bd_SL}; for type $\tC_l$, assuming Hypothesis \ref{hyp_Sp}, part (a) follows from \Cref{prop_Ad_Sp} and part (b) from \Cref{thm_Bd_Sp}.\end{proof}

\subsection{Commutators between $\Phi_{\mathrm{loc}}$ and $\cH_{\ell,t}$ for type $\tC$}\label{subsec_Phi_loc_C}

We conclude with some remarks on the constructions made in type $\tC$. In the setting of Proposition \ref{prop_Ad_Sp}, we have constructed a Sylow $d$-torus $\bS$ of $(\bG,F)$,
$N = \NNN_G(\bS)$, $\wh N = \NNN_{G\rtimes\langle F_p\rangle}(\bS)$,
and an $\cH_{\ell,t}$-stable $\wh N$-stable $\wt N$-transversal $\TT(N)$ in $\Irr(N)$.
The set $\TT(N)$ is built from a transversal $\TT_1\subseteq \Irr(N_1)$ known from the regular case (see also \Cref{thm_dreg}) and a transversal $\TT_2$ for $G_2$ whose existence is postulated in Hypothesis \ref{hyp_Sp}.
As $G_2\rtimes \spa{F_p}/G_2$ is cyclic we also obtain an extension map $\Phi_2$ with respect to $G_2 \unlhd G_2\langle F_p\rangle$ for $\TT_2$.

We now analyze the behaviour of an extension map $\Phi_{\mathrm{loc}}$ with respect to
$N \unlhd \wh N^{(e)}$ for $\TT(N)$ under the automorphisms coming from $\cH_{\ell,t}$,
where $t$ is the element from Proposition \ref{prop_Ad_Sp} inducing an automorphism of type $\tell$ on $G$.
The extensions of characters of $N$ are constructed using extensions of characters of $N_1$ and those of characters of $G_2$. The following statements explain how the result from 
Theorem \ref{thm_Phi_loc} for the regular case  has to be combined with the analogous result for the $G_2$‑part. 

\begin{theorem}\label{thm_Phi_loc_C_nonreg}
Assume the situation of Proposition \ref{prop_Ad_Sp} and Hypothesis \ref{hyp_Sp}.
Let $\TT(N)$ be the $\wh N$-stable $\wt N$-transversal in $\Irr(N)$ constructed there,
and let $\Phi_2$ be an extension map with respect to
$G_2\unlhd G_2\langle F_p\rangle$ for $\TT_2$ (whose existence is guaranteed by Hypothesis \ref{hyp_Sp}).
 
Let $\Phi_{1,\loc}$ be an extension map \wrt $N_1\unlhd \NNN_{G_1\rtimes E'(\bG_1^{F^e})}(\bS)$ for $\Irr(N_1)$. Then there exists an extension map $\Phi_{\mathrm{loc}}$ with respect to
$N\unlhd \wh N^{(e)}$ for $\TT(N)$ such that 
every $\phi_1\in\Irr(N_1)$, $\phi_2\in\TT_2$, $\chi=\phi_1\times \phi_2$, $n\in\wh N^{(e)}$ and $\si\in\cH_{\ell,t}$ with $\chi^{n\si}=\chi$ satisfy:
\begin{asslist}
\item $F\in \ker(\Phi_{\mathrm{loc}}(\chi))$; and
\item $ [\Phi_{\mathrm{loc}}(\chi), n\si]$ extends to $ \delta_1 \delta_2$,
where $\delta_1$ is the character of  $\wh N^{(e)}/N$ obtained from $ [\Phi_{1,\loc}(\phi_1), n_1\si_1]$, and $\delta_2$ is the character of $E'(\bG_2^{F^e})$ coming from an extension of $ [\Phi_2(\phi_2), n_2\si_2]$, where $n=n_1n_2$ with $n_1\in \NNN_{G_1E'(\bG_1^{F^e})}(\bS)$ and $n_2\in G_2 E'(G_2^{F^e})$, and $\si_1, \si_2$ are the projections of $\si$ to $\cH_{\ell,t_1}$ and $\cH_{\ell,t_2}$.
\end{asslist}
\end{theorem}

\begin{proof} We construct the extension map $\Phi_{\mathrm{loc}}$ 
\wrt $N\unlhd \wh N^{(e)}$. Recall first that $N=N_1\times G_2$. For $\wh N_1^{(e)}:=\NNN_{G_1\rtimes E'(\bG_1^{F^e})}(\bS)$ and  $\wh G_2^{(e)}:=G_2\rtimes E'(\bG_2^{F^e})$ we see that $\wh N^{(e)}\leq \wh N_1^{(e)}\times \wh G_2^{(e)}$. 
Accordingly we can write $n$ as $n_1 n_2$ for some $n_1\in \wh N_1^{(e)}$ and $n_2\in \wh G_2^{(e)}$. Recall that $t=t_1t_2$ for some $t_1\in \NNN_{\bG_1}(\bS)$ and $t_2\in \bG_2$.

We can write $\chi$ as $\phi_1\times \phi_2$ for some $\phi_1\in \Irr(N_1)$ and $\phi_2\in \TT_2$. Let $\Phi_{1,\loc}$ be the extension map \wrt $N_1\unlhd\wh N_1^{(e)}$ for $\Irr(N_1)$. Then $\Phi_{1,\loc}(\phi_1)\times \Phi_2(\phi_2)$ defines an extension of $\chi$ to $\wh N^{(e)}$, which we take as $\Phi_\loc(\chi)$. We define  $\Phi_\loc$ this way. Clearly $F\in \ker(\Phi_\loc(\chi))$. 

We see that $[\Phi_\loc(\chi), n\si ]$ is a restriction of the character $[\Phi_{1,\loc}(\phi_1), n_1\si_1 ]\times [\Phi_{2}(\phi_2), n_2\si_2 ]$.
Identifying $\wh N_1^{(e)}/N_1$, $\wh G_2^{(e)}/G_2$ and $\wh N^{(e)}/N$, let $\delta_1$ be a character of $\wh N_1^{(e)}/N_1$ obtained via extending $[\Phi_{1,\loc}(\phi_1), n_1\si_1]$, and let $\delta_2$ be a character of $\wh G_2^{(e)}/G_2$ obtained via extending $[\Phi_2(\phi_2), n_2\si_2]$. Then it is easy to see that 
$\delta_1\delta_2$ is the extension of $[\Phi_\loc(\chi), n\si]$. 
\end{proof}

This completes the analysis of the local extension map for groups of type $\tC$ in the non‑regular case, providing some information needed for part (iii) of the criterion in Theorem \ref{crit_iGM}.
In summary, we have established Conditions A$(d)_{\cH_{\ell,t}}$ and B$(d)_{\cHl}$ for groups of type $\tA_{l-1}$ and $\tC_l$, assuming \Cref{hyp_Sp} in the latter case. Together with the results of \cite{RSST}, this verifies the inductive McKay--Navarro condition for these groups up to the compatibility requirement in part (iii) of \Cref{crit_iGM}. The explicit formulas for $[\Phi_\loc(\chi),\_ ]$ obtained in \Cref{sec5,sec7} lay the groundwork for future verification of that requirement.

\Addresses
\end{document}